\documentclass[11pt,a4paper,reqno]{amsart}

\usepackage{amssymb}
\usepackage{enumerate}
\usepackage[myheadings]{fullpage}
\usepackage[american]{babel}
\usepackage{microtype}

\ifdefined\pdfsuppresswarningpagegroup
\fi
\usepackage{graphicx}
\usepackage{tikz} 
\usepackage{subcaption} 
\newcommand{\rev}[1]{#1}
\usepackage{hyperref}
\hypersetup{
    colorlinks=true,
    linkcolor=blue,
    citecolor=blue,
}

\newtheorem{thm*}{Theorem}
\newtheorem{prop*}{Proposition}
\newtheorem{cor*}{Corollary}
\newtheorem{lem*}{Lemma}
\newtheorem{theorem}{Theorem}[section]
\newtheorem{cor}[theorem]{Corollary}
\newtheorem{prop}[theorem]{Proposition}
\newtheorem{lemma}[theorem]{Lemma}

\theoremstyle{definition}

\newtheorem{definition}[theorem]{Definition}
\newtheorem{rem}[theorem]{Remark}

\newcommand{\map}{\mathrm{Map}(S)}
\newcommand{\homeo}{\mathrm{Homeo}^+(S)}

\begin{document}
\raggedbottom

\title[Liftable subgroups of big mapping class groups]{Liftable subgroups of big mapping class groups: commensurators, maximality, and generation}
\author[R. S. Mahure]{Rohan Suresh Mahure}
\address{(R. S. Mahure) Department of Mathematics\\
Indian Institute of Science Education and Research Bhopal\\
Bhopal Bypass Road, Bhauri \\
Bhopal 462 066, Madhya Pradesh\\
India}
\email{rohansmahure@gmail.com, mahure22@iiserb.ac.in}
\urladdr{https://sites.google.com/iiserb.ac.in/rohanmahure/home}

\author[P. Pandey]{Priyavrat Pandey}
\address{(P. Pandey) Department of Mathematics\\
Indian Institute of Science Education and Research Bhopal\\
Bhopal Bypass Road, Bhauri \\
Bhopal 462 066, Madhya Pradesh\\
India}
\email{priyavrat23@iiserb.ac.in}

\author[K. Rajeevsarathy]{Kashyap Rajeevsarathy}
\address{(K. Rajeevsarathy) Department of Mathematics\\
Indian Institute of Science Education and Research Bhopal\\
Bhopal Bypass Road, Bhauri \\
Bhopal 462 066, Madhya Pradesh\\
India}
\email{kashyap@iiserb.ac.in}
\urladdr{https://home.iiserb.ac.in/~kashyap/}


\begin{abstract}
Let $\mathcal{S}_n$ be the surface of infinite type with $n\geq 1$ nonplanar ends and no planar ends, and let $\mathrm{Map}(\mathcal{S}_n)$ be its mapping class group. For $k\geq 2$, let $p_k\colon\mathcal{S}_{kn}\to\mathcal{S}_n$ be the regular $k$-sheeted cover with deck transformation group $\mathbb{Z}_k$, and let $\mathrm{LMap}_{p_k}(\mathcal{S}_n)$ be the liftable mapping class group associated with $p_k$. In contrast with the finite-type setting, $\mathrm{LMap}_{p_k}(\mathcal{S}_n)$ is an open subgroup of infinite index in $\mathrm{Map}(\mathcal{S}_n)$. In this paper, we show that $\mathrm{LMap}_{p_k}(\mathcal{S}_n)$ is its own commensurator in $\mathrm{Map}(\mathcal{S}_n)$, and in particular, that it is self-normalizing. As a consequence, we obtain an infinite family of irreducible and pairwise inequivalent unitary representations of $\mathrm{Map}(\mathcal{S}_n)$. Furthermore, we show that $\mathrm{LMap}_{p_k}(\mathcal{S}_n)$ is generated by the stabilizer of an oriented nonseparating curve together with finitely many explicit mapping classes, and we derive explicit finite topological generating sets for $\mathrm{LMap}_{p_k}(\mathcal{S}_n)$, with at most $9+d_k$ elements for $n=1$ and at most $n+15+d_k$ elements for $n\geq2$, where $d_k$ is the minimal number of generators of $\mathbb{Z}_k^\times$. We also show that $\mathrm{LMap}_{p_k}(\mathcal{S}_1)$ is a maximal subgroup of $\mathrm{Map}(\mathcal{S}_1)$ if and only if $k$ is prime. Our results rest on homological criteria for the liftability of a mapping class under $p_k$, which also yield a normal series of $\mathrm{LMap}_{p_k}(\mathcal{S}_n)$ that generalizes a well-known normal series of congruence subgroups in $\mathrm{SL}(2,\mathbb{Z})$. As a final application, for the regular infinite cyclic cover $p_\infty$ of $\mathcal{S}_1$, we show that $\mathrm{LMap}_{p_\infty}(\mathcal{S}_1)$ is topologically generated by nine elements.
\end{abstract}

\maketitle
\section{Introduction}\label{sec:intro}
Let $p\colon\widetilde S\to S$ be a regular cover of surfaces. A mapping class of $S$ is said to be \emph{liftable} under $p$ if it is represented by a homeomorphism that lifts to $\widetilde S$, and the liftable mapping classes form the \emph{liftable mapping class group} $\mathrm{LMap}_p(S)$ of $p$. The study of the liftable mapping class groups can be traced back to the seminal works of Birman and Hilden~\cite{BIRHIL1971,BIRHIL1972,BIRHIL1973} in the 1970s. For regular cyclic covers of closed surfaces, Agarwal, Dey, Dhanwani, and Rajeevsarathy~\cite{NikKash} derived homological criteria for liftability. Using these criteria, Dey, Dhanwani, Patil, and Rajeevsarathy~\cite{deyGen} showed that the liftable mapping class groups are self-normalizing, and that they are maximal when the degree of the cover is prime. Furthermore, they derived finite generating sets for these groups. More recently, Mahure, Pandey, and Rajeevsarathy~\cite{MPRliftableOut} obtained analogous results for the liftable subgroups of $\mathrm{Out}(F_m)$ associated with cyclic covers of roses. In all of these settings, the liftable subgroup has finite index. Thus, a natural question that arises in this context is which of these results extend to surfaces of infinite type, where the liftable subgroup need not have finite index. Motivated by this question, in this paper, we study the liftable mapping class groups of regular cyclic covers of surfaces of infinite type, for which the Birman--Hilden theory was recently developed by Colin, Hidalgo, Jim\'enez Rolland, Morales, and Quispe~\cite{hildentheorybigmapping26}.

For $n\geq1$, let $\mathcal{S}_n$ be the connected orientable surface with $n$ nonplanar ends, no planar ends, and empty boundary. \rev{For example,} $\mathcal{S}_1$ is the Loch Ness monster and $\mathcal{S}_2$ is the Jacob's ladder surface. With the quotient topology induced by the compact-open topology, the mapping class group $\mathrm{Map}(\mathcal{S}_n)$ is a Polish group~\cite{big}. Throughout this paper, we fix the geometric homology basis of $H_1(\mathcal{S}_n,\mathbb{Z})$ shown in Figure~\ref{fig:both-covers-infinite} (see Section~\ref{sec:cover_notation}), and we denote by $e_{(0,0,0)}$ and $e_{(0,0,1)}$ the classes of the distinguished curves $a_{(0,0)}$ and $b_{(0,0)}$, which intersect exactly once. For $k\geq2$, let $p_k\colon\mathcal{S}_{kn}\to\mathcal{S}_n$ be the regular cyclic cover with deck transformation group $\mathbb{Z}_k$, as shown in Figure~\ref{fig:both-covers-infinite} (for $(n,k)=(1,4)$ and $(2,2)$). The monodromy $\pi_1(\mathcal{S}_n)\to\mathbb{Z}_k$ of this cover is given by $c\mapsto\hat i(a_{(0,0)},[c])\bmod k$ (see Lemma~\ref{lem:exactseq}), where $\hat i$ denotes the algebraic intersection form. Let $N\subset H_1(\mathcal{S}_n,\mathbb{Z})$ be the radical of $\hat i$, and let $\bar N$ be its image in $H_1(\mathcal{S}_n,\mathbb{Z}_k)$. \rev{It is not hard to see that} $N=0$ if and only if $n=1$. For a mapping class $f$, we denote by $f_\#$ the induced automorphism of homology, and for a simple closed curve $c$, we denote by $T_c$ the left-handed Dehn twist about $c$.

In contrast with the finite-type case, $\mathrm{LMap}_{p_k}(\mathcal{S}_n)$ has infinite index in $\mathrm{Map}(\mathcal{S}_n)$, although it is open (see Lemma~\ref{lem:open_liftable}). Nevertheless, our two main results show that it is rigid and small in a precise sense, namely, it is its own commensurator, and it is topologically finitely generated with explicit bounds. Both of these results rest on a homological description of $\mathrm{LMap}_{p_k}(\mathcal{S}_n)$, which we state afterwards, together with \rev{the normal series that it yields}.

In Section~\ref{sec:structure}, we study how $\mathrm{LMap}_{p_k}(\mathcal{S}_n)$ sits inside $\mathrm{Map}(\mathcal{S}_n)$. \rev{For} a subgroup $H$ of a group $G$, the \emph{commensurator} $\operatorname{Comm}_G(H)$ is the set of $g\in G$ for which $H\cap gHg^{-1}$ has finite index in both $H$ and $gHg^{-1}$. Note that it contains the normalizer of $H$. We show the following.

\begin{thm*}\label{thm:comm_1}
Let $n\geq1$ and $k\geq2$.
\begin{enumerate}[(i)]
\item $\operatorname{Comm}_{\mathrm{Map}(\mathcal{S}_n)}\bigl(\mathrm{LMap}_{p_k}(\mathcal{S}_n)\bigr)=\mathrm{LMap}_{p_k}(\mathcal{S}_n)$. In particular, $\mathrm{LMap}_{p_k}(\mathcal{S}_n)$ is self-normalizing in $\mathrm{Map}(\mathcal{S}_n)$.
\item For $\ell\geq2$ and $g\in\mathrm{Map}(\mathcal{S}_n)$, the subgroups $\mathrm{LMap}_{p_k}(\mathcal{S}_n)$ and $g\,\mathrm{LMap}_{p_\ell}(\mathcal{S}_n)\,g^{-1}$ are commensurable if and only if $k=\ell$ and $g\in\mathrm{LMap}_{p_k}(\mathcal{S}_n)$.
\item The \rev{quasi-regular} representation of $\mathrm{Map}(\mathcal{S}_n)$ on $\ell^2\bigl(\mathrm{Map}(\mathcal{S}_n)/\mathrm{LMap}_{p_k}(\mathcal{S}_n)\bigr)$ is strongly continuous, infinite-dimensional, and irreducible, and these representations are pairwise unitarily inequivalent for distinct $k\geq2$.
\end{enumerate}
\end{thm*}

Theorem~\ref{thm:comm_1} follows from Theorem~\ref{thm:commensurator}, Corollary~\ref{cor:commensurable}, and Proposition~\ref{prop:unitary}. For closed surfaces, the liftable subgroups have finite index, so they are commensurated by the whole mapping class group. \rev{In this case,} the natural rigidity statement is self-normalization~\cite{deyGen}. On $\mathcal{S}_n$, the infinitely many handles give the stronger conclusion~(i), even though every intersection $\mathrm{LMap}_{p_k}(\mathcal{S}_n)\cap g\,\mathrm{LMap}_{p_k}(\mathcal{S}_n)\,g^{-1}$ contains the Torelli group. Part~(iii) is then an instance of Mackey's criterion for quasi-regular representations~\cite{BurgerHarpe1997}.

In Section~\ref{sec:generation}, we derive generating sets for $\mathrm{LMap}_{p_k}(\mathcal{S}_n)$. Let $\mathcal{A}_n=\mathrm{Stab}_{\mathrm{Map}(\mathcal{S}_{n})}\bigl(\overrightarrow{a_{(0,0)}}\bigr)$ be the stabilizer in $\mathrm{Map}(\mathcal{S}_{n})$ of the oriented curve $a_{(0,0)}$. For a topological group $B$, let $d_{\mathrm{top}}(B)$ be the minimal cardinality of a topological generating set of $B$, and let $d_k$ be the minimal number of generators of $(\mathbb{Z}/k\mathbb{Z})^\times$. We will also require the handle shift $\sigma$ of $\mathcal{S}_{1}$ and the curves $a'_{(1,1)}$, $c_{(0,1)}$, and $\gamma$ in $\mathcal{S}_1$, which are defined in Section~\ref{sec:gen-Loch-Ness} (see also Figure~\ref{fig:gen_ss1}). Our main generation result, which applies to every $n\ge1$, can be stated as follows.

\begin{thm*}\label{thm:generation_1}
Let $n\ge1$ and $k\ge2$, and let $U_k$ be a generating set of $(\mathbb{Z}/k\mathbb{Z})^\times$ with $d_k$ elements. Then
\[
\mathrm{LMap}_{p_{k}}(\mathcal{S}_{n})=\bigl\langle\mathcal{A}_n,\ \Phi,\ E,\ T_{b_{(0,0)}}^k,\ \varphi_\ell\ (\ell\in U_k)\bigr\rangle,
\]
where $\varphi_\ell=T_{b_{(0,0)}}^{\bar{\ell}-1} T_{a_{(0,0)}}^{-1} T_{b_{(0,0)}}^{\ell-1}$ with $\ell\bar\ell\equiv1\pmod k$, the classes $\Phi$ and $E$ are the explicit mapping classes of Section~\ref{sec:generation}, and $E$ is omitted when $n=1$. Consequently,
\[
d_k\ \le\ d_{\mathrm{top}}\bigl(\mathrm{LMap}_{p_{k}}(\mathcal{S}_{n})\bigr)\ \le\ d_{\mathrm{top}}\bigl(\mathcal{A}_n\bigr)+3+d_k,
\]
where the constant $3$ may be replaced by $2$ when $n=1$. Furthermore, 
\begin{enumerate}[(i)]
    \item $\mathcal{A}_1$ is topologically generated by an explicit set
    \[
    \mathcal D=\bigl\{T_{a_{(0,0)}},\ \sigma,\ T_{a_{(1,1)}},\ T_{b_{(1,1)}},\ T_{c_{(0,1)}},\ T_{a'_{(1,1)}},\ T_\gamma\bigr\}
    \]
    of seven elements, so $\mathrm{LMap}_{p_{k}}(\mathcal{S}_{1})$ is topologically generated by the set $\mathcal D\cup\{\Phi,T_{b_{(0,0)}}^k\}\cup\{\varphi_\ell:\ell\in U_k\}$ of at most $9+d_k$ elements.
    \item For $n\ge2$, the group $\mathcal{A}_n$ is topologically generated by at most $n+12$ explicit elements, so $\mathrm{LMap}_{p_{k}}(\mathcal{S}_{n})$ is topologically generated by at most $n+15+d_k$ elements. 
\end{enumerate} 
\end{thm*}

Theorem~\ref{thm:generation_1} follows from Theorem~\ref{thm:generation}, Proposition~\ref{prop:seven}, Corollary~\ref{cor:Loch-Ness}, and Theorem~\ref{thm:several-ends}. In particular, Theorem~\ref{thm:generation_1} shows that $\mathrm{LMap}_{p_{k}}(\mathcal{S}_{1})$ is topologically generated by at most $11$ elements when $k$ is a prime power, and that $\mathrm{LMap}_{p_{k}}(\mathcal{S}_{n})$ is topologically finitely generated for all $n\ge1$ and $k\ge2$. Here, $\Phi$ is a bounding pair map that carries $a_{(0,0)}$ across a compact subsurface of genus one, and $E$ carries $a_{(0,0)}$ across a single end. We note that, unlike the image-and-kernel approach of~\cite{deyGen}, our proof does not use generators of the Torelli group. Instead, we combine an orbit argument on a connected graph $X_N$ of curves homologous to $a_{(0,0)}$ modulo $N$ with a symplectic reduction for the congruence condition modulo $k$. We deduce the connectivity of $X_N$ from a theorem of Putman~\cite{PutmanConnectivity2008} (see Appendix~\ref{sec:XN-connected}). To generate $\mathcal{A}_n$ topologically, we use handle shifts that translate finitely many seeds across a compact exhaustion, a finite-type lemma that attaches the boundary components and marked points of each stage (see Lemma~\ref{lem:attaching}), and, for $n\geq2$, the splitting of the pure mapping class group due to Aramayona, Patel, and Vlamis~\cite{TGen2}.

For comparison, \rev{two} elements suffice to topologically generate $\mathrm{Map}(\mathcal{S}_{1})$~\cite{ABGPY2026}. Since $\mathrm{LMap}_{p_{k}}(\mathcal{S}_{n})$ has infinite index, no Schreier-type bound is available in our setting. Moreover, since $d_k$ is at least the number of distinct odd prime factors of $k$, the lower bound $d_k$ shows that $d_{\mathrm{top}}(\mathrm{LMap}_{p_{k}}(\mathcal{S}_{1}))$ is unbounded as $k$ varies. An intriguing question that Theorem~\ref{thm:generation_1} raises is whether $d_{\mathrm{top}}\bigl(\mathrm{LMap}_{p_{k}}(\mathcal{S}_{n})\bigr)-d_k$ is bounded independently of $n$ (see Remark~\ref{rem:several-ends}).

In Section~\ref{sec:Maximality}, we determine when the liftable mapping class group of the Loch Ness monster is maximal, and we show the following.

\begin{thm*}\label{thm:maximal_1}
For $k\geq2$, the subgroup $\mathrm{LMap}_{p_k}(\mathcal{S}_1)$ is maximal in $\mathrm{Map}(\mathcal{S}_1)$ if and only if $k$ is prime.
\end{thm*}

Theorem~\ref{thm:maximal_1} is proved in Theorem~\ref{thm:maximal}. For closed surfaces, the analogous statement is due to~\cite{NikKash,deyGen}, and the proof in~\cite{deyGen} uses the finitely many cosets of the image of the liftable subgroup in $\mathrm{Sp}(2g,\mathbb{Z}_k)$. Since $\mathrm{LMap}_{p_k}(\mathcal{S}_1)$ has infinitely many cosets, this approach does not apply in our setting. Instead, we will use the fact that, in the image of $\mathrm{Map}(\mathcal{S}_1)$ acting on $H_1(\mathcal{S}_1,\mathbb{Z}_p)$, the stabilizer of a line has exactly three orbits on lines (see Lemma~\ref{lem:max-orbits}).

All of the results above rest on a homological criterion for the liftability of a mapping class under $p_k$. In Section~\ref{sec:cri_lift}, we apply basic covering space theory to obtain this criterion, and we also give an equivalent formulation of it in terms of the matrix of $f_\#$.

\begin{thm*}\label{thm:liftcriteria_1}
Let $n\geq1$ and $k\geq2$. A mapping class $f\in\mathrm{Map}(\mathcal{S}_n)$ lies in $\mathrm{LMap}_{p_k}(\mathcal{S}_n)$ if and only if
\[
f_{\#}(e_{(0,0,0)})\in \ell\,e_{(0,0,0)}+\bar N\quad\text{in } H_1(\mathcal{S}_n,\mathbb{Z}_k)
\]
for some $\ell\in\mathbb{Z}_k^\times$. In particular, $\mathrm{LMap}_{p_k}(\mathcal{S}_n)\cap\mathrm{LMap}_{p_m}(\mathcal{S}_n)=\mathrm{LMap}_{p_d}(\mathcal{S}_n)$ for all $k,m\geq2$, where $d=\mathrm{lcm}(k,m)$.
\end{thm*}

Theorem~\ref{thm:liftcriteria_1} follows from Theorem~\ref{thm:liftcriteria} and Corollary~\ref{cor:intesection_lmap}. The unit $\ell$ in Theorem~\ref{thm:liftcriteria_1} is unique, and we call it the \emph{multiplier} of $f$. The mapping classes with multiplier $1$ form the \emph{marked subgroup} $\mathrm{Map}_{p_k}(\mathcal{S}_n,e_{(0,0,0)})$, that is, the subgroup that fixes $e_{(0,0,0)}$ modulo $\bar N$ in $H_1(\mathcal{S}_n,\mathbb{Z}_k)$. Let $\mathrm{Map}(\mathcal{S}_n)[k]$ be the level-$k$ subgroup, that is, the kernel of the action of $\mathrm{Map}(\mathcal{S}_n)$ on $H_1(\mathcal{S}_n,\mathbb{Z}_k)$. As an application of Theorem~\ref{thm:liftcriteria_1}, we obtain the following normal series.

\begin{thm*}\label{thm:normal_S2_1}
For $n\geq1$ and $k\geq2$, there is a normal series
\[
1\triangleleft\mathrm{Map}(\mathcal{S}_n)[k]\triangleleft \mathrm{Map}_{p_k}(\mathcal{S}_n,e_{(0,0,0)})\triangleleft \mathrm{LMap}_{p_k}(\mathcal{S}_n),
\qquad
\mathrm{LMap}_{p_k}(\mathcal{S}_n)/\mathrm{Map}_{p_k}(\mathcal{S}_n,e_{(0,0,0)})\cong\mathbb{Z}_k^\times,
\]
and the distinct cosets of $\mathrm{Map}_{p_k}(\mathcal{S}_n,e_{(0,0,0)})$ in $\mathrm{LMap}_{p_k}(\mathcal{S}_n)$ are represented by the mapping classes $\varphi_\ell$, $\ell\in\mathbb{Z}_k^\times$, of Theorem~\ref{thm:generation_1}.
Moreover, $\mathrm{LMap}_{p_k}(\mathcal{S}_n)$ and $\mathrm{Map}_{p_k}(\mathcal{S}_n,e_{(0,0,0)})$ are open and closed subgroups of $\mathrm{Map}(\mathcal{S}_n)$.
\end{thm*}

Theorem~\ref{thm:normal_S2_1} follows from Proposition~\ref{thm:normal_S2} and Lemma~\ref{lem:open_liftable}. On the block spanned by $e_{(0,0,0)}$ and $e_{(0,0,1)}$, the three subgroups in this series are cut out by the congruence conditions defining $\Gamma(k)$, $\Gamma_1(k)$, and $\Gamma_0(k)$ in $\mathrm{SL}(2,\mathbb{Z})$. For $\mathcal{S}_1$, the hyperelliptic involution $\iota$ (see Figure~\ref{fig:gen_ss1}) acts on homology as $-\mathrm{id}$, and for $k\geq3$, the subgroup $\langle\mathrm{Map}_{p_k}(\mathcal{S}_1,e_{(0,0,0)}),\iota\rangle$ refines this series by a quotient of order two. In particular, we have $\mathrm{LMap}_{p_k}(\mathcal{S}_1)=\langle\mathrm{Map}_{p_k}(\mathcal{S}_1,e_{(0,0,0)}),\iota\rangle$ if and only if $k\in\{2,3,4,6\}$ (see Corollaries~\ref{cor:normser_i} and~\ref{cor:normexte_lift}). However, for $n\geq2$, no mapping class acts on homology as $-\mathrm{id}$\rev{, since $f_\#$ permutes the classes in $N$ of the curves that cut off single ends, and these classes are nonzero}.

Finally, in Section~\ref{sec:inf_cover}, we consider the regular cover $p_\infty\colon\mathcal{S}_\infty\to\mathcal{S}_1$ with deck transformation group $\mathbb{Z}$ whose monodromy is given by $c\mapsto\hat i(a_{(0,0)},[c])$ (see Figure~\ref{fig:infi_S_inf}). Let $\mathrm{Stab}_{\mathrm{Map}(\mathcal{S}_{1})}(e_{(0,0,0)})$ be the stabilizer of $e_{(0,0,0)}\in H_1(\mathcal{S}_1,\mathbb{Z})$, and let $\mathcal I(\mathcal{S}_1)$ be the Torelli group. \rev{This is the analogue for $\mathcal{S}_1$ of the infinite-sheeted cover of a closed surface by the infinite ladder surface considered in~\cite[Theorem~3]{deyGen}.} As a final application of our methods, we establish the following.

\begin{thm*}\label{thm:infinite_1}
The liftable mapping class group of $p_\infty$ satisfies
\[
\mathrm{LMap}_{p_\infty}(\mathcal{S}_1)=\bigcap_{k\geq2}\mathrm{LMap}_{p_k}(\mathcal{S}_1)=\{f\in\mathrm{Map}(\mathcal{S}_1):\ f_\#(e_{(0,0,0)})=\pm e_{(0,0,0)}\},
\]
and it is an open and closed subgroup of $\mathrm{Map}(\mathcal{S}_1)$ with a normal series
\[
1\triangleleft\mathcal I(\mathcal{S}_1)\triangleleft\mathrm{Stab}_{\mathrm{Map}(\mathcal{S}_{1})}(e_{(0,0,0)})\triangleleft\mathrm{LMap}_{p_\infty}(\mathcal{S}_1),
\]
whose last quotient has order two and is generated by the image of $\iota$. Moreover, $\mathrm{LMap}_{p_\infty}(\mathcal{S}_1)$ is topologically generated by the nine elements of $\mathcal D\cup\{\Phi,\iota\}$, where $\mathcal D$ is the set in Theorem~\ref{thm:generation_1}.
\end{thm*}
Theorem~\ref{thm:infinite_1} follows from Proposition~\ref{prop:UMap} and Corollaries~\ref{cor:UMap_gen} and ~\ref{cor:UMap_series}.

\section{Preliminaries}\label{sec:prelim}
In this section, we recall some basic facts about big mapping class groups and the homology of surfaces of infinite type, and we fix the notation for the cover $p_k$ that we will use throughout the paper. We then derive homological criteria for liftability under $p_k$, and we discuss their consequences.

\subsection{Mapping class groups and topological generation}\label{sec:Mapping_group}\label{sec:top_gen}
Let $S$ be a connected orientable surface of infinite type, and let $\map=\homeo/\mathrm{Homeo}_0(S)$ be its mapping class group. With the quotient topology induced by the compact-open topology on $\homeo$, the group $\map$ is a Polish group, and a basis of neighborhoods of the identity is given by the pointwise stabilizers of finite sets of isotopy classes of simple closed curves~\cite{big}. A subset of $\map$ is said to \emph{topologically generate} $\map$ if the subgroup it generates is dense. The pure mapping class group $\mathrm{PMap}(S)$ is the subgroup of $\map$ that acts trivially on the space of ends of $S$. We will require the following facts about topological generation. If $S$ has at most one nonplanar end, then the compactly supported mapping classes are dense in $\mathrm{PMap}(S)$~\cite{TGen1}. If $S$ has $n$ nonplanar ends with $2\le n<\infty$, then $\mathrm{PMap}(S)$ is generated by the closure of the compactly supported mapping classes together with $n-1$ commuting handle shifts~\cite{TGen2}. We also note that finite topological generating sets of $\mathrm{Map}(\mathcal{S}_n)$ were obtained in~\cite{ABGPY2026}.

\subsection{Homology of surfaces of infinite type}\label{sec:homology}
    The \emph{algebraic intersection number} $\hat{i}$ defines a bilinear alternating form on the first
    homology group $H_1(S;\mathbb{Z})$, whose \emph{radical} is
    \[
    N=\{\alpha\in H_1(S;\mathbb Z):\hat i(\alpha,\beta)=0
    \text{ for every }\beta\in H_1(S;\mathbb Z)\}.
    \]
    For a connected orientable surface without boundary, we have $N=0$ if and only if
    $|\mathrm{Ends}(S)|\le1$. Note that a separating curve is nonzero in homology precisely when
    neither of its complementary components has compact closure. In particular, a nonzero class
    represented by a simple closed curve lies in $N$ precisely when that curve is separating.
    The boundaryless hypothesis is essential here, as a boundary component of a
    noncompact surface can represent a nonzero radical class even when the surface has only one end.
    We will use the following notion of a basis, which is adapted to surfaces of infinite type
    (see~\cite{BigHomology}).
    \begin{definition}[Geometric homology basis]
    Let $S$ be a surface, and let $\hat{i}(\cdot,\cdot)$ denote the algebraic
    intersection number of curves. A \emph{geometric homology basis} for $S$ is a
    basis
    \[
    \{\alpha_i,\beta_i\}_{i\in I}\ \cup\ \{\gamma_j\}_{j\in J}
    \]
    of $H_1(S;\mathbb{Z})$, where the $\alpha_i,\beta_i,\gamma_j$ are all simple
    closed curves on $S$, with the following properties.
    \begin{enumerate}
    \item[(i)] $\{\gamma_j\}_{j\in J}$ is a basis for the radical of
    $H_1(S;\mathbb{Z})$ (with respect to the algebraic intersection form $\hat{i}$).
    \item[(ii)] $\hat{i}(\alpha_j,\alpha_k)=\hat{i}(\beta_j,\beta_k)=0$
    for all $j,k\in I$.
    \item[(iii)] $\hat{i}(\alpha_j,\beta_k)=\delta_{jk}$ for all $j,k\in I$.
    \item[(iv)] for every compact subset $K\subset S$, only finitely many of the
    curves $\{\alpha_i,\beta_i,\gamma_j\}$ intersect $K$.
    \end{enumerate}
    \end{definition}

    \begin{lemma}[{\cite[Lemma~A.2]{BigHomology}}]\label{lem:existence}
    Every surface $S$ admits a geometric homology basis.
    \end{lemma}
    Given a geometric homology basis, let $R$ be the subgroup of $H_1(S;\mathbb{Z})$ generated by
    $\{\alpha_i,\beta_i\}_{i\in I}$. Then we have $H_1(S;\mathbb{Z})=R\oplus N$, and this decomposition is
    orthogonal with respect to $\hat{i}$. Since every $f\in\mathrm{Map}(S)$ preserves $\hat{i}$, the induced map
    $f_{\#}$ satisfies $f_{\#}(N)=N$. However, we note that $R$ is not $f_{\#}$-invariant in general.

We now recall the action of Dehn twists on homology. For a simple closed curve $c$, the left-handed Dehn twist
$T_c$ acts on homology by (see~\cite[Proposition~6.3]{pri})
\begin{equation}\label{eq:twist-action}
(T_c)_{\#}(x) = x + \hat{i}(c, x)\, [c],\qquad x\in H_1(\mathcal{S}_n,\mathbb{Z}).
\end{equation}
We will use this convention throughout the paper. In particular, with the notation of
Section~\ref{sec:cover_notation}, the twists $T_{a_{(0,0)}}$ and $T_{b_{(0,0)}}$ fix $e_j$ for
$j\notin\{(0,0,0),(0,0,1)\}$, and they act on $\langle e_{(0,0,0)},e_{(0,0,1)}\rangle$ by
\[
\Psi(T_{a_{(0,0)}})=\begin{pmatrix}1&1\\0&1\end{pmatrix},
\qquad
\Psi(T_{b_{(0,0)}}^{m})=\begin{pmatrix}1&0\\-m&1\end{pmatrix}\quad(m\in\mathbb{Z}).
\]

\subsection{The cyclic cover and its homology coordinates}\label{sec:cover_notation}
\begin{figure}[htbp]
    \centering
   \begin{subfigure}[b]{0.45\textwidth}
        \centering
        \begin{tikzpicture}
           
            \node[anchor=south west,inner sep=0] (image) at (0,0) {\includegraphics[width=0.9\linewidth]{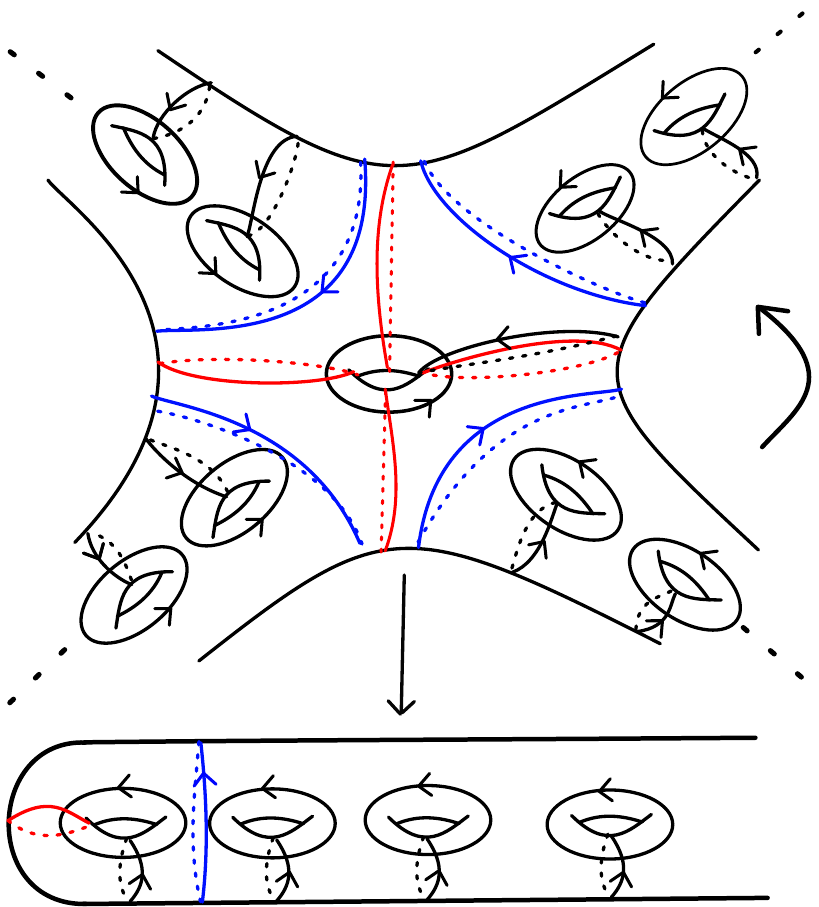}};

            \begin{scope}[x={(image.south east)},y={(image.north west)}]
                
                \node at (0.08, 0.7) {$\mathcal{S}_{4}$};
                \node at (0.2, 0.22) {$\mathcal{S}_{1}$};
                \node at (0.55, 0.25) {$p_4$};
                \node at (1.04, 0.6) {$\frac{2\pi}{4}$};

                \node at (0.84, 0.63) {$\bar{a}_{(0,0)}$};
                \node at (0.53, 0.67) {$\bar{b}_{(0,0)}$};
                \node at (0.92, 0.7) {$\bar{a}_{(1,1)}$};
                \node at (0.62, 0.8) {$\bar{b}_{(1,1)}$};
                \node at (0.999, 0.8) {$\bar{a}_{(2,1)}$};
                \node at (0.86, 0.95) {$\bar{b}_{(2,1)}$};

                \node at (0.38, 0.9) {$\bar{a}_{(1,2)}$};
                \node at (0.26, 0.67) {$\bar{b}_{(1,2)}$};
                \node at (0.26, 0.95) {$\bar{a}_{(2,2)}$};
                \node at (0.16, 0.77) {$\bar{b}_{(2,2)}$};

                \node at (0.15, -0.03) {$a_{(0,0)}$};
                \node at (0.15, 0.16) {$b_{(0,0)}$};
                \node at (0.35, -0.03) {$a_{(1,1)}$};
                \node at (0.35, 0.16) {$b_{(1,1)}$};
                \node at (0.55, -0.03) {$a_{(2,1)}$};
                \node at (0.55, 0.16) {$b_{(2,1)}$};
                \node at (0.75, -0.03) {$a_{(3,1)}$};
                \node at (0.75, 0.16) {$b_{(3,1)}$};
                
                \node at (0.54,0.87) {$\bar \gamma_{1}$};
                \node at (0.47,0.857) {$\bar \gamma_{2}$};
                \node at (0.45,0.35) {$\bar \gamma_{3}$};
                \node at (0.535,0.36) {$\bar \gamma_{4}$};

                \node at (0.24,-0.018) {$\gamma_{1}$};

            \end{scope}
        \end{tikzpicture}
        \caption{The cover $p_4: \mathcal{S}_{4} \to \mathcal{S}_1$.}
        \label{fig:S_1-cover}
    \end{subfigure}
    \ \
   \begin{subfigure}[b]{0.5\textwidth}
        \centering
        \begin{tikzpicture}
            \node[anchor=south west,inner sep=0] (image) at (0,0) {\includegraphics[width=1.0\linewidth]{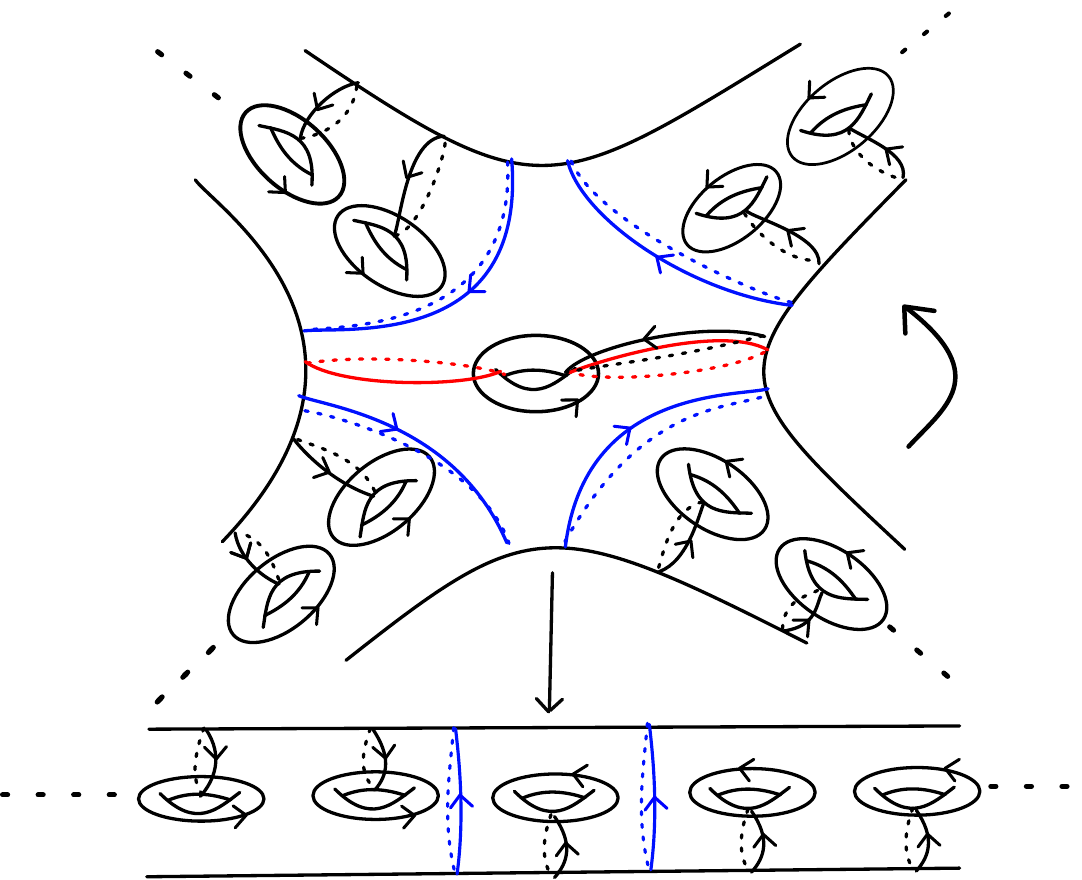}};

            \begin{scope}[x={(image.south east)},y={(image.north west)}]

                 \node at (0.2, 0.7) {$\mathcal{S}_{4}$};
                   \node at (0.25, 0.22) {$\mathcal{S}_{2}$};
                \node at (0.55, 0.25) {$p_2$};
                \node at (0.92, 0.6) {$\frac{2\pi}{2}$};

                \node at (0.78, 0.63) {$\bar{a}_{(0,0)}$};
                \node at (0.53, 0.67) {$\bar{b}_{(0,0)}$};
                \node at (0.83, 0.7) {$\bar{a}_{(1,1)}$};
                \node at (0.69, 0.85) {$\bar{b}_{(1,1)}$};
                \node at (0.91, 0.8) {$\bar{a}_{(2,1)}$};
                \node at (0.8, 0.95) {$\bar{b}_{(2,1)}$};

                \node at (0.42, 0.9) {$\bar{a}_{(1,2)}$};
                \node at (0.34, 0.67) {$\bar{b}_{(1,2)}$};
                \node at (0.33, 0.95) {$\bar{a}_{(2,2)}$};
                \node at (0.25, 0.77) {$\bar{b}_{(2,2)}$};

                \node at (0.35, 0.2) {$a_{(1,2)}$};
                \node at (0.35, 0.04) {$b_{(1,2)}$};
                \node at (0.55, -0.03) {$a_{(0,0)}$};
                \node at (0.48, 0.14) {$b_{(0,0)}$};
                \node at (0.75, -0.03) {$a_{(1,1)}$};
                \node at (0.75, 0.14) {$b_{(1,1)}$};
                \node at (0.43, -0.03) {$ \gamma_{1}$};
                \node at (0.62, -0.03) {$ \gamma_{2}$};
                
                \node at (0.54,0.85) {$\bar \gamma_{1}$};
                \node at (0.495,0.857) {$\bar \gamma_{2}$};
                \node at (0.48,0.33) {$\bar \gamma_{3}$};
                \node at (0.55,0.34) {$\bar \gamma_{4}$};

            \end{scope}
        \end{tikzpicture}
        \caption{The cover $p_2: \mathcal{S}_{4} \to \mathcal{S}_2$.}
        \label{fig:S_2-cover}
    \end{subfigure}
    \caption{Regular cyclic covers of $\mathcal{S}_1$ and $\mathcal{S}_2$ by $\mathcal{S}_4$.}
    \label{fig:both-covers-infinite}
\end{figure}

Put $n_k=kn$. Throughout this paper, we will use the following geometric homology bases for the cover $p_k$
introduced in Section~\ref{sec:intro}. Let the geometric homology bases of $H_1(\mathcal{S}_{n_k},\mathbb{Z})$ and
$H_1(\mathcal{S}_n,\mathbb{Z})$ be given by
  \[\{\bar{a}_{(0,0)},\bar{b}_{(0,0)}\} \cup \{\bar{a}_{(i,j)},\bar{b}_{(i,j)}\}_{i\in \mathbb{N}, j\in
  \{1,2,\dots,n_k\}}\cup \{\bar{\gamma}_m\}_{1\leq m\leq n_k-1},\]
  and
 \[\{a_{(0,0)},b_{(0,0)}\} \cup \{a_{(i,j)},b_{(i,j)}\}_{i\in \mathbb{N}, j\in \{1,2,\dots,n\}}\cup
 \{\gamma_m\}_{1\leq m\leq n-1},\]
 respectively, as shown in Figure~\ref{fig:both-covers-infinite}, where $\gamma_1+\cdots+\gamma_{n}=0$ in
 $H_1(\mathcal{S}_n,\mathbb{Z})$ and $\bar{\gamma}_1+\cdots+\bar{\gamma}_{n_k}=0$ in
 $H_1(\mathcal{S}_{n_k},\mathbb{Z})$. For a homeomorphism (or mapping class)
 $f$, let $f_*$ and $f_{\#}$ denote the homomorphisms induced by $f$ on the fundamental group and on the first
 homology group, respectively. By identifying $\pi_1(\mathcal{S}_{n_k})$ with the subgroup
 $(p_k)_*(\pi_1(\mathcal{S}_{n_k}))<\pi_1(\mathcal{S}_n)$, we will assume that the induced map $(p_k)_{\#}\colon
 H_1(\mathcal{S}_{n_k},\mathbb{Z})\to H_1(\mathcal{S}_n,\mathbb{Z})$ is given by
\begin{align}
\bar{a}_{(0,0)} &\longmapsto a_{(0,0)}, \nonumber\\
\bar{b}_{(0,0)} &\longmapsto k\,b_{(0,0)}, \nonumber\\
\bar{a}_{(i,j)}
&\longmapsto
a_{\left(i,\,((j-1)\bmod n)+1\right)}, \nonumber\\
\bar{b}_{(i,j)}
&\longmapsto
b_{\left(i,\,((j-1)\bmod n)+1\right)},
\qquad i\in\mathbb N,\; j\in\{1,\ldots,n_k\}, \nonumber\\
\bar{\gamma}_j
&\longmapsto
\gamma_{((j-1)\bmod n)+1},
\qquad j\in\{1,\ldots,n_k\}.
\label{eq:induced-map}
\end{align}
We consider the indexing set
\[
\begin{split}
\mathcal I={}&\{(0,0,0),(0,0,1)\}
\cup\{(i,j,0),(i,j,1):i\in\mathbb N,\ 1\le j\le n\}\\
&\cup\{(0,0,m+2):1\le m\le n-1\},
\end{split}
\]
with the dictionary order. We denote the homology classes of the geometric homology basis
\[\{a_{(0,0)},b_{(0,0)}\} \cup \{a_{(i,j)},b_{(i,j)}\}_{i\in \mathbb{N}, j\in \{1,2,\dots,n\}}\cup
\{\gamma_m\}_{1\leq m\leq n-1}\]
 of $H_1(\mathcal{S}_n,\mathbb{Z})$ by the standard unit vectors
\[\{e_{(0,0,0)},e_{(0,0,1)}\}\cup\{e_{(i,j,0)},e_{(i,j,1)}\}_{i\in \mathbb{N}, j\in \{1,2,\dots,n\}}\cup
\{e_{(0,0,m+2)}\}_{1\leq m\leq n-1},\] respectively, where for $t\in\mathcal{I}$, the vector
$e_t\in\mathbb{Z}^{(\mathcal{I})}=\bigoplus_{\mathcal{I}}\mathbb{Z}$ has $1$ in the $t$-th coordinate and $0$
elsewhere. We will use the same symbols for their images in $H_1(\mathcal{S}_n,\mathbb{Z}_k)$. Let
$\Psi\colon\mathrm{Map}(\mathcal{S}_n)\to \mathrm{Aut}(H_1(\mathcal{S}_n,\mathbb{Z}))$, $f\mapsto f_{\#}$,
denote the action on homology. Note that its image preserves the algebraic intersection form. For a closed
surface $S_g$ of genus $g$, it is well known that $\Psi(\mathrm{Mod}(S_g))=\mathrm{Sp}(2g,\mathbb{Z})$, and for
the Loch Ness monster $\mathcal{S}_1$, we have
$\Psi(\mathrm{Map}(\mathcal{S}_1))=\mathrm{Sp}(\mathbb{N},\mathbb{Z})$~\cite{BigHomology}. For $n\geq 2$, the
form has a nontrivial radical, and $\Psi(\mathrm{Map}(\mathcal{S}_n))$ is described in~\cite{BigHomology}.
For $f\in \mathrm{Map}(\mathcal{S}_n)$, we identify $\Psi(f)$ with the matrix $(d_{ij})_{\mathcal{I}\times
\mathcal{I}}$ defined by $f_{\#}(e_j)=\sum_{i\in\mathcal{I}}d_{ij}e_i$, where each column has finite support. Let
$\Psi_k$ denote the composition of $\Psi$ with the reduction map
$\mathrm{Aut}(H_1(\mathcal{S}_n,\mathbb{Z}))\to \mathrm{Aut}(H_1(\mathcal{S}_n,\mathbb{Z}_k))$. We will require the
following lemma, which describes the cover $p_k$ in terms of the algebraic intersection form.

\begin{lemma}\label{lem:exactseq}
For the regular $k$-sheeted cyclic cover $p_k\colon \mathcal{S}_{n_k} \to \mathcal{S}_n$, there is a short
exact sequence
\begin{equation}
1 \longrightarrow \pi_1(\mathcal{S}_{n_k}) \xrightarrow{\ (p_k)_* \ } \pi_1(\mathcal{S}_n) \xrightarrow{\
\Upsilon \ } \mathbb{Z}_k \longrightarrow 1,
\end{equation}
where $\rev{\Upsilon}(c)=\hat{i}(a_{(0,0)},[c]) \pmod k$.
\end{lemma}
\begin{proof}
Since $p_k$ is a regular cover with deck transformation group $\mathbb{Z}_k$, the subgroup
$(p_k)_*(\pi_1(\mathcal{S}_{n_k}))$ is normal with quotient $\mathbb{Z}_k$. Moreover, by~\eqref{eq:induced-map}, its
image in $H_1(\mathcal{S}_n,\mathbb{Z})$ is the kernel of $x\mapsto \hat{i}(a_{(0,0)},x)\bmod k$.
\end{proof}

\subsection{\texorpdfstring{Criteria for liftability in $\mathrm{LMap}_{p_k}(\mathcal{S}_n)$}{Criteria for
liftability in the Liftable Mapping Class Group}}\label{sec:cri_lift}
Let $f\in \mathrm{Map}(\mathcal{S}_n)$, and recall the notation from Section~\ref{sec:cover_notation}. In this subsection, using the fact that our covering action is cyclic, we obtain a homological criterion for the liftability of $f$ under $p_k$.

\begin{theorem}\label{thm:liftcriteria}
    
    For $f\in \mathrm{Map}(\mathcal{S}_n)$, the following statements are equivalent.
    \begin{enumerate}[(i)]
        \item $f\in \mathrm{LMap}_{p_k}(\mathcal{S}_n)$.
        \item $\Psi(f):=(d_{ij})_{\mathcal{I}\times \mathcal{I}}$, where $k\mid d_{(0,0,1)j}$ for all $j\in \mathcal{I}\setminus \{(0,0,1)\}$ and $\operatorname{gcd}(d_{(0,0,1)(0,0,1)}, k)=1$.
        \item $\Psi_k(f):=(e_{ij})_{\mathcal{I}\times \mathcal{I}}$, where $e_{(0,0,1)j}=0$ for all $j\in
        \mathcal{I}\setminus \{(0,0,1)\}$ and $e_{(0,0,1)(0,0,1)}\in \mathbb{Z}_k^\times$.
        \item {$f \in \mathrm{Stab}_{\mathrm{Map}(\mathcal{S}_n)}\big(\{\ell e_{(0,0,0)}+\bar N : \ell \in
        \mathbb{Z}_k^{\times}\}\big)$.}
    \end{enumerate}
    In particular, for $n=1$ we have $\bar N=0$, and $f\in \mathrm{LMap}_{p_k}(\mathcal{S}_1)$ if and only if
    \[f \in \mathrm{Stab}_{\mathrm{Map}(\mathcal{S}_1)}\big(\{\ell e_{(0,0,0)} : \ell \in
    \mathbb{Z}_k^{\times}\}\big).\]
\end{theorem}
\begin{proof}
    $(i) \Longleftrightarrow (ii)$ Let $\Upsilon\colon \pi_1(\mathcal{S}_n) \to \mathbb{Z}_k$ be the
    epimorphism of Lemma~\ref{lem:exactseq}, so that $\ker(\Upsilon)=(p_k)_*(\pi_1(\mathcal{S}_{n_k}))$. By the
    lifting criterion, we have $f\in \mathrm{LMap}_{p_k}(\mathcal{S}_n)$ if and only if $f$ is represented by a
    homeomorphism $F\in \mathrm{Homeo}^+(\mathcal{S}_{n})$ with $F_*(\ker\Upsilon)=\ker\Upsilon$. (Since
    $\ker\Upsilon$ is normal, the choice of base points is irrelevant.) Since $\mathbb{Z}_k$ is abelian,
    $\ker\Upsilon$ contains the commutator subgroup, and so this condition is equivalent to
    $F_\#(\ker\bar{\Upsilon})\subseteq \ker\bar{\Upsilon}$, where $\bar{\Upsilon}\colon
    H_1(\mathcal{S}_n,\mathbb{Z})\to\mathbb{Z}_k$ is the induced map. Note that, as $\ker\bar\Upsilon$ has finite index
    $k$ and $F_\#$ is an automorphism, this inclusion is automatically an equality. By~\eqref{eq:induced-map}, we have
\[
\ker\bar{\Upsilon}=\langle
e_{(0,0,0)},\,ke_{(0,0,1)},\,e_{(0,0,3)},\ldots,e_{(0,0,n+1)},\,e_{(i,j,0)},e_{(i,j,1)} :
i\in\mathbb{N},\,1\le j\le n\rangle .
\]
Observe that $d_{(0,0,1)j}$ is the $e_{(0,0,1)}$-coordinate of $f_{\#}(e_j)$. Thus, the inclusion
$f_\#(\ker\bar\Upsilon)\subseteq\ker\bar\Upsilon$ holds if and only if $k\mid d_{(0,0,1)j}$ for all
$j\neq(0,0,1)$. In this case, $f_\#$ induces an automorphism of $H_1/\ker\bar\Upsilon\cong\mathbb{Z}_k$, which
is multiplication by $d_{(0,0,1)(0,0,1)}$, and so $\gcd(d_{(0,0,1)(0,0,1)},k)=1$. The equivalence $(ii)
\Longleftrightarrow (iii)$ is apparent.

\noindent$(i) \Longleftrightarrow (iv)$ Recall that $\bar\Upsilon(x)=\hat{i}(a_{(0,0)},x)\pmod{k}$ for $x\in
H_1(\mathcal{S}_n,\mathbb{Z})$. As shown above, we have
\[f \in \mathrm{LMap}_{p_k}(\mathcal{S}_n) \iff f_{\#}(\ker\bar{\Upsilon})=\ker\bar{\Upsilon}.\]
Since $f_{\#}$ is an automorphism of $H_1(\mathcal{S}_n,\mathbb{Z})$, this is equivalent to
$\ker(\bar{\Upsilon}\circ f_{\#}^{-1})=\ker\bar{\Upsilon}$. Since two surjective homomorphisms
$H_1(\mathcal{S}_n,\mathbb{Z})\to \mathbb{Z}_k$ with the same kernel differ by an automorphism of
$\mathbb{Z}_k$, this holds if and only if $\bar{\Upsilon}\circ f_{\#}^{-1}=\ell\,\bar{\Upsilon}$ for some
$\ell\in\mathbb{Z}_k^\times$. Furthermore, since $f_\#$ preserves $\hat i$, we obtain
\begin{align*}
\bar{\Upsilon}\circ f_{\#}^{-1}
    = \ell\,\bar{\Upsilon}
&\iff
\bar{\Upsilon}\!\left(f_{\#}^{-1}(x)\right)
    =
\ell\,\bar{\Upsilon}(x)
\qquad
\forall\,x\in H_1(\mathcal{S}_n,\mathbb{Z})\\
&\iff
\hat{i}\!\left(a_{(0,0)},f_{\#}^{-1}(x)\right)
    \equiv
\ell\,\hat{i}\!\left(a_{(0,0)},x\right)\pmod k
\qquad
\forall\,x\in H_1(\mathcal{S}_n,\mathbb{Z})\\
&\iff
\hat{i}\!\left(f_{\#}(a_{(0,0)})-\ell\,a_{(0,0)},x\right)
    \equiv 0 \pmod k
\qquad
\forall\,x\in H_1(\mathcal{S}_n,\mathbb{Z}).
\end{align*}
\noindent\emph{Claim.} The last condition holds if and only if $f_{\#}(e_{(0,0,0)})\in\ell\,e_{(0,0,0)}+\bar
N$ in $H_1(\mathcal{S}_n,\mathbb{Z}_k)$.

To see this, we write $f_{\#}(a_{(0,0)})-\ell
a_{(0,0)}=\sum_{(i,j)}\alpha_{(i,j)}a_{(i,j)}+\sum_{(i,j)}\beta_{(i,j)}b_{(i,j)}+\sum_{m}c_{m}\gamma_{m}$,
where $(i,j)$ runs over $(0,0)$ and $\mathbb{N}\times\{1,\dots,n\}$. By pairing with $x=b_{(i,j)}$ (resp.\ $x=a_{(i,j)}$), we obtain $\alpha_{(i,j)}\equiv 0$ (resp.\ $\beta_{(i,j)}\equiv0$) $\pmod k$ for all $(i,j)$, while pairing
with elements of $N$ gives no condition. Thus, the condition holds if and only if $f_{\#}(a_{(0,0)})-\ell
a_{(0,0)}\in N+kH_1(\mathcal{S}_n,\mathbb{Z})$, which proves the claim. Finally, for $n=1$, we have $N=0$, and so the
condition reads $f_{\#}(e_{(0,0,0)})=\ell e_{(0,0,0)}$ in $H_1(\mathcal{S}_1,\mathbb{Z}_k)$.
\end{proof}

Let $\mathcal I(\mathcal S_n)=\ker\Psi$ denote the Torelli group, and let $\mathrm{Map}(\mathcal{S}_n)[k]=\ker(\Psi_k)$ denote the level-$k$ subgroup of $\mathrm{Map}(\mathcal{S}_n)$. The following corollary is an immediate consequence of Theorem~\ref{thm:liftcriteria}.
\begin{cor}\label{cor:intesection_lmap}
For $n\ge1$ and $k,\ell\ge2$, we have
\begin{enumerate}[(i)]
    \item $\mathrm{Map}(\mathcal{S}_n)[k] \triangleleft \mathrm{LMap}_{p_k}(\mathcal{S}_n).$
    \item $\mathrm{LMap}_{p_k}(\mathcal{S}_n)\cap\mathrm{LMap}_{p_\ell}(\mathcal{S}_n)=\mathrm{LMap}_{p_d}(\mathcal{S}_n)$, where $d=\mathrm{lcm}(k,\ell)$.
\end{enumerate}
\end{cor}

\subsection{\texorpdfstring{Criteria for $\mathrm{Map}_{p_k}(\mathcal{S}_1,e_{(0,0,0)})$}{Criteria for the Marked Mapping Class Group}}\label{sec:cri_stab}
Let $\mathrm{Map}_{p_k}(\mathcal{S}_1,e_{(0,0,0)})$ be the stabilizer in $\mathrm{Map}(\mathcal{S}_1)$ of $e_{(0,0,0)}\in H_1(\mathcal{S}_1,\mathbb{Z}_k)$. \rev{We now} describe this subgroup in terms of the matrix $\Psi(f)$.
\begin{theorem}\label{thm:stab_e}
    For $f\in \mathrm{Map}(\mathcal{S}_1)$, the following statements are equivalent.
    \begin{enumerate}[(i)]
        \item $f\in \mathrm{Map}_{p_k}(\mathcal{S}_1,e_{(0,0,0)})$.
        \item $\Psi(f)=(d_{ij})_{\mathcal{I}\times \mathcal{I}}$, where $k\mid d_{(0,0,1)j}$ and $k\mid d_{i(0,0,0)}$ for all $i,j\in \mathcal{I}$ with $i\neq(0,0,0)$ and $j\neq(0,0,1)$, and $d_{(0,0,1)(0,0,1)}\equiv d_{(0,0,0)(0,0,0)}\equiv1\pmod{k} $.
        \item $\Psi_k(f)=(e_{ij})_{\mathcal{I}\times \mathcal{I}}$, where $e_{(0,0,1)j}=e_{i(0,0,0)}=0$ for all $i,j\in \mathcal{I}$ with $i\neq(0,0,0)$ and $j\neq(0,0,1)$, and $e_{(0,0,1)(0,0,1)}=e_{(0,0,0)(0,0,0)}=1$.
    \end{enumerate}
\end{theorem}
\begin{proof}
    Let $D=\Psi(f)=(d_{ij})_{\mathcal{I}\times \mathcal{I}}$, and let $D'$ be its reduction modulo $k$. First, suppose that $D'(e_{(0,0,0)})=e_{(0,0,0)}$. Then the first column of $D'$ is $[1,0,0,\dots]^T$. Moreover, since $f$ preserves the algebraic intersection form, $D'$ preserves the form whose Gram matrix is

        \[
        \hat{i}
        =
        \begin{pmatrix}
        J &  0\\
        0 &  J_\infty\\
        \end{pmatrix},
        \]
 where
         $J=\begin{pmatrix}
        0 & 1\\
        -1 & 0
        \end{pmatrix}$
        and
        $J_\infty=
        \bigoplus_{i=1}^{\infty}
        \begin{pmatrix}
        0 & 1\\
        -1 & 0
        \end{pmatrix}.
        $ Thus, $\hat{i}(e_{(0,0,0)},D'e_j)=\hat{i}(D'^{-1}e_{(0,0,0)},e_j)=\hat{i}(e_{(0,0,0)},e_j)$, that is, the second row of $D'$ is $[0,1,0,0,\dots]$. This proves $(i) \Longrightarrow (iii)$. Conversely, $(iii)\Longrightarrow(i)$ follows since the first column of $D'$ is $D'(e_{(0,0,0)})$. Finally, the equivalence $(ii) \Longleftrightarrow (iii)$ is apparent.
\end{proof}

\subsection{The unit quotient and its representatives}\label{sec:normal_series}
By Theorem~\ref{thm:liftcriteria}(iv), each $f\in\mathrm{LMap}_{p_k}(\mathcal S_n)$ has a \emph{multiplier} $\ell_f\in\mathbb Z_k^\times$ such that
\[
f_\#(e_{(0,0,0)})\in\ell_f\,e_{(0,0,0)}+\bar N\quad\text{in } H_1(\mathcal S_n,\mathbb Z_k).
\]
Since $H_1(\mathcal S_n;\mathbb Z)=R\oplus N$ and $e_{(0,0,0)}$ is a basis vector of $R$ (see Section~\ref{sec:homology}), the relation $(\ell-\ell')e_{(0,0,0)}\in\bar N$ forces $\ell=\ell'$ in $\mathbb Z_k$. \rev{So} the multiplier is unique. Moreover, since $f_\#(\bar N)=\bar N$, the map $f\mapsto\ell_f$ defines a homomorphism $\mathrm{LMap}_{p_k}(\mathcal S_n)\to\mathbb Z_k^\times$, which we call the \emph{multiplier homomorphism}. Its kernel is the \emph{marked subgroup}
\[
\operatorname{Map}_{p_k}(\mathcal S_n,e_{(0,0,0)})=\{f\in\mathrm{Map}(\mathcal S_n):\ f_\#(e_{(0,0,0)})\in e_{(0,0,0)}+\bar N\ \text{ in } H_1(\mathcal S_n,\mathbb Z_k)\}.
\]
For $n=1$, we have $\bar N=0$, and so this is the group of Section~\ref{sec:cri_stab}.
For each $\ell\in\mathbb Z_k^\times$, we choose integer representatives $\ell,\bar\ell$
with $\ell\bar\ell\equiv1\pmod k$, and we set
\[
\varphi_\ell=T_{b_{(0,0)}}^{\bar\ell-1}T_{a_{(0,0)}}^{-1}T_{b_{(0,0)}}^{\ell-1},
\qquad S''_k=\{\varphi_\ell:\ell\in\mathbb Z_k^\times\}.
\]
Thus, we have the following.
\begin{prop}\label{cor:normal_S1}\label{thm:normal_S2}\label{cor:coset_psi_k}
For $n\ge1$ and $k\ge2$, there is a normal series
\[
1\triangleleft\mathrm{Map}(\mathcal S_n)[k]\triangleleft\operatorname{Map}_{p_k}(\mathcal S_n,e_{(0,0,0)})
\triangleleft\mathrm{LMap}_{p_k}(\mathcal S_n),
\]
and $\mathrm{LMap}_{p_k}(\mathcal S_n)/\operatorname{Map}_{p_k}(\mathcal S_n,e_{(0,0,0)})\cong\mathbb Z_k^\times$.
The elements of $S''_k$ represent its distinct cosets.
\end{prop}
\begin{proof}
By~\eqref{eq:twist-action}, the twists $T_{a_{(0,0)}}$ and $T_{b_{(0,0)}}$ fix every basis vector other than $e_{(0,0,0)}$ and $e_{(0,0,1)}$, and the first symplectic block of $\Psi_k(\varphi_\ell)$ is
\[
\begin{pmatrix}\ell&-1\\0&\bar\ell\end{pmatrix}.
\]
Thus, $\varphi_\ell$ has multiplier $\ell$, and so the multiplier homomorphism is surjective and
$S''_k$ gives the asserted representatives. Finally, since the level-$k$ subgroup is the kernel of $\Psi_k$, it is normal
and lies in the marked subgroup, which proves the assertion about the normal series.
\end{proof}
\subsection{Hyperelliptic involution and normal series}
Let $\iota\in\mathrm{Map}(\mathcal{S}_1)$ denote the hyperelliptic involution given by the $\pi$-rotation
about the axis passing through all the handles (see Figure~\ref{fig:gen_ss1}), and let $I_{\mathcal{I}\times
\mathcal{I}}$ be the identity matrix whose rows and columns are indexed by $\mathcal{I}$. Note that
$\Psi(\iota)=-I_{\mathcal{I}\times \mathcal{I}}$.
It follows from Theorem~\ref{thm:stab_e} that $\iota\in\mathrm{Map}_{p_k}(\mathcal{S}_1,e_{(0,0,0)})$ if and
only if $k=2$. Moreover, for $k=2$, Theorem~\ref{thm:liftcriteria} shows that
$\mathrm{LMap}_{p_2}(\mathcal{S}_1)=\mathrm{Map}_{p_2}(\mathcal{S}_1,e_{(0,0,0)})$, since
$\mathbb{Z}_2^\times$ is trivial. Since $\Psi_k(\iota)=-I$ is central in
$\mathrm{Aut}(H_1(\mathcal{S}_1,\mathbb{Z}_k))$ and $\Psi_k(\iota)^2=I$, the subgroup $\langle
\mathrm{Map}_{p_k}(\mathcal{S}_1,e_{(0,0,0)}), \iota \rangle$ is normal in
$\mathrm{LMap}_{p_k}(\mathcal{S}_1)$ (and so it coincides with its normal closure), and it contains
$\mathrm{Map}_{p_k}(\mathcal{S}_1,e_{(0,0,0)})$ with index $2$ when $k\geq 3$. Let $\phi$ denote Euler's totient
function. Thus, we obtain the following extension of the normal series in Proposition~\ref{thm:normal_S2}.
\begin{cor}\label{cor:normser_i}
     For $k\geq3$, there exists a normal series of
     $\mathrm{LMap}_{p_k}(\mathcal{S}_1)$ given by
     \[1\triangleleft\mathrm{Map}(\mathcal{S}_1)[k]\triangleleft
     \mathrm{Map}_{p_k}(\mathcal{S}_1,e_{(0,0,0)})\triangleleft \langle
     \mathrm{Map}_{p_k}(\mathcal{S}_1,e_{(0,0,0)}), \iota \rangle \triangleleft
     \mathrm{LMap}_{p_k}(\mathcal{S}_1),\] where

     \[\langle \mathrm{Map}_{p_k}(\mathcal{S}_1,e_{(0,0,0)}), \iota
     \rangle/\mathrm{Map}_{p_k}(\mathcal{S}_1,e_{(0,0,0)})\cong \mathbb{Z}_2 \text{ and}\]
     \[[\mathrm{LMap}_{p_k}(\mathcal{S}_1):\langle \mathrm{Map}_{p_k}(\mathcal{S}_1,e_{(0,0,0)}), \iota
     \rangle]=\phi(k)/2.\]
\end{cor}

\noindent Thus, by Corollary~\ref{cor:normser_i}, for $k\geq 3$, we have $\mathrm{LMap}_{p_k}(\mathcal{S}_1)=\langle
\mathrm{Map}_{p_k}(\mathcal{S}_1,e_{(0,0,0)}), \iota \rangle$ if and only if $\phi(k)=2$, that is, if and only if
$k\in\{3,4,6\}$. Furthermore, for $k=2$, equality holds since $\iota\in\mathrm{LMap}_{p_2}(\mathcal{S}_1)=\mathrm{Map}_{p_2}(\mathcal{S}_1,e_{(0,0,0)})$. Hence, we have the following.
\begin{cor}\label{cor:normexte_lift}
    $\mathrm{LMap}_{p_k}(\mathcal{S}_1)=\langle \mathrm{Map}_{p_k}(\mathcal{S}_1,e_{(0,0,0)}), \iota \rangle$
    if and only if $k\in\{2,3,4,6\}$.
\end{cor}

\section{Commensurators, representations, and maximality}\label{sec:structure}
In this section, we study how $\mathrm{LMap}_{p_k}(\mathcal{S}_n)$ sits inside $\mathrm{Map}(\mathcal{S}_n)$. We first show that $\mathrm{LMap}_{p_k}(\mathcal{S}_n)$ is its own commensurator, and as a consequence, we obtain an infinite family of irreducible unitary representations of $\mathrm{Map}(\mathcal{S}_n)$. We then show that $\mathrm{LMap}_{p_k}(\mathcal{S}_1)$ is maximal in $\mathrm{Map}(\mathcal{S}_1)$ precisely when $k$ is prime. We begin with the following lemma, which we will use throughout the rest of the paper.
\begin{lemma}\label{cor:closed_lift_set}\label{lem:open_liftable}
For $n\ge1$ and $k\ge2$, the subgroups $\mathcal{A}_n$, $\operatorname{Map}_{p_k}(\mathcal S_n,e_{(0,0,0)})$, and $\mathrm{LMap}_{p_k}(\mathcal S_n)$ are open and closed in $\mathrm{Map}(\mathcal S_n)$.
\end{lemma}
\begin{proof}
We choose a curve $a'$ disjoint from $a_{(0,0)}$ such that $a_{(0,0)}$ and $a'$ bound a compact subsurface $Y$ of positive genus. Then the stabilizer of the unoriented curves $a_{(0,0)}$ and $a'$ is open in the topology of Section~\ref{sec:Mapping_group}. Its elements preserve $Y$, which is the compact component of the complement of $a_{(0,0)}\cup a'$, and hence they preserve the boundary orientation of $a_{(0,0)}$ induced from $Y$. \rev{So} this open subgroup lies in $\mathcal{A}_n$, which is therefore open. Since a mapping class fixing the oriented curve $a_{(0,0)}$ fixes $e_{(0,0,0)}$, it follows from Theorem~\ref{thm:liftcriteria}(iv) that
\[
\mathcal{A}_n\le\operatorname{Map}_{p_k}(\mathcal S_n,e_{(0,0,0)})\le\mathrm{LMap}_{p_k}(\mathcal S_n),
\]
and so these groups are open as well. Finally, every open subgroup of a topological group is closed.
\end{proof}

\subsection{\texorpdfstring{Commensurator of $\mathrm{LMap}_{p_k}(\mathcal{S}_n)$}{Commensurator of LMap}}\label{sec:self-normalizing}

By Theorem~\ref{thm:liftcriteria}, $\mathrm{LMap}_{p_k}(\mathcal{S}_n)$ is the stabilizer of a single ray in the homology of $\mathcal{S}_n$ modulo $k$ (see~\eqref{eq:lmap-ray} below). In this subsection, we use this description to show that $\mathrm{LMap}_{p_k}(\mathcal{S}_n)$ meets each of its other conjugates in a subgroup of infinite index. \rev{For} a subgroup $H$ of a group $G$, the \emph{commensurator} of $H$ in $G$ is
\[
\operatorname{Comm}_G(H)=\{g\in G : H\cap gHg^{-1} \text{ has finite index in both } H \text{ and } gHg^{-1}\}.
\]
It contains the normalizer $N_G(H)$, and $H$ is said to be \emph{self-normalizing} if $N_G(H)=H$.

Let $\bar N$ be the image of the radical $N$ in $H_1(\mathcal{S}_n,\mathbb{Z}_k)$, and put
\[
W:=H_1(\mathcal{S}_n,\mathbb{Z}_k)/\bar N .
\]
The images of $a_{(i,j)}, b_{(i,j)}$ form a basis of $W$, which we call the \emph{handle basis}, and $\hat{i}$ is a nondegenerate symplectic form on $W$. For $x\in W$ and a basis vector $u$, we write $x_u$ for the $u$-coordinate of $x$. Let $a$ and $b$ denote the images of $a_{(0,0)}$ and $b_{(0,0)}$. A vector $v\in W$ is said to be \emph{unimodular} if $\hat{i}(v,u)=1$ for some $u\in W$, and its \emph{ray} is $[v]:=\mathbb{Z}_k^\times v$. Since $\mathrm{Map}(\mathcal{S}_n)$ preserves $\bar N$, it acts on $W$ and on rays. Thus, by Theorem~\ref{thm:liftcriteria}(iv), we have
\begin{equation}\label{eq:lmap-ray}
\mathrm{LMap}_{p_k}(\mathcal{S}_n)=\mathrm{Stab}_{\mathrm{Map}(\mathcal{S}_n)}([a]).
\end{equation}
Moreover, we have $g\,\mathrm{LMap}_{p_k}(\mathcal{S}_n)\,g^{-1}=\mathrm{Stab}([g_{\#}a])$, and $g_{\#}a$ is unimodular for every $g\in\mathrm{Map}(\mathcal{S}_n)$. We now prove the main result of this subsection.

\begin{theorem}\label{thm:commensurator}
For $n\geq1$ and $k\geq2$,
\[
\operatorname{Comm}_{\mathrm{Map}(\mathcal{S}_n)}\big(\mathrm{LMap}_{p_k}(\mathcal{S}_n)\big)=\mathrm{LMap}_{p_k}(\mathcal{S}_n).
\]
\end{theorem}

\begin{proof}
Since every element of $\mathrm{LMap}_{p_k}(\mathcal{S}_n)$ normalizes $\mathrm{LMap}_{p_k}(\mathcal{S}_n)$, we have
\[
\mathrm{LMap}_{p_k}(\mathcal{S}_n)\subseteq \operatorname{Comm}_{\mathrm{Map}(\mathcal{S}_n)}(\mathrm{LMap}_{p_k}(\mathcal{S}_n)).
\]
Conversely, let $g\notin\mathrm{LMap}_{p_k}(\mathcal{S}_n)$, and put $y=[g_{\#}a]$, so that $y\neq[a]$. Since
\[
\mathrm{LMap}_{p_k}(\mathcal{S}_n)\cap g\,\mathrm{LMap}_{p_k}(\mathcal{S}_n)\,g^{-1}=\mathrm{Stab}_{\mathrm{LMap}_{p_k}(\mathcal{S}_n)}(y),
\]
the orbit--stabilizer theorem gives
\[
[\mathrm{LMap}_{p_k}(\mathcal{S}_n):\mathrm{LMap}_{p_k}(\mathcal{S}_n)\cap g\,\mathrm{LMap}_{p_k}(\mathcal{S}_n)\,g^{-1}]=|\mathrm{LMap}_{p_k}(\mathcal{S}_n)\cdot y|.
\]
Thus, it suffices to find $f_1,f_2,\ldots\in\mathrm{LMap}_{p_k}(\mathcal{S}_n)$ such that the rays $f_t\cdot y$ are pairwise distinct.

To this end, we write $y=[v]$ with
\[
v=\alpha a+\beta b+w,
\]
where $w$ lies in the span of the handle basis vectors other than $a,b$. Since $v$ has finite support, we can choose infinitely many handles $(i_t,s_t)\neq(0,0)$, $t\geq1$, not involved in $v$ (in Case~1, we also require that they are not involved in the class $z$ chosen there, which depends only on $v$), and we let $u_t\in W$ be the image of $a_{(i_t,s_t)}$. We note that if $x_t\in W$ satisfies $(x_t)_{u_t}\neq0$ and $(x_t)_{u_\ell}=0$ for $\ell\neq t$, then the rays $[x_t]$ are pairwise distinct\rev{, since} $\lambda x_\ell=x_t$ with $\lambda\in\mathbb{Z}_k^\times$ would give $(x_t)_{u_t}=\lambda\cdot0=0$. We break our argument into the following two cases.

\noindent\emph{Case 1: $w\neq0$.}
We lift $w$ to an integral class $\bar w=m\,w_0$, where $w_0$ is a primitive class in the span of the handles other than $(0,0)$ and $m>0$. Then $k\nmid m$, since $w\neq0$. Since the intersection form on this span is unimodular, there exists an integral class $z$ in it with $\hat{i}(z,w_0)=1$ (we use the same letter for its image in $W$). We choose a compact subsurface with one boundary component, disjoint from $a_{(0,0)}\cup b_{(0,0)}$, that contains the handles involved in $\bar w$, $z$ and $u_t$. Since its homology injects into $H_1(\mathcal{S}_n,\mathbb{Z})$, the primitive class $z+a_{(i_t,s_t)}$ is represented by a simple closed curve $d_t$ in it~\cite[Proposition 6.2]{pri}. \rev{Then} $d_t$ is disjoint from $a_{(0,0)}$, so $T_{d_t}\in\mathrm{LMap}_{p_k}(\mathcal{S}_n)$. By~\eqref{eq:twist-action}, we have
\[
(T_{d_t})_{\#}(v)=v+\hat{i}(z+u_t,v)\,(z+u_t)=v+m\,(z+u_t).
\]
Note that its $u_t$-coordinate is $m\neq0$ in $\mathbb{Z}_k$, and its $u_\ell$-coordinate is $0$ for $\ell\neq t$.

\noindent\emph{Case 2: $w=0$.}
In this case, we have $\beta\neq0$, for otherwise, $v=\alpha a$ is unimodular only if $\alpha\in\mathbb{Z}_k^\times$, which gives $y=[a]$. Let $c_t$ be the band sum of a parallel copy of $a_{(0,0)}$ with $a_{(i_t,s_t)}$, taken with the opposite orientation, along an arc disjoint from $a_{(0,0)}$. Then $c_t$ is disjoint from $a_{(0,0)}$ and represents $a-u_t$, so $T_{c_t}\in\mathrm{LMap}_{p_k}(\mathcal{S}_n)$ and
\[
(T_{c_t})_{\#}(v)=v+\hat{i}(a-u_t,v)\,(a-u_t)=v+\beta\,(a-u_t).
\]
Note that its $u_t$-coordinate is $-\beta\neq0$, and its $u_\ell$-coordinate is $0$ for $\ell\neq t$.

Thus, in both cases, it follows from our observation above that $\mathrm{LMap}_{p_k}(\mathcal{S}_n)\cdot y$ is infinite, and our assertion follows.
\end{proof}
Since the normalizer is contained in the commensurator, the following corollary is an immediate consequence of Theorem~\ref{thm:commensurator}.
\begin{cor}\label{cor:self_normalizing}
For $n\geq1$ and $k\geq2$, $\mathrm{LMap}_{p_k}(\mathcal{S}_n)$ is self-normalizing in $\mathrm{Map}(\mathcal{S}_n)$.
\end{cor}
Theorem~\ref{thm:commensurator} also distinguishes the liftable mapping class groups of different degrees. For closed surfaces, all the groups $\mathrm{LMod}_{p_k}(S_g)$ have finite index in $\mathrm{Mod}(S_g)$, and are therefore pairwise commensurable. However, on $\mathcal{S}_n$, the opposite holds, as we show below.
\begin{cor}\label{cor:commensurable}
Let $n\geq1$, $k,\ell\geq2$ and $g\in\mathrm{Map}(\mathcal{S}_n)$. Then $\mathrm{LMap}_{p_k}(\mathcal{S}_n)$ and $g\,\mathrm{LMap}_{p_\ell}(\mathcal{S}_n)\,g^{-1}$ are commensurable as subgroups of $\mathrm{Map}(\mathcal S_n)$ if and only if $k=\ell$ and $g\in\mathrm{LMap}_{p_k}(\mathcal{S}_n)$.
\end{cor}

\begin{proof}
Since commensurable subgroups have the same commensurator, and since for every subgroup $H$, we have $\operatorname{Comm}(gHg^{-1})=g\,\operatorname{Comm}(H)\,g^{-1}$, it follows from Theorem~\ref{thm:commensurator} that commensurability forces
\[
\mathrm{LMap}_{p_k}(\mathcal{S}_n)=g\,\mathrm{LMap}_{p_\ell}(\mathcal{S}_n)\,g^{-1}.
\]
For a subgroup $H$, let $e(H)$ be the least $r\geq1$ with $T_c^r\in H$ for every nonseparating simple closed curve $c$. \rev{Clearly,} $e(H)$ is invariant under conjugation, since $gT_cg^{-1}=T_{g(c)}$ and $g$ permutes the nonseparating simple closed curves. By~\eqref{eq:twist-action}, $T_c^k$ acts trivially on $W$, so $T_c^k\in\mathrm{LMap}_{p_k}(\mathcal{S}_n)$. Moreover, since $(T^r_{b_{(0,0)}})_{\#}(a)=a-r\,b$, we have $T^r_{b_{(0,0)}}\in \mathrm{LMap}_{p_k}(\mathcal{S}_n)$ only if $k\mid r$. Hence, $e(\mathrm{LMap}_{p_k}(\mathcal{S}_n))=k$, and by comparing $e$ on both sides, we obtain $k=\ell$. Thus, by Corollary~\ref{cor:self_normalizing}, we have $g\in \mathrm{LMap}_{p_k}(\mathcal{S}_n)$. The converse is apparent.
\end{proof}

\subsection{Continuous irreducible permutation representations}\label{sec:representations}
The relation between commensurators and quasi-regular representations is classical (see~\cite[Theorem~2.1]{BurgerHarpe1997} for discrete groups). For the sake of completeness, we include the short argument, which also gives continuity in our setting.
\begin{prop}\label{prop:unitary}
Fix $n\ge1$. On the complex Hilbert space
$\mathcal H_k=\ell^2(\mathrm{Map}(\mathcal S_n)/\mathrm{LMap}_{p_k}(\mathcal S_n))$, define
\[
\pi_k(g)\delta_{x\mathrm{LMap}_{p_k}(\mathcal S_n)}=\delta_{gx\mathrm{LMap}_{p_k}(\mathcal S_n)}.
\]
For every $k\ge2$, $\mathcal H_k$ is separable and infinite-dimensional, and $\pi_k$ is a
strongly continuous irreducible unitary representation. If $k\ne\ell$, then
$\pi_k$ and $\pi_\ell$ are not unitarily equivalent.
\end{prop}
\begin{proof}
We write $H=\mathrm{LMap}_{p_k}(\mathcal S_n)$ and $G=\mathrm{Map}(\mathcal S_n)$. By Lemma~\ref{lem:open_liftable}, $H$ is open, so $G/H$ is countable, as $G$ is second countable. Moreover, the stabilizers of the basis vectors $\delta_{xH}$ are open. \rev{So} the orbit maps of finitely supported vectors are locally constant, and strong continuity follows by density and unitarity. By the proof of Theorem~\ref{thm:commensurator}, every $H$-orbit on $G/H$ other than $\{H\}$ is infinite, and there is such an orbit, since $H\ne G$. \rev{So} $\mathcal H_k$ is infinite-dimensional, and an $H$-invariant vector in $\mathcal H_k$, being constant on $H$-orbits and square-summable, is a multiple of $\delta_H$. Now, if a bounded operator $T$ commutes with $\pi_k$, then $T\delta_H$ is $H$-invariant, so $T\delta_H=c\,\delta_H$ for some $c\in\mathbb C$. Since $G$ acts transitively on $G/H$, it follows that $T=cI$. Thus, $\pi_k$ is irreducible.

Finally, let $k\ne\ell$, put $H'=\mathrm{LMap}_{p_\ell}(\mathcal S_n)$, and suppose that $T\colon\mathcal H_k\to\mathcal H_\ell$ is a nonzero bounded intertwiner. Since $\delta_H$ is cyclic, we have $\langle T\delta_H,\delta_{gH'}\rangle\ne0$ for some $g\in G$. As the vector $T\delta_H$ is $H$-invariant and square-summable, the orbit $H\cdot gH'$ is finite, that is, $H\cap gH'g^{-1}$ has finite index in $H$. By applying the same argument to the adjoint $T^*$ and the vector $\delta_{gH'}$, whose stabilizer is $gH'g^{-1}$, we see that $H\cap gH'g^{-1}$ has finite index in $gH'g^{-1}$. This contradicts Corollary~\ref{cor:commensurable}.
\end{proof}

\subsection{\texorpdfstring{Maximality of $\mathrm{LMap}_{p_k}(\mathcal{S}_1)$}{Maximality of LMap_{p_k}(S_1)}}\label{sec:Maximality}
For closed surfaces, $\mathrm{LMod}_{p_k}(S_g)$ is maximal in $\mathrm{Mod}(S_g)$ when $k$ is prime~\cite[Theorem~2.4]{deyGen}, and it is not maximal when $k$ is composite~\cite{NikKash}. The proof in \cite{deyGen} relies on the finite list of coset representatives of $\Psi_k(\mathrm{LMap}_{p_k}(S_g))$ in $\mathrm{Sp}(2g,\mathbb{Z}_k)$. However, for $\mathcal{S}_1$, there are infinitely many cosets, so we will instead argue with the action of $\mathrm{Map}(\mathcal{S}_1)$ on the lines of $H_1(\mathcal{S}_1;\mathbb{Z}_p)$.

We fix a prime $p$ and put $V=H_1(\mathcal{S}_1;\mathbb{Z}_p)$. Since $n=1$, the form $\hat{i}$ is nondegenerate and alternating on $V$. We write $u_0,v_0$ and $u_i,v_i$ ($i\geq1$) for the classes of $a_{(0,0)},b_{(0,0)}$ and $a_{(i,1)},b_{(i,1)}$, so that $u_0=e_{(0,0,0)}$. Moreover, we have $V=\bigcup_{g\geq 0}V_g$, where $V_g$ is the subspace spanned by $\{u_i,v_i:0\leq i\leq g\}$. \rev{Observe that} each $V_g$ is nondegenerate, and that $V=V_g\oplus V_g^{\perp}$. Let $\mathrm{Sp}(V_g)$ denote the group of linear automorphisms of $V_g$ preserving $\hat{i}$. In the basis $u_0,v_0,\dots,u_g,v_g$, we have $\mathrm{Sp}(V_g)\cong\mathrm{Sp}(2g+2,\mathbb{Z}_p)$. Let $G:=\Psi_p(\mathrm{Map}(\mathcal{S}_1))$, let $\mathcal{P}$ be the set of lines in $V$, and let $G_x$ denote the stabilizer of $x\in\mathcal{P}$. Since the condition $\hat{i}(x,y)=0$ is well defined for lines, we may set
\[
O_\perp(x):=\{y\in\mathcal{P}: y\ne x,\ \hat{i}(x,y)=0\},\qquad
O_\pitchfork(x):=\{y\in\mathcal{P}: \hat{i}(x,y)\ne0\}.
\]
Since $\hat{i}$ is alternating, we have $\mathcal{P}=\{x\}\sqcup O_\perp(x)\sqcup O_\pitchfork(x)$. Put $x_*:=\langle u_0\rangle$. Observe that $\{\ell u_0:\ell\in\mathbb{Z}_p^\times\}=x_*\setminus\{0\}$. Thus, Theorem~\ref{thm:liftcriteria} can be restated as
\begin{equation}\label{eq:max-L}
\mathrm{LMap}_{p_p}(\mathcal{S}_1)=\Psi_p^{-1}(G_{x_*}).
\end{equation}
In order to prove our main result, we will require the following lemma.

\begin{lemma}\label{lem:max-orbits}
$G$ acts transitively on $\mathcal{P}$. For every $x\in\mathcal{P}$, the $G_x$-orbits on $\mathcal{P}$ are exactly $\{x\}$, $O_\perp(x)$ and $O_\pitchfork(x)$.
\end{lemma}
\begin{proof}
    First, let $K\subset\mathcal{S}_1$ be a compact subsurface of genus $g+1$ with one boundary component that contains $a_{(0,0)},b_{(0,0)},\dots,a_{(g,1)},b_{(g,1)}$ and is disjoint from the remaining curves $a_{(i,1)},b_{(i,1)}$, $i>g$. Since the maps $\mathrm{Map}(K)\to\mathrm{Sp}(2g+2,\mathbb{Z})$~\cite[Chapter~6]{pri} and $\mathrm{Sp}(2g+2,\mathbb{Z})\to\mathrm{Sp}(2g+2,\mathbb{Z}_p)$~\cite{NewmanSmart} are surjective, by extending homeomorphisms of $K$ by the identity, we see that $\sigma\oplus\mathrm{id}_{V_g^\perp}\in G$ for every $\sigma\in\mathrm{Sp}(V_g)$.

    Next, observe that every element of $G$ preserves $\hat{i}$, and hence the sets $O_\perp(x)$ and $O_\pitchfork(x)$ are $G_x$-invariant. Let $x=\langle x_0\rangle\in\mathcal{P}$, and let $y=\langle y_0\rangle$, $y'=\langle y_0'\rangle$ lie in the same one of these two sets. We choose $g$ so that $x_0,y_0,y_0'\in V_g$, and we break our argument into the following two cases.

    \noindent\textit{Case 1: $y,y'\in O_\perp(x)$.} Then $\hat{i}(x_0,y_0)=\hat{i}(x_0,y_0')=0$, and $(x_0,y_0)$ and $(x_0,y_0')$ are pairs of linearly independent vectors. So each pair extends to a symplectic basis $(e_1,f_1,e_2,f_2,\dots)$ of $V_g$ as $(e_1,e_2)$.

    \noindent\textit{Case 2: $y,y'\in O_\pitchfork(x)$.} We rescale $y_0$ and $y_0'$ so that $\hat{i}(x_0,y_0)=\hat{i}(x_0,y_0')=1$. Then $(x_0,y_0)$ and $(x_0,y_0')$ each extend to a symplectic basis of $V_g$ as its first pair $(e_1,f_1)$.

    In both cases, the linear map matching the two bases is some $\sigma\in\mathrm{Sp}(V_g)$. Then $\sigma\oplus\mathrm{id}$ lies in $G_x$ and sends $y$ to $y'$. Finally, the transitivity of $G$ on $\mathcal{P}$ follows by a similar argument, since $\mathrm{Sp}(V_g)$ is transitive on nonzero vectors.
\end{proof}

We are now in a position to prove the main result of this subsection.
\begin{theorem}\label{thm:maximal}
For $k\geq 2$, $\mathrm{LMap}_{p_k}(\mathcal{S}_1)$ is a maximal subgroup of $\mathrm{Map}(\mathcal{S}_1)$ if and only if $k$ is prime.
\end{theorem}
\begin{proof}
    Suppose first that $k$ is composite, and let $p$ be a prime divisor of $k$ with $p<k$. By Corollary~\ref{cor:intesection_lmap}(ii), we have $\mathrm{LMap}_{p_k}(\mathcal{S}_1)\subseteq\mathrm{LMap}_{p_p}(\mathcal{S}_1)$. By~\eqref{eq:twist-action}, we have $(T_{b_{(0,0)}}^{m})_\#(e_{(0,0,0)})=e_{(0,0,0)}-m\,e_{(0,0,1)}$ for every $m\in\mathbb{Z}$. Hence, by Theorem~\ref{thm:liftcriteria}, $T_{b_{(0,0)}}^{p}$ lies in $\mathrm{LMap}_{p_p}(\mathcal{S}_1)$ but not in $\mathrm{LMap}_{p_k}(\mathcal{S}_1)$, since $k\nmid p$, and $T_{b_{(0,0)}}$ does not lie in $\mathrm{LMap}_{p_p}(\mathcal{S}_1)$. Thus, we have
    \[
    \mathrm{LMap}_{p_k}(\mathcal{S}_1)\subsetneq\mathrm{LMap}_{p_p}(\mathcal{S}_1)\subsetneq\mathrm{Map}(\mathcal{S}_1),
    \]
    and so $\mathrm{LMap}_{p_k}(\mathcal{S}_1)$ is not maximal.

    Now, let $k=p$ be prime, and we use the notation of Lemma~\ref{lem:max-orbits}. By~\eqref{eq:max-L}, we have $\mathrm{LMap}_{p_p}(\mathcal{S}_1)=\Psi_p^{-1}(G_{x_*})$, and $\Psi_p$ maps $\mathrm{Map}(\mathcal{S}_1)$ onto $G$. Hence, the subgroups of $\mathrm{Map}(\mathcal{S}_1)$ containing $\mathrm{LMap}_{p_p}(\mathcal{S}_1)$ correspond bijectively to the subgroups of $G$ containing $G_{x_*}$, and it suffices to show that $G_{x_*}$ is maximal in $G$. \rev{Clearly,} $G_{x_*}$ is a proper subgroup, since $\Psi_p(T_{b_{(0,0)}})\notin G_{x_*}$.

    Let $K$ be a subgroup with $G_{x_*}\subsetneq K\leq G$, and let $Y:=K\cdot x_*\subseteq\mathcal{P}$ be the $K$-orbit of $x_*$. We will show that $K=G$. We first reduce this to a statement about $Y$. Let $g\in G$ with $g(x_*)\in Y$, and choose $h\in K$ with $h(x_*)=g(x_*)$. Then $h^{-1}g\in G_{x_*}\subseteq K$, and hence $g\in K$. \rev{This shows that} $K=\{g\in G: g(x_*)\in Y\}$. Since $G$ acts transitively on $\mathcal{P}$ by Lemma~\ref{lem:max-orbits}, it suffices to show that $Y=\mathcal{P}$.

We will also use the following property of $Y$. If $z\in Y$, then we write $z=h(x_*)$ with $h\in K$. Then $G_z=hG_{x_*}h^{-1}\subseteq K$, and therefore
\begin{equation}\label{eq:max-orbitY}
G_z\cdot x_*\ \subseteq\ K\cdot x_*=Y\qquad\text{for every } z\in Y.
\end{equation}

Now, since $K\neq G_{x_*}$, there exists $h\in K$ with $h(x_*)\neq x_*$, so $Y\neq\{x_*\}$. Moreover, $Y$ is invariant under $K$, and in particular, under $G_{x_*}$. \rev{So} $Y$ is a union of $G_{x_*}$-orbits. By Lemma~\ref{lem:max-orbits}, these orbits are $\{x_*\}$, $O_\perp(x_*)$, and $O_\pitchfork(x_*)$. Consequently, we have $Y\supseteq O_\pitchfork(x_*)$ or $Y\supseteq O_\perp(x_*)$. We will show that in either case, $Y$ also contains the other set.

\noindent\emph{Case 1: $O_\pitchfork(x_*)\subseteq Y$.} Let $y=\langle y_0\rangle\in O_\perp(x_*)$. Since $y\neq x_*$, the vectors $u_0$ and $y_0$ are linearly independent. We choose $g$ with $u_0,y_0\in V_g$. Since $\hat{i}$ is nondegenerate on $V_g$, there exists $z_0\in V_g$ with $\hat{i}(u_0,z_0)=\hat{i}(y_0,z_0)=1$. Put $z:=\langle z_0\rangle$. Then $\hat{i}(x_*,z)\neq 0$, so $z\in O_\pitchfork(x_*)\subseteq Y$. Furthermore, since $\hat{i}(z_0,u_0)=\hat{i}(z_0,y_0)=-1\neq 0$, both $x_*$ and $y$ lie in $O_\pitchfork(z)$. By Lemma~\ref{lem:max-orbits} applied to the line $z$, the set $O_\pitchfork(z)$ is a single $G_z$-orbit, and hence $y\in G_z\cdot x_*$. Thus, by \eqref{eq:max-orbitY}, we have $y\in Y$. Therefore, $O_\perp(x_*)\subseteq Y$.

\noindent\emph{Case 2: $O_\perp(x_*)\subseteq Y$.} Let $y=\langle y_0\rangle\in O_\pitchfork(x_*)$, and choose $g$ with $u_0,y_0\in V_g$. Put $z:=\langle u_{g+1}\rangle$. Since $u_{g+1}\in V_g^\perp$, we have $\hat{i}(u_0,u_{g+1})=\hat{i}(y_0,u_{g+1})=0$. Moreover, since $u_{g+1}\notin V_g$, the line $z$ differs from both $x_*$ and $y$. Hence, $z\in O_\perp(x_*)\subseteq Y$, and both $x_*$ and $y$ lie in $O_\perp(z)$. By Lemma~\ref{lem:max-orbits} applied to $z$, the set $O_\perp(z)$ is a single $G_z$-orbit, and so $y\in G_z\cdot x_*$. Thus, by \eqref{eq:max-orbitY}, we have $y\in Y$. Therefore, $O_\pitchfork(x_*)\subseteq Y$.

Thus, in both cases, we have $Y\supseteq\{x_*\}\cup O_\perp(x_*)\cup O_\pitchfork(x_*)=\mathcal{P}$, so $Y=\mathcal{P}$, and therefore $K=G$. Thus, $G_{x_*}$ is maximal in $G$, and hence, $\mathrm{LMap}_{p_p}(\mathcal{S}_1)$ is maximal in $\mathrm{Map}(\mathcal{S}_1)$\rev{, which establishes the result}.
\end{proof}

\section{Generation of the liftable mapping class group}\label{sec:generation}

In this section, we derive generating sets for $\mathrm{LMap}_{p_k}(\mathcal{S}_n)$. We begin by showing that, for every $n\geq1$ and $k\geq2$, the group $\mathrm{LMap}_{p_k}(\mathcal{S}_n)$ is generated by the stabilizer of the oriented curve $a_{(0,0)}$ together with finitely many explicit mapping classes. We then show that this stabilizer is topologically finitely generated, first for the Loch Ness monster, and then for every $n\geq2$. Consequently, we obtain finite topological generating sets for $\mathrm{LMap}_{p_k}(\mathcal{S}_n)$, for all $n\geq1$.

Throughout this section, $N\subset H_1(\mathcal{S}_n;\mathbb{Z})$ will denote the radical of $\hat i$ (see Section~\ref{sec:homology}), and $\omega$ will denote the nondegenerate alternating form induced by $\hat i$ on $H_1(\mathcal{S}_n;\mathbb{Z})/N$. For simplicity, we will use the same symbols $e_{(0,0,0)}, e_{(0,0,1)}, e_{(i,j,0)}, e_{(i,j,1)}$ for the images in $H_1(\mathcal{S}_n;\mathbb{Z})/N$ of the handle classes of Section~\ref{sec:cover_notation}. \rev{Observe that} these images form a symplectic basis, with $\omega(e_{(0,0,0)},e_{(0,0,1)})=1$. Let $\Lambda\subset H_1(\mathcal{S}_n;\mathbb{Z})/N$ be the span of the classes $e_{(i,j,0)},e_{(i,j,1)}$ with $i\in\mathbb{N}$ and $1\le j\le n$, so that
\[
H_1(\mathcal{S}_n;\mathbb{Z})/N=\mathbb{Z} e_{(0,0,0)}\oplus \Lambda\oplus\mathbb{Z} e_{(0,0,1)},\qquad \Lambda=\langle e_{(0,0,0)},e_{(0,0,1)}\rangle^{\perp}.
\]
For $g\in\mathrm{Map}(\mathcal{S}_n)$, the automorphism $g_\#$ preserves $N$, and we denote by $\bar g$ the induced automorphism of $H_1(\mathcal{S}_n;\mathbb{Z})/N$.

We will require three stabilizers of the class of $a_{(0,0)}$. The first is $\mathcal{A}_n$, which is the subgroup of $\mathrm{Map}(\mathcal{S}_n)$ that preserves the oriented curve $a_{(0,0)}$. The second is
\[
\mathrm{Stab}_{\mathrm{Map}(\mathcal{S}_{n})}\bigl(e_{(0,0,0)}+N\bigr)=\{g\in\mathrm{Map}(\mathcal{S}_n):\ \bar g(e_{(0,0,0)})=e_{(0,0,0)}\},
\]
which is the stabilizer of the coset $e_{(0,0,0)}+N$ in $H_1(\mathcal{S}_n;\mathbb{Z})$. The third is
\[
\operatorname{Map}_{p_{k}}\bigl(\mathcal{S}_{n},e_{(0,0,0)}\bigr)=\{g\in\mathrm{Map}(\mathcal{S}_n):\ g_\#(e_{(0,0,0)})\in e_{(0,0,0)}+\bar N\ \text{ in } H_1(\mathcal{S}_n;\mathbb{Z}_k)\},
\]
where $\bar N$ is the image of $N$ in $H_1(\mathcal{S}_n;\mathbb{Z}_k)$. Since a mapping class that fixes the oriented curve $a_{(0,0)}$ also fixes its class, it follows from Theorem~\ref{thm:liftcriteria}(iv) that
\[
\mathcal{A}_n\ \le\ \mathrm{Stab}_{\mathrm{Map}(\mathcal{S}_{n})}\bigl(e_{(0,0,0)}+N\bigr)\ \le\ \operatorname{Map}_{p_{k}}\bigl(\mathcal{S}_{n},e_{(0,0,0)}\bigr)\ \le\ \mathrm{LMap}_{p_k}(\mathcal{S}_n).
\]
When $n=1$, we have $N=0$. In this case, $\mathrm{Stab}_{\mathrm{Map}(\mathcal{S}_{1})}\bigl(e_{(0,0,0)}+N\bigr)$ is the stabilizer of $e_{(0,0,0)}\in H_1(\mathcal{S}_1;\mathbb{Z})$, and $\operatorname{Map}_{p_{k}}\bigl(\mathcal{S}_{1},e_{(0,0,0)}\bigr)$ is the marked subgroup of Section~\ref{sec:normal_series}, that is, the stabilizer of $e_{(0,0,0)}\in H_1(\mathcal{S}_1;\mathbb{Z}_k)$.

We will also require the following lemma, which is standard (see Brown~\cite{BrownPresentations1984}). It may be viewed as a converse of Putman's connectivity criterion \cite[Lemma~2.1]{PutmanConnectivity2008}, which deduces connectivity from generation. For the sake of completeness, we include a short proof.

\begin{lemma}\label{lem:generation}
Let a group $\Gamma$ act by graph automorphisms on a connected graph $X$, let $v$ be a vertex of $X$, and let $S\subset\Gamma$. Suppose that every vertex adjacent to $v$ lies in $\mathrm{Stab}_\Gamma(v)\,s\,v$ for some $s\in S\cup S^{-1}$. Then $\Gamma$ acts transitively on the vertices of $X$, and $\Gamma=\langle\mathrm{Stab}_\Gamma(v),S\rangle$.
\end{lemma}

\begin{proof}
Let $\Gamma'=\langle\mathrm{Stab}_\Gamma(v),S\rangle$. We first show that the set $\Gamma'v$ of vertices is closed under adjacency. To this end, let $u=\gamma v$ with $\gamma\in\Gamma'$, and let $y$ be a vertex adjacent to $u$. Since $\gamma^{-1}$ is a graph automorphism, $\gamma^{-1}y$ is adjacent to $v$. So, by our hypothesis, $\gamma^{-1}y=hs\,v$ with $h\in\mathrm{Stab}_\Gamma(v)$ and $s\in S\cup S^{-1}$, and hence $y=\gamma hs\,v$ with $\gamma hs\in\Gamma'$. Since $X$ is connected and $v\in\Gamma'v$, it follows that the set $\Gamma'v$ contains every vertex of $X$. In particular, $\Gamma$ acts transitively on the vertices of $X$. Finally, given $g\in\Gamma$, we choose $\gamma\in\Gamma'$ with $gv=\gamma v$. Then $\gamma^{-1}g\in\mathrm{Stab}_\Gamma(v)\subseteq\Gamma'$, and so $g\in\Gamma'$.
\end{proof}

\subsection{Elementary moves}

In this subsection, we introduce the graph $X_N$ to which we will apply Lemma~\ref{lem:generation}. Let $x$ and $y$ be disjoint oriented nonseparating simple closed curves in $\mathcal{S}_n$ with $[x]\equiv[y]\pmod N$ whose union separates $\mathcal{S}_n$. Since $x$ is nonseparating, cutting $\mathcal{S}_n$ along $x$ leaves a connected surface, and since $x\cup y$ separates $\mathcal{S}_n$, cutting this surface further along $y$ disconnects it. \rev{Then} $\mathcal{S}_n\setminus(x\cup y)$ has exactly two components. Each of these components contains one side of $y$, for otherwise $x$ would separate $\mathcal{S}_n$, and one side of $x$, for otherwise $y$ would separate $\mathcal{S}_n$. \rev{So} both components have boundary $x\sqcup y$. Let $Y(x,y)$ denote the component that lies on the left of $x$. We note that $Y(x,y)$ lies on the right of $y$\rev{, since} otherwise its oriented boundary would give $[x]+[y]\in N$, hence $2[x]\in N$ and $[x]\in N$, which is impossible for a nonseparating curve. Moreover, by truncating each end of $Y(x,y)$ by a separating curve, we see that $[x]-[y]$ is, up to sign, the sum of the classes of these separating curves. In particular, $[x]=[y]$ if $Y(x,y)$ is compact. We also note that either component may contain any set of ends, and that a component without ends is compact, and it has positive genus unless $x$ and $y$ are isotopic. We call the ordered pair $(x,y)$ \emph{elementary} if $Y(x,y)$ is
\begin{enumerate}[(i)]
\item compact of genus one,
\item noncompact with compact complement of genus one,
\item noncompact with exactly one end and noncompact complement, or
\item noncompact with exactly $n-1$ ends and noncompact complement.
\end{enumerate}
It is apparent that the types (iii) and (iv) occur only for $n\ge2$, and that they coincide for $n=2$. Since $Y(y,x)$ is the complement of $Y(x,y)$, the pair $(x,y)$ is elementary of type (i) (resp.\ (iii)) if and only if $(y,x)$ is elementary of type (ii) (resp.\ (iv)). Furthermore, an orientation-preserving homeomorphism $g$ satisfies $g(Y(x,y))=Y(gx,gy)$, and it preserves genera and numbers of ends. Hence, $\mathrm{Map}(\mathcal{S}_n)$ permutes elementary pairs and preserves their types.
 \begin{figure}[htbp]
    \centering
    \begin{subfigure}[b]{0.49\textwidth}
        \centering
        \begin{tikzpicture}
            \node[anchor=south west,inner sep=0] (image) at (0,0) {\includegraphics[width=0.9\linewidth]{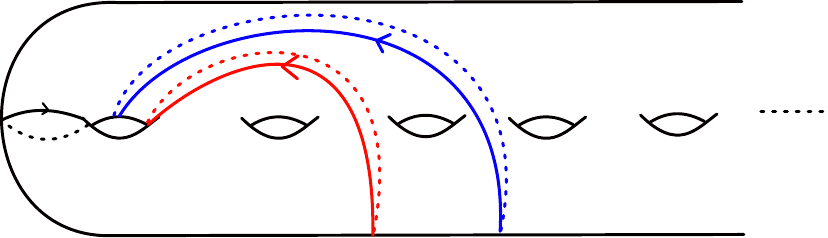}};
            \begin{scope}[x={(image.south east)},y={(image.north west)}]
                \node at (0.86,0.78) {$\mathcal{S}_1$};
                \node at (0.10,0.27) {\small $a_{(0,0)}$};
                \node[red] at (0.50,0.20) {\small $c_1$};
                \node[blue] at (0.65,0.20) {\small $c_2$};
            \end{scope}
        \end{tikzpicture}
        \caption{Vertices of $X_N$ in $\mathcal{S}_1$.}
        \label{fig:XN-S1}
    \end{subfigure}
    \hfill
    \begin{subfigure}[b]{0.49\textwidth}
        \centering
        \begin{tikzpicture}
            \node[anchor=south west,inner sep=0] (image) at (0,0) {\includegraphics[width=\linewidth]{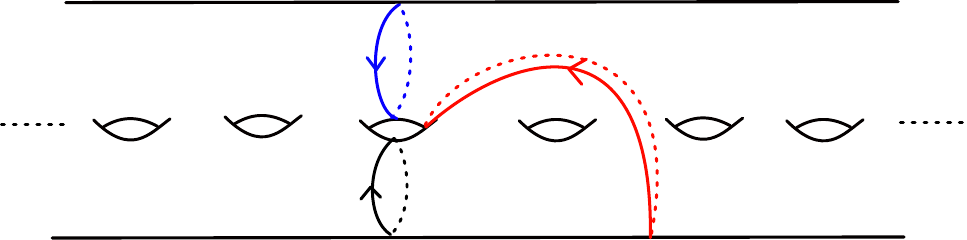}};
            \begin{scope}[x={(image.south east)},y={(image.north west)}]
                \node at (0.07,0.78) {$\mathcal{S}_2$};
                \node at (0.30,0.21) {\small $a_{(0,0)}$};
                \node[blue] at (0.325,0.77) {\small $c_E$};
                \node[red] at (0.71,0.20) {\small $c_1$};
            \end{scope}
        \end{tikzpicture}
        \caption{Vertices of $X_N$ in $\mathcal{S}_2$.}
        \label{fig:XN-S2}
    \end{subfigure}
    \caption{Some vertices of $X_N$, oriented so that their classes are congruent to $[a_{(0,0)}]$ modulo $N$.}
    \label{fig:XN-vertices}
\end{figure}
\begin{definition}\label{def:XN}
Let $X_N$ be the graph whose vertices are the isotopy classes of oriented nonseparating simple closed curves $c$ in $\mathcal{S}_n$ with $[c]\equiv[a_{(0,0)}]\pmod N$, where two vertices $x,y$ are adjacent if $(x,y)$ is elementary.
\end{definition}

In Figure~\ref{fig:XN-vertices}, we show some vertices of $X_N$, oriented so that their classes are congruent to $[a_{(0,0)}]$ modulo $N$. Here, $c_1$ and $c_E$ are the curves that we will use below to define the elementary moves $\Phi$ and $E$. \rev{Observe that} $a_{(0,0)}$ and $c_1$ (resp.\ $c_1$ and $c_2$) cobound a compact subsurface of genus one, and hence they are adjacent in $X_N$. On the other hand, $a_{(0,0)}$ and $c_2$ cobound a compact subsurface of genus two, and so they are not adjacent. However, they are joined by the path $a_{(0,0)},c_1,c_2$. For $n=2$, the class of $c_E$ differs from $[a_{(0,0)}]$ by $\pm[\gamma_1]\in N$, and $a_{(0,0)}\cup c_E$ cuts $\mathcal{S}_2$ into two pieces, each of which contains exactly one end. Thus, $c_E$ is a vertex adjacent to $a_{(0,0)}$, even though $[c_E]\neq[a_{(0,0)}]$. We also observe that $a_{(0,0)}$ with the opposite orientation is not a vertex, since $2[a_{(0,0)}]\notin N$. The connectivity of $X_N$ is the only input from the theory of curve complexes that we will require. It follows from a theorem of Putman \cite[Theorem~1.9]{PutmanConnectivity2008} on homologous curves in closed surfaces, and we defer its proof to Appendix~\ref{sec:XN-connected}.

\begin{theorem}\label{thm:XN-connected}
For $n\ge1$, the graph $X_N$ is connected.
\end{theorem}

In order to apply Lemma~\ref{lem:generation} to $X_N$, we will also require the following properties of elementary pairs.

\begin{lemma}\label{lem:elementary-orbits}
\begin{enumerate}[(a)]
\item For each of the types (i)--(iv), the group $\mathcal{A}_n$ acts transitively on the vertices $c$ such that $(a_{(0,0)},c)$ is elementary of that type.
\item If $\Phi\in\mathrm{Map}(\mathcal{S}_n)$ carries $a_{(0,0)}$ to a curve $c$ with $(a_{(0,0)},c)$ of type (i), then $(a_{(0,0)},\Phi^{-1}(a_{(0,0)}))$ has type (ii). Similarly, if $E\in\mathrm{Map}(\mathcal{S}_n)$ carries $a_{(0,0)}$ to a curve $c$ with $(a_{(0,0)},c)$ of type (iii), then $(a_{(0,0)},E^{-1}(a_{(0,0)}))$ has type (iv).
\end{enumerate}
\end{lemma}

\begin{proof}
We first prove (a). Let $c,c'$ be vertices such that $(a_{(0,0)},c)$ and $(a_{(0,0)},c')$ are elementary of the same type. Put $Y_c=Y(a_{(0,0)},c)$ and $Z_c=Y(c,a_{(0,0)})$, and define $Y_{c'}$ and $Z_{c'}$ similarly. Then $Y_c$ and $Y_{c'}$ are surfaces with two boundary components, of the same genus, and with the same finite number of ends, all of which are nonplanar. The same holds for $Z_c$ and $Z_{c'}$. Thus, by the classification of surfaces with compact boundary \cite{BrownMesser1979,Richards1963}, there exists a homeomorphism $h\colon Y_c\to Y_{c'}$. Since each of these surfaces admits an orientation-reversing homeomorphism and an orientation-preserving homeomorphism exchanging its boundary curves, we may assume that $h$ is orientation-preserving with $h(a_{(0,0)})=a_{(0,0)}$ and $h(c)=c'$. Furthermore, since $Y_c$ and $Y_{c'}$ lie on the left of $a_{(0,0)}$ and on the right of $c$ and $c'$, respectively, $h$ respects the orientations of these curves. So, after a change in collars, we may assume that $h|_{a_{(0,0)}}=\mathrm{id}$ and $h|_c=\theta$ for a fixed orientation-preserving homeomorphism $\theta\colon c\to c'$. By constructing $h'\colon Z_c\to Z_{c'}$ in the same way and gluing $h$ and $h'$, we obtain an element of $\mathcal{A}_n$ that carries $c$ to $c'$ as oriented curves. Note that this element may permute the ends, which is allowed, since $\mathcal{A}_n$ is not required to be pure.

We now prove (b). Let $c=\Phi(a_{(0,0)})$. Since $\Phi^{-1}$ preserves types and
\[
\Phi^{-1}\bigl(Y(a_{(0,0)},c)\bigr)=Y\bigl(\Phi^{-1}(a_{(0,0)}),a_{(0,0)}\bigr),
\]
the pair $(\Phi^{-1}(a_{(0,0)}),a_{(0,0)})$ is elementary of type (i). Thus, $(a_{(0,0)},\Phi^{-1}(a_{(0,0)}))$ is elementary of type (ii). The assertion for $E$ follows by a similar argument.
\end{proof}

We will now fix two elementary moves. Let $c_1$ be the band sum of a parallel copy of $a_{(0,0)}$ with the boundary of a one-holed torus neighborhood of $a_{(1,1)}\cup b_{(1,1)}$, along an arc disjoint from $b_{(0,0)}$. Then $c_1$ is disjoint from $a_{(0,0)}$, the curves $a_{(0,0)}$ and $c_1$ cobound a compact subsurface of genus one, and $b_{(0,0)}$ meets each of $a_{(0,0)}$ and $c_1$ exactly once (see Figure~\ref{fig:XN-vertices}). For $n\ge2$, let $c_E$ be the band sum of a parallel copy of $a_{(0,0)}$ with the separating curve $\gamma_1$ of Section~\ref{sec:cover_notation}, which bounds a neighborhood of the first end, along an arc disjoint from $b_{(0,0)}$ and on the side of $\gamma_1$ away from that end (see Figure~\ref{fig:XN-vertices}). Then $a_{(0,0)}$ and $c_E$ are disjoint and cobound a subsurface containing exactly the first end, $[c_E]\equiv[a_{(0,0)}]\pmod N$, and $b_{(0,0)}$ meets each of $a_{(0,0)}$ and $c_E$ exactly once. We define
\[
\Phi=T_{b_{(0,0)}}\,T_{c_1}\,T_{a_{(0,0)}}^{-1}\,T_{b_{(0,0)}}^{-1},\qquad E=T_{b_{(0,0)}}\,T_{c_E}\,T_{a_{(0,0)}}^{-1}\,T_{b_{(0,0)}}^{-1}.
\]
Recall that if two curves $u$ and $v$ meet exactly once, then $T_uT_v(u)=v$ \cite[Chapter~3]{pri}. Thus, we have
\[
T_{a_{(0,0)}}^{-1}T_{b_{(0,0)}}^{-1}(a_{(0,0)})=b_{(0,0)}\qquad\text{and}\qquad T_{b_{(0,0)}}T_{c_1}(b_{(0,0)})=c_1,
\]
and so $\Phi(a_{(0,0)})=c_1$. Similarly, we have $E(a_{(0,0)})=c_E$. Moreover, by~\eqref{eq:twist-action}, we have
\[
e_{(0,0,0)}\xrightarrow{\ T_{b_{(0,0)}}^{-1}\ }e_{(0,0,0)}+e_{(0,0,1)}\xrightarrow{\ T_{a_{(0,0)}}^{-1}\ }e_{(0,0,1)}\xrightarrow{\ T_{c_1}\ }e_{(0,0,0)}+e_{(0,0,1)}\xrightarrow{\ T_{b_{(0,0)}}\ }e_{(0,0,0)},
\]
and the same computation modulo $N$, together with the fact that $[c_E]\equiv e_{(0,0,0)}\pmod N$, gives $\bar E(e_{(0,0,0)})=e_{(0,0,0)}$. Hence, $\Phi$ and $E$ carry $a_{(0,0)}$ to $c_1$ and $c_E$ as oriented curves, and both of them lie in $\mathrm{Stab}_{\mathrm{Map}(\mathcal{S}_{n})}\bigl(e_{(0,0,0)}+N\bigr)$. Replacing $\Phi$ by $\Phi^{-1}$, and $E$ by $E^{-1}$, if necessary, we may assume that $(a_{(0,0)},\Phi(a_{(0,0)}))$ is of type (i) and $(a_{(0,0)},E(a_{(0,0)}))$ is of type (iii). In other words, $\Phi$ carries $a_{(0,0)}$ across a compact subsurface of genus one, and $E$ carries it across a single end. Finally, since $T_{b_{(0,0)}}T_cT_{b_{(0,0)}}^{-1}=T_{T_{b_{(0,0)}}(c)}$ for every curve $c$, we have
\[
\Phi=T_{T_{b_{(0,0)}}(c_1)}\,T_{T_{b_{(0,0)}}(a_{(0,0)})}^{-1},
\]
that is, $\Phi$ is a bounding pair map of genus one. \rev{So} $\Phi$ lies in the Torelli group. With this notation in place, we have the following.

\begin{theorem}\label{thm:stab-hom}
For $n\ge1$, we have
\[
\mathrm{Stab}_{\mathrm{Map}(\mathcal{S}_{n})}\bigl(e_{(0,0,0)}+N\bigr)=\bigl\langle\mathcal{A}_n,\ \Phi,\ E\bigr\rangle,
\]
where $E$ is omitted when $n=1$.
\end{theorem}

\begin{proof}
We will apply Lemma~\ref{lem:generation} to the action of $\mathrm{Stab}_{\mathrm{Map}(\mathcal{S}_{n})}\bigl(e_{(0,0,0)}+N\bigr)$ on $X_N$, with $v=a_{(0,0)}$ and $S=\{\Phi,E\}$, or $S=\{\Phi\}$ when $n=1$. To this end, we first verify that this group acts on $X_N$. If $g\in\mathrm{Stab}_{\mathrm{Map}(\mathcal{S}_{n})}\bigl(e_{(0,0,0)}+N\bigr)$ and $c$ is a vertex, then the image of $[gc]=g_\#[c]$ in $H_1(\mathcal{S}_n;\mathbb{Z})/N$ is $\bar g(e_{(0,0,0)})=e_{(0,0,0)}$, and so $gc$ is a vertex. Since $\mathrm{Map}(\mathcal{S}_n)$ permutes elementary pairs, it follows that $\mathrm{Stab}_{\mathrm{Map}(\mathcal{S}_{n})}\bigl(e_{(0,0,0)}+N\bigr)$ acts on $X_N$ by graph automorphisms. Moreover, since the vertices are oriented curves, the stabilizer of the vertex $a_{(0,0)}$ is $\mathcal{A}_n$, and by construction, $\Phi,E\in\mathrm{Stab}_{\mathrm{Map}(\mathcal{S}_{n})}\bigl(e_{(0,0,0)}+N\bigr)$. Furthermore, the graph $X_N$ is connected by Theorem~\ref{thm:XN-connected}.

It remains to verify the hypothesis of Lemma~\ref{lem:generation} on the vertices adjacent to $a_{(0,0)}$. Let $c$ be a vertex adjacent to $a_{(0,0)}$. If $(a_{(0,0)},c)$ is of type (i), then Lemma~\ref{lem:elementary-orbits}(a) gives an $h\in\mathcal{A}_n$ with $h(\Phi(a_{(0,0)}))=c$. If it is of type (ii), then $c$ and $\Phi^{-1}(a_{(0,0)})$ are of the same type, since $(a_{(0,0)},\Phi^{-1}(a_{(0,0)}))$ is of type (ii) by Lemma~\ref{lem:elementary-orbits}(b), and so part~(a) gives $c\in\mathcal{A}_n\,\Phi^{-1}(a_{(0,0)})$. The types (iii) and (iv) are treated in the same way with $E$, and they do not occur when $n=1$. \rev{So} every vertex adjacent to $a_{(0,0)}$ lies in $\mathcal{A}_n\,s\,a_{(0,0)}$ for some $s\in S\cup S^{-1}$, and our assertion now follows from Lemma~\ref{lem:generation}.
\end{proof}

\subsection{The congruence condition}

\rev{We now} deal with the congruence condition modulo $k$ that distinguishes $\operatorname{Map}_{p_{k}}\bigl(\mathcal{S}_{n},e_{(0,0,0)}\bigr)$ from $\mathrm{Stab}_{\mathrm{Map}(\mathcal{S}_{n})}\bigl(e_{(0,0,0)}+N\bigr)$. We begin by fixing some notation. For $x,y\in H_1(\mathcal{S}_n;\mathbb{Z})/N$, we write $\tau_y(x)=x+\omega(y,x)\,y$. By~\eqref{eq:twist-action}, a Dehn twist $T_c$ acts on $H_1(\mathcal{S}_n;\mathbb{Z})/N$ by $\tau_{[c]}$, where $[c]$ also denotes the image of the class of $c$. Let $J$ be the symplectic automorphism of $H_1(\mathcal{S}_n;\mathbb{Z})/N$ with $J e_{(0,0,0)}=e_{(0,0,1)}$, $J e_{(0,0,1)}=-e_{(0,0,0)}$, and $J|_\Lambda=\mathrm{id}$. For $w\in \Lambda$ and $z\in\mathbb{Z}$, let $u(w,z)$ be the symplectic automorphism given by
\[
u(w,z)\colon\ \begin{cases}
e_{(0,0,0)}\mapsto e_{(0,0,0)}+w+z\,e_{(0,0,1)},\\
v\mapsto v-\omega(w,v)\,e_{(0,0,1)}\quad(v\in \Lambda),\\
e_{(0,0,1)}\mapsto e_{(0,0,1)},
\end{cases}
\]
so that
\[
Ju(w,z)J^{-1}\colon\ \begin{cases}
e_{(0,0,0)}\mapsto e_{(0,0,0)},\\
v\mapsto v+\omega(w,v)\,e_{(0,0,0)}\quad(v\in \Lambda),\\
e_{(0,0,1)}\mapsto e_{(0,0,1)}+w-z\,e_{(0,0,0)}.
\end{cases}
\]
A direct computation gives the product law
\begin{equation}\label{eq:product-law}
u(w,z)\,u(w',z')=u\bigl(w+w',\,z+z'-\omega(w,w')\bigr),
\end{equation}
and the same law holds for the conjugates $Ju(w,z)J^{-1}$.

\begin{lemma}\label{lem:congruence}
Let $x\in H_1(\mathcal{S}_n;\mathbb{Z})/N$ be primitive with $x\equiv e_{(0,0,0)}$ modulo $k\bigl(H_1(\mathcal{S}_n;\mathbb{Z})/N\bigr)$. Then there exists $h\in\bigl\langle\mathcal{A}_n,\,T_{b_{(0,0)}}^k\bigr\rangle$ with $\bar h(x)=e_{(0,0,0)}$.
\end{lemma}

\begin{proof}
We first show that the automorphisms $Ju(w,z)J^{-1}$ and $u(kw,kz)$ are induced by elements of $\bigl\langle\mathcal{A}_n,T_{b_{(0,0)}}^k\bigr\rangle$. To this end, let $v\in \Lambda$ be a handle basis vector, that is, $v=e_{(i,j,0)}$ or $v=e_{(i,j,1)}$ for some $i\in\mathbb{N}$ and $1\le j\le n$. Then $v$ is represented by $a_{(i,j)}$ or $b_{(i,j)}$, which is disjoint from $a_{(0,0)}$, and $e_{(0,0,0)}+v$ is represented by a band sum of a parallel copy of $a_{(0,0)}$ with that curve, which is also disjoint from $a_{(0,0)}$. \rev{So} $\tau_{e_{(0,0,0)}}$, $\tau_v$, and $\tau_{e_{(0,0,0)}+v}$ are induced by elements of $\mathcal{A}_n$. Since $\omega(e_{(0,0,0)},v)=0$, a direct computation shows that
\[
Ju(v,0)J^{-1}=\tau_{e_{(0,0,0)}+v}\,\tau_{e_{(0,0,0)}}^{-1}\,\tau_v^{-1},\qquad Ju(0,z)J^{-1}=\tau_{e_{(0,0,0)}}^{-z}.
\]
Thus, by the product law~\eqref{eq:product-law}, every $Ju(w,z)J^{-1}$ with $w\in \Lambda$ and $z\in\mathbb{Z}$ is induced by an element of $\mathcal{A}_n$. Furthermore, $T_{b_{(0,0)}}^k$ induces $\tau_{e_{(0,0,1)}}^k=u(0,-k)$, and conjugating it by $Ju(v,0)J^{-1}$, we obtain $\tau_{e_{(0,0,1)}+v}^k$. As $\omega(e_{(0,0,1)},v)=0$, we have
\[
\tau_{e_{(0,0,1)}+v}^k\,\tau_{e_{(0,0,1)}}^{-k}\,\tau_v^{-k}=u(-kv,0).
\]
Consequently, by~\eqref{eq:product-law}, the group $\bigl\langle\mathcal{A}_n,T_{b_{(0,0)}}^k\bigr\rangle$ induces every $u(kw,kz)$ with $w\in \Lambda$ and $z\in\mathbb{Z}$.

We now use these automorphisms to carry $x$ to $e_{(0,0,0)}$. We write $x=\lambda e_{(0,0,0)}+kv+k\mu\,e_{(0,0,1)}$ with $v\in \Lambda$ and $\lambda\equiv1\pmod k$. Since $x$ is primitive, the coordinates of $v$ together with $\lambda$ and $\mu$ have greatest common divisor $1$. To begin with, we choose basis vectors $u_1,u_2$ of $\Lambda$ in two distinct handles outside the support of $v$. By applying $u(ku_1,0)$ followed by $Ju(u_2,0)J^{-1}$, we obtain $\lambda e_{(0,0,0)}+kv'+k\mu\,e_{(0,0,1)}$ with $v'=v+\lambda u_1+\mu u_2$, since all relevant pairings with the spare handles vanish. As the vector $v'$ is primitive in $\Lambda$, we may choose $u_3\in \Lambda$ with $\omega(u_3,v')=1$. Next, by applying $Ju\bigl(((1-\lambda)/k)\,u_3,0\bigr)J^{-1}$, we obtain $e_{(0,0,0)}+kw+k\mu\,e_{(0,0,1)}$ for some $w\in \Lambda$. Finally, $u(-kw,-k\mu)$ carries this vector to $e_{(0,0,0)}$. Since all the maps used above are induced by elements of $\bigl\langle\mathcal{A}_n,T_{b_{(0,0)}}^k\bigr\rangle$, our assertion follows.
\end{proof}

\subsection{Generation}

We now combine the results of the preceding subsections to obtain generating sets for $\operatorname{Map}_{p_{k}}\bigl(\mathcal{S}_{n},e_{(0,0,0)}\bigr)$ and $\mathrm{LMap}_{p_k}(\mathcal{S}_n)$. For a finitely generated group $B$, let $d(B)$ be its minimal number of generators, and put $d_k=d\bigl((\mathbb{Z}/k\mathbb{Z})^\times\bigr)$. For a topological group $B$, let $d_{\mathrm{top}}(B)$ be the minimal cardinality of a topological generating set. We fix a generating set $U_k$ of $(\mathbb{Z}/k\mathbb{Z})^\times$ of cardinality $d_k$, and we let $\varphi_\ell$ be as in Section~\ref{sec:normal_series}.

\begin{theorem}\label{thm:generation}
For $n\ge1$ and $k\ge2$, we have
\[
\operatorname{Map}_{p_{k}}\bigl(\mathcal{S}_{n},e_{(0,0,0)}\bigr)=\bigl\langle\mathcal{A}_n,\ \Phi,\ E,\ T_{b_{(0,0)}}^k\bigr\rangle
\]
and
\[
\mathrm{LMap}_{p_k}(\mathcal{S}_n)=\bigl\langle\mathcal{A}_n,\ \Phi,\ E,\ T_{b_{(0,0)}}^k,\ \varphi_\ell\ (\ell\in U_k)\bigr\rangle,
\]
where $E$ is omitted when $n=1$. Consequently, for every topological generating set $\mathcal D$ of the group $\mathcal{A}_n$, the set
\[
\mathcal D\cup\{\Phi,E,T_{b_{(0,0)}}^k\}\cup\{\varphi_\ell:\ell\in U_k\}
\]
topologically generates $\mathrm{LMap}_{p_k}(\mathcal{S}_n)$, and
\[
d_k\ \le\ d_{\mathrm{top}}\bigl(\mathrm{LMap}_{p_k}(\mathcal{S}_n)\bigr)\ \le\ d_{\mathrm{top}}\bigl(\mathcal{A}_n\bigr)+3+d_k,
\]
where the constant $3$ may be replaced by $2$ when $n=1$.
\end{theorem}

\begin{proof}
We first establish the first equality. Let $g$ be an element of $\operatorname{Map}_{p_{k}}\bigl(\mathcal{S}_{n},e_{(0,0,0)}\bigr)$. Then the class $x=\bar g(e_{(0,0,0)})$ is primitive and $x\equiv e_{(0,0,0)}$ modulo $k\bigl(H_1(\mathcal{S}_n;\mathbb{Z})/N\bigr)$, and so by Lemma~\ref{lem:congruence}, there exists an $h$ in the subgroup generated by $\mathcal{A}_n$ and $T_{b_{(0,0)}}^k$ with $hg\in\mathrm{Stab}_{\mathrm{Map}(\mathcal{S}_{n})}\bigl(e_{(0,0,0)}+N\bigr)$. Since $T_{b_{(0,0)}}^k\in\operatorname{Map}_{p_{k}}\bigl(\mathcal{S}_{n},e_{(0,0,0)}\bigr)$, the first equality now follows from Theorem~\ref{thm:stab-hom}.

We now establish the second equality. By Proposition~\ref{cor:normal_S1}, the multiplier homomorphism maps $\mathrm{LMap}_{p_k}(\mathcal{S}_n)$ onto $\mathbb{Z}_k^\times$ with kernel $\operatorname{Map}_{p_{k}}\bigl(\mathcal{S}_{n},e_{(0,0,0)}\bigr)$, and $\varphi_\ell$ has multiplier $\ell$. Hence, the elements $\varphi_\ell$ with $\ell\in U_k$ generate $\mathrm{LMap}_{p_k}(\mathcal{S}_n)$ modulo $\operatorname{Map}_{p_{k}}\bigl(\mathcal{S}_{n},e_{(0,0,0)}\bigr)$. Indeed, if $\ell'\in\mathbb{Z}_k^\times$, then we write $\ell'=\ell_1^{m_1}\cdots\ell_{d_k}^{m_{d_k}}$ with $\ell_i\in U_k$, and we observe that $\varphi_{\ell'}$ and $\varphi_{\ell_1}^{m_1}\cdots\varphi_{\ell_{d_k}}^{m_{d_k}}$ have the same multiplier, so they differ by an element of $\operatorname{Map}_{p_{k}}\bigl(\mathcal{S}_{n},e_{(0,0,0)}\bigr)$. Thus, the second equality follows.

Next, suppose that $\mathcal D$ topologically generates $\mathcal{A}_n$. Then the closure of the group generated by the displayed set contains $\mathcal{A}_n$ and the remaining generators, and hence it contains $\mathrm{LMap}_{p_k}(\mathcal{S}_n)$. Moreover, it is contained in $\mathrm{LMap}_{p_k}(\mathcal{S}_n)$, since this group is closed by Lemma~\ref{lem:open_liftable}. Finally, for the lower bound, we note that the multiplier homomorphism is continuous onto the finite discrete group $\mathbb{Z}_k^\times$, since its kernel $\operatorname{Map}_{p_{k}}\bigl(\mathcal{S}_{n},e_{(0,0,0)}\bigr)$ is open by Lemma~\ref{lem:open_liftable}. Hence, the image of any topological generating set generates $\mathbb{Z}_k^\times$, and our assertion follows.
\end{proof}

\subsection{Cutting and attaching}\label{sec:cut-attach}

\rev{We now} establish two tools that we will use to generate $\mathcal{A}_n$. For $n\ge1$, let $Q_n=\mathcal{S}_n-a_{(0,0)}$ denote the surface obtained by cutting $\mathcal{S}_n$ along $a_{(0,0)}$ and capping the two resulting boundary components with disks containing marked points $q_1$ and $q_2$. Then $Q_n$ has $n$ nonplanar ends, and we write $\mathrm{Map}(Q_n;q_1,q_2)$ for the group of mapping classes of $Q_n$ that fix $q_1$ and $q_2$. Let $Q_n^\circ=Q_n\setminus\{q_1,q_2\}$, and let $\mathrm{PMap}(Q_n^\circ)\le\mathrm{Map}(Q_n;q_1,q_2)$ be its pure mapping class group, with subgroup $\mathrm{PMap}_c(Q_n^\circ)$ of compactly supported mapping classes. For a compact surface $K$ with marked points, $\mathrm{PMap}(K)$ will denote the group of isotopy classes of homeomorphisms of $K$ that fix $\partial K$ pointwise and fix each marked point. If $K\subset Q_n$, then extension by the identity gives a homomorphism $\mathrm{PMap}(K)\to\mathrm{Map}(Q_n;q_1,q_2)$, and we use the same symbols for elements of $\mathrm{PMap}(K)$ and their images. We note that Lemma~\ref{lem:cutting} below is the analogue for $\mathcal{S}_n$ of \rev{the first step in the proof of~\cite[Lemma~3.4]{deyGen}}. However, in contrast with the closed case, $\mathrm{Map}(Q_n;q_1,q_2)$ is not finitely generated \rev{as an abstract group}, and so we will also require the topological part of the lemma.

\begin{lemma}[Cutting lemma]\label{lem:cutting}
For $n\geq1$, cutting along $a_{(0,0)}$ induces a continuous open surjection $\pi\colon \mathcal{A}_n\to\mathrm{Map}(Q_n;q_1,q_2)$ with kernel $\langle T_{a_{(0,0)}}\rangle$. Consequently, if $F\subset \mathcal{A}_n$ and $\pi(F)$ topologically generates $\mathrm{Map}(Q_n;q_1,q_2)$, then $F\cup\{T_{a_{(0,0)}}\}$ topologically generates $\mathcal{A}_n$. In particular, $d_{\mathrm{top}}(\mathcal{A}_n)\leq 1+d_{\mathrm{top}}\bigl(\mathrm{Map}(Q_n;q_1,q_2)\bigr)$.
\end{lemma}

\begin{proof}
First, as for surfaces of finite type \cite[Proposition~3.20]{pri} (see also \rev{the exact sequence~(3.1.2) in the proof of~\cite[Lemma~3.4]{deyGen}} for closed surfaces), cutting along $a_{(0,0)}$ gives a surjection $\pi$ with kernel $\langle T_{a_{(0,0)}}\rangle$. Indeed, every element of $\mathrm{Map}(Q_n;q_1,q_2)$ has a representative that is the identity near $q_1$ and $q_2$, since a rotation about a marked point is isotopic to the identity relative to that point. Such a representative lifts to $\mathcal{S}_n$ by deleting small disks about the marked points and extending by the identity across an annulus around $a_{(0,0)}$.

Next, we show that $\pi$ is continuous and open. Since $\pi$ is a homomorphism, it suffices to check continuity at the identity. The preimage under $\pi$ of the stabilizer of finitely many curves in $Q_n$ contains the stabilizer in $\mathcal{A}_n$ of the same curves, regarded as curves in $\mathcal{S}_n$ disjoint from $a_{(0,0)}$, and this stabilizer is open in $\mathcal{A}_n$. \rev{So} $\pi$ is a continuous surjection of Polish groups, and hence it is open \cite[Section~9]{Kechris1995}.

Now, suppose that $\pi(F)$ topologically generates $\mathrm{Map}(Q_n;q_1,q_2)$. Let $g\in \mathcal{A}_n$, and let $U$ be an open neighborhood of $g$ in $\mathcal{A}_n$. Since $\pi$ is open, $\pi(U)$ is an open neighborhood of $\pi(g)$. Since $\pi(\langle F\rangle)=\langle\pi(F)\rangle$ is dense, there exist $w\in\langle F\rangle$ and $u\in U$ with $\pi(w)=\pi(u)$. Then $u\in w\ker\pi=w\langle T_{a_{(0,0)}}\rangle$, and so $U$ meets $\langle F\cup\{T_{a_{(0,0)}}\}\rangle$. Thus, $F\cup\{T_{a_{(0,0)}}\}$ topologically generates $\mathcal{A}_n$.

Finally, for the last assertion, we take $F$ to consist of one preimage under $\pi$ of each element of a topological generating set of $\mathrm{Map}(Q_n;q_1,q_2)$ of minimal cardinality, and our assertion follows.
\end{proof}

The second tool is a finite-type lemma that attaches boundary components and marked points to a surface with one boundary component. It is a relative form of the standard argument that extends generating sets to surfaces with marked points and boundary components using the capping sequence and the Birman exact sequence (compare \cite[Section~4.4]{pri}). We state it in this form, with the genus contained in a fixed subsurface $V$, since we will apply it \rev{uniformly to all stages of an exhaustion}.

\begin{lemma}[Attaching lemma]\label{lem:attaching}
Let $S$ be a compact surface with boundary $\partial S=\delta_1\sqcup\cdots\sqcup\delta_r\sqcup\delta_*$, where $r\geq0$, and with a finite set $M\subset\operatorname{int}(S)$ of marked points. Let $V\subset S\setminus M$ be a subsurface of positive genus with one boundary component such that $P=S\setminus\operatorname{int}(V)$ is planar, and let $w_1,\dots,w_s$ be the elements of $\{\delta_1,\dots,\delta_r\}\cup M$, in some order. Suppose that, for each $1\leq i\leq s$, we are given the following data:
\begin{enumerate}[(a)]
\item arcs in $P$ starting at $w_i$, namely $\tau_i$ ending at a point $v_i\in\partial V$, and $\ell_{i,h}$ ending at $w_h$ for each $h<i$, which are pairwise disjoint except at $w_i$, start at distinct points of $w_i$ if $w_i$ is a boundary curve, and have interiors disjoint from $\partial S\cup M\cup\partial V$, and
\item a simple loop $c_i\subset V$ based at $v_i$ that meets some simple closed curve of $V$ transversally in exactly one point.
\end{enumerate}
Then $\mathrm{PMap}(S)$ is generated by
\begin{enumerate}[(i)]
\item $\mathrm{PMap}(V)$,
\item the twists $T_{\delta_1},\dots,T_{\delta_r}$,
\item for $h<i$, the twist $T_{\varepsilon_{i,h}}$, where $\varepsilon_{i,h}$ is the boundary curve of a regular neighborhood of $w_i\cup\ell_{i,h}\cup w_h$ that is parallel to neither $w_i$ nor $w_h$, and
\item for $1\leq i\leq s$, the element $\psi_i=T_{a_i}T_{b_i}^{-1}$, where $a_i$ and $b_i$ are the two boundary curves of a regular neighborhood of $w_i\cup\tau_i\cup c_i$ that are not parallel to $w_i$.
\end{enumerate}
\end{lemma}

\begin{proof}
Let $H$ denote the subgroup generated by the elements in the statement. We first reduce the assertion to the case in which $S$ has only one boundary component. We cap $\delta_1,\dots,\delta_r$ with once-marked disks, and we denote the resulting surface by $\overline S$ and the new marked points by $p_1,\dots,p_r$. We extend the arcs starting at $\delta_j$ radially to $p_j$, and we write $\bar w_i$ for the marked point corresponding to $w_i$. By the capping sequence \cite[Proposition~3.19]{pri}, applied $r$ times, the induced map $\mathrm{PMap}(S)\to\mathrm{PMap}(\overline S)$ is surjective, and its kernel is generated by $T_{\delta_1},\dots,T_{\delta_r}$, which lie in $H$. Thus, it suffices to show that $H$ maps onto $\mathrm{PMap}(\overline S)$.

For $0\le i\le s$, let $G_i$ be the pure mapping class group of $\overline S$ relative to the marked points $\bar w_1,\dots,\bar w_i$ only, so that $G_s=\mathrm{PMap}(\overline S)$. After forgetting all the marked points, $\overline S$ is the union of $V$ and an annulus bounded by $\partial V$ and $\delta_*$. \rev{So} $\mathrm{PMap}(V)$ maps onto $G_0$. We will now show by induction on $i$ that $H$ maps onto $G_i$. Suppose that $H$ maps onto $G_{i-1}$. By the Birman exact sequence \cite[Theorem~4.6]{pri}, the forgetful map $G_i\to G_{i-1}$ is surjective, and its kernel is the image of the point-pushing map from $\pi_1(\overline S_i,\bar w_i)$, where $\overline S_i=\overline S\setminus\{\bar w_1,\dots,\bar w_{i-1}\}$. Therefore, it remains to show that the image of $H$ in $G_i$ contains the pushes along a generating set of $\pi_1(\overline S_i,\bar w_i)$.

For $h<i$, let $\lambda_h$ be the loop that follows $\ell_{i,h}$, goes once around $\bar w_h$, and returns along $\ell_{i,h}$. Since the arcs in (a) are disjoint except at $\bar w_i$, the loops $\lambda_h$, together with the loop that follows $\tau_i$, goes once around $\partial V$, and returns, form a free basis of the fundamental group of the planar surface $\overline P\setminus\{\bar w_1,\dots,\bar w_{i-1}\}$ based at $\bar w_i$, where $\overline P$ is the image of $P$ in $\overline S$ and the boundary curve $\delta_*$ is omitted. By gluing $V$ along $\partial V$, we see by the Seifert--van Kampen theorem that $\pi_1(\overline S_i,\bar w_i)$ is generated by the loops $\lambda_h$ with $h<i$ and the loops $\tau_i\ast\gamma\ast\tau_i^{-1}$ with $\gamma\in\pi_1(V,v_i)$.

We now show that the pushes along these loops lie in the image of $H$. First, since $\lambda_h$ is a simple loop, its push is $T_{\varepsilon_{i,h}}T_{d_h}^{-1}$ up to sign, where $d_h$ is a curve around $\bar w_h$ alone \cite[Fact~4.7]{pri}. Note that $T_{d_h}$ is trivial if $w_h\in M$, and it is the image of $T_{\delta_j}$ if $w_h=\delta_j$. Next, the loop $\tau_i\ast c_i\ast\tau_i^{-1}$ is simple, and so its push is the image of $\psi_i^{\pm1}$ by the same fact. Now, $\pi_1(V,v_i)$ is generated by a standard system of simple loops, each of which meets some simple closed curve of $V$ exactly once. We split $v_i$ into two nearby points of $\partial V$ and regard these loops as proper arcs. Each of these arcs is nonseparating, and so is the arc obtained from $c_i$. Thus, by the change of coordinates principle \cite[Section~1.3]{pri}, every such loop is of the form $f(c_i)^{\pm1}$ with $f\in\mathrm{PMap}(V)$. Since $f$ is the identity on $P$, and in particular on $\tau_i$, the naturality of point pushing gives
\[
\mathrm{Push}\bigl(\tau_i\ast f(c_i)\ast\tau_i^{-1}\bigr)=f\,\mathrm{Push}\bigl(\tau_i\ast c_i\ast\tau_i^{-1}\bigr)\,f^{-1}.
\]
Hence, all of these pushes lie in the image of $H$, and so $H$ maps onto $G_i$. For $i=s$, our assertion follows.
\end{proof}

\subsection{The Loch Ness monster}\label{sec:gen-Loch-Ness}

\begin{figure}[htbp]
    \centering
    \begin{subfigure}[b]{0.48\textwidth}
        \centering
        \begin{tikzpicture}
            \node[anchor=south west,inner sep=0] (image) at (0,0) {\includegraphics[width=0.95\linewidth]{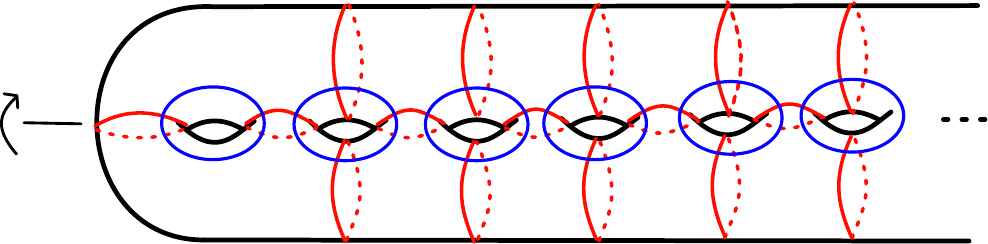}};
            \begin{scope}[x={(image.south east)},y={(image.north west)}]
                \node at (0.17, 0.3) {$a_{(0,0)}$};
                \node at (0.24, 0.75) {$b_{(0,0)}$};
                \node at (0.35, -0.1) {$a_{(1,1)}$};
                \node at (0.42, 0.75) {$b_{(1,1)}$};
                \node at (0.52, -0.1) {$a_{(2,1)}$};
                \node at (0.55, 0.75) {$b_{(2,1)}$};
                \node at (0.64, -0.1) {$a_{(3,1)}$};
                \node at (0.67, 0.75) {$b_{(3,1)}$};
                \node at (0.35, 1.1) {$a'_{(1,1)}$};
                \node at (0.52, 1.1) {$a'_{(2,1)}$};
                \node at (0.64, 1.1) {$a'_{(3,1)}$};
                \node at (0.3, 0.28) {$c_{(0,1)}$};
                \node at (0.42, 0.28) {$c_{(1,1)}$};
                \node at (0.56, 0.28) {$c_{(2,1)}$};
                \node at (0.01, 0.75) {$\pi$};
                \node at (0.01, 0.3) {$\iota$};
            \end{scope}
        \end{tikzpicture}
        \caption{Curves in $\mathcal{S}_1$.}
        \label{fig:gen_ss1}
    \end{subfigure}
    \hfill
    \begin{subfigure}[b]{0.48\textwidth}
        \centering
        \begin{tikzpicture}
            \node[anchor=south west,inner sep=0] (image) at (0,0) {\includegraphics[width=0.9\linewidth]{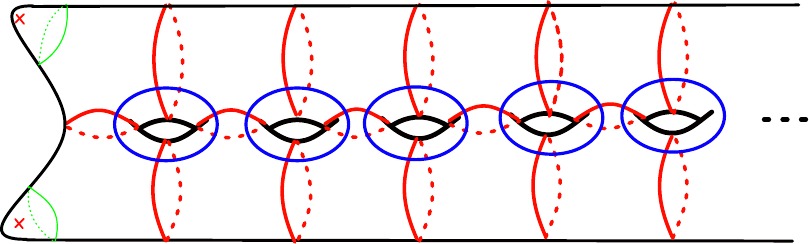}};
            \begin{scope}[x={(image.south east)},y={(image.north west)}]
                \node at (0.14, 0.3) {$c_{(0,1)}$};
                \node at (0.2, -0.1) {$a_{(1,1)}$};
                \node at (0.28, 0.75) {$b_{(1,1)}$};
                \node at (0.35, -0.1) {$a_{(2,1)}$};
                \node at (0.44, 0.75) {$b_{(2,1)}$};
                \node at (0.52, -0.1) {$a_{(3,1)}$};
                \node at (0.57, 0.75) {$b_{(3,1)}$};
                \node at (0.68, -0.1) {$a_{(4,1)}$};
                \node at (0.76, 0.75) {$b_{(4,1)}$};
                \node at (0.2, 1.1) {$a'_{(1,1)}$};
                \node at (0.35, 1.1) {$a'_{(2,1)}$};
                \node at (0.52, 1.1) {$a'_{(3,1)}$};
                \node at (0.68, 1.1) {$a'_{(4,1)}$};
                \node at (0.3, 0.28) {$c_{(1,1)}$};
                \node at (0.46, 0.28) {$c_{(2,1)}$};
                \node at (0.6, 0.28) {$c_{(3,1)}$};
            \end{scope}
        \end{tikzpicture}
        \caption{Curves in $Q_1=\mathcal{S}_1-a_{(0,0)}$.}
        \label{fig:Pmap_S_1}
    \end{subfigure}
    \caption{Curves in $\mathcal{S}_1$ and in $Q_1$, and the rotations $\pi$ and $\iota$. \rev{Panel (B) is included for orientation only. Of the curves in $Q_1$, only $a_{(1,1)}$, $b_{(1,1)}$, $c_{(0,1)}$, and $a'_{(1,1)}$ are used in the proofs.}}
    \label{fig:gen_Ss_1}
\end{figure}

\begin{figure}[htbp]
\centering
\begin{tikzpicture}
    \node[anchor=south west,inner sep=0] (image) at (0,0) {\includegraphics[width=5.55cm]{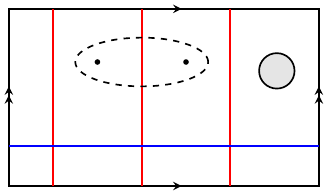}};
    \begin{scope}[x={(image.south east)},y={(image.north west)}]
        \node at (0.845, 0.636) {$d$};
        \node at (0.342, 0.682) {$q_1$};
        \node at (0.523, 0.682) {$q_2$};
        \node at (0.324, 0.875) {$\eta$};
        \node at (0.162, -0.050) {$a'_{(1,1)}$};
        \node at (0.432, -0.050) {$c_{(0,1)}$};
        \node at (0.703, -0.050) {$a_{(1,1)}$};
        \node at (1.074, 0.250) {$b_{(1,1)}$};
    \end{scope}
\end{tikzpicture}
\caption{The first handle of $Q_1$, cut open to a square.}
\label{fig:first-handle}
\end{figure}

In this subsection, we will show that $\mathcal{A}_1$ is topologically generated by seven elements. To this end, we will use the curves shown in Figure~\ref{fig:gen_ss1} and the local configuration near the first handle of $Q_1$ shown in Figure~\ref{fig:first-handle}. Namely, the three meridians $a_{(1,1)},c_{(0,1)},a'_{(1,1)}$ are pairwise disjoint and meet $b_{(1,1)}$ once each, the punctured annulus between $a'_{(1,1)}$ and $c_{(0,1)}$ contains $q_1$, and the punctured annulus between $c_{(0,1)}$ and $a_{(1,1)}$ contains $q_2$.

In Figure~\ref{fig:first-handle}, we show the first handle of $Q_1$ cut open to a square, where opposite sides are identified in the directions of the arrows. The hole bounded by $d$ faces the remaining handles, and \rev{$\eta$} bounds a disk containing $q_1$ and $q_2$. Note that the three meridians $a'_{(1,1)}$, $c_{(0,1)}$ and $a_{(1,1)}$ cut the first handle into two once-marked annuli and a pair of pants incident to $d$, and that $b_{(1,1)}$ crosses each of these regions in an arc. Hence, a regular neighborhood of $a_{(1,1)}\cup c_{(0,1)}\cup a'_{(1,1)}\cup b_{(1,1)}$ has one boundary curve parallel to $d$ and two peripheral boundary curves. If we omit $c_{(0,1)}$, then the two marked regions merge, and so the regular neighborhood of the chain $a_{(1,1)},b_{(1,1)},a'_{(1,1)}$ has boundary curves parallel to $d$ and $\eta$. Since the peripheral twists are trivial, the star relation and the three-chain relation \cite[Section~5.2 and Proposition~4.12]{pri} give
\begin{equation}\label{eq:T-epsilon}
T_\eta=\bigl(T_{a_{(1,1)}}T_{b_{(1,1)}}T_{a'_{(1,1)}}\bigr)^4\bigl(T_{a_{(1,1)}}T_{c_{(0,1)}}T_{a'_{(1,1)}}T_{b_{(1,1)}}\bigr)^{-3}.
\end{equation}
We note that these relations hold for either convention for the direction of Dehn twists\rev{, since} changing the convention reverses the order of the factors, which replaces the star word by its conjugate under $T_{b_{(1,1)}}$, since the meridian twists commute, and replaces the three-chain word by the word of the reversed chain.
\begin{figure}[htbp]
\centering
\begin{tikzpicture}
    \node[anchor=south west,inner sep=0] (image) at (0,0) {\includegraphics[width=11.4cm]{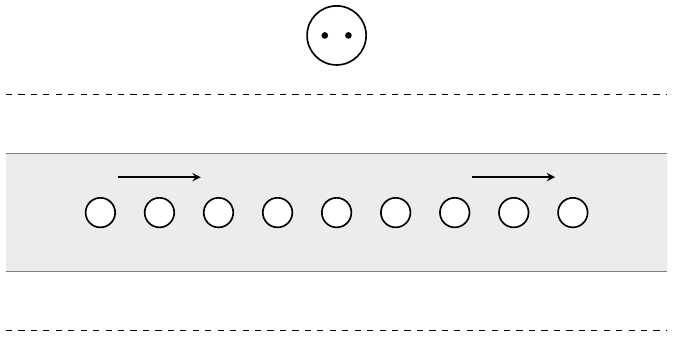}};
    \begin{scope}[x={(image.south east)},y={(image.north west)}]
        \node at (1.053, 0.544) {\small $y=1$};
        \node at (1.057, 0.193) {\small $y=-1$};
        \node at (1.053, 0.719) {\small $y=2$};
        \node at (1.057, 0.018) {\small $y=-2$};
        \node at (0.412, 0.272) {\small $\Sigma_{-1}$};
        \node at (0.500, 0.272) {\small $\Sigma_{0}$};
        \node at (0.588, 0.272) {\small $\Sigma_{1}$};
        \node at (0.044, 0.368) {$\cdots$};
        \node at (0.956, 0.368) {$\cdots$};
        \node at (0.237, 0.518) {\small $\sigma$};
        \node at (0.763, 0.518) {\small $\sigma$};
        \node at (0.482, 0.933) {\scriptsize $q_1$};
        \node at (0.518, 0.933) {\scriptsize $q_2$};
        \node at (0.575, 0.956) {\small $\Delta$};
        \node at (0.816, 0.895) {\small $\sigma=\mathrm{id}$ on $|y|\ge 2$};
    \end{scope}
\end{tikzpicture}
\caption{The planar model of $Q_1$ and the shift $\sigma$.}
\label{fig:planar-model}
\end{figure}

\subsubsection*{The planar model and the shift}

We now build a model of $Q_1$ (see Figure~\ref{fig:planar-model}). First, we remove disjoint disks of radius $1/4$ centered at $(j,0)$ in the plane, $j\in\mathbb{Z}$, and we attach identical one-holed tori $\Sigma_j$ along their boundaries. We put the two marked points in a small disk $\Delta$ centered at $(0,3)$. The resulting surface has one end accumulated by genus, since the exterior of each sufficiently large rectangle, together with its attached handles, is connected. Thus, by the classification of surfaces \cite{Richards1963}, this model identifies with $Q_1$, with the marked points corresponding. We fix the identification as follows. Let $\mathcal N_0$ be a genus-one neighborhood of $\Sigma_0$ enlarged by a thin band to $\Delta$. The first handle of $Q_1$, enlarged to contain the disk bounded by $\eta$, has a neighborhood of the same type, which contains $a_{(1,1)},b_{(1,1)},c_{(0,1)},a'_{(1,1)}$. We identify these two neighborhoods so that $a_{(1,1)}$ and $b_{(1,1)}$ go to a meridian and a longitude of $\Sigma_0$, and the disk bounded by $\eta$ goes into $\Delta$. The complements of the two neighborhoods are one-ended surfaces of infinite genus with one boundary component, and hence they are homeomorphic \cite{BrownMesser1979,Richards1963}. We extend the identification across them.

Next, we choose a continuous function $\rho\colon\mathbb R\to[0,1]$ equal to $1$ for $|y|\le1$ and equal to $0$ for $|y|\ge2$. The map $(x,y)\mapsto(x+\rho(y),y)$ extends by the chosen identifications of the one-holed tori to a homeomorphism $\sigma$ of $Q_1$, which we call the \emph{shift}. It translates the strip $|y|\le1$ by one unit, so that $\sigma(\Sigma_j)=\Sigma_{j+1}$, and it is the identity on $|y|\ge2$, in particular near $\Delta$. Since $\sigma$ is the identity near $q_1$ and $q_2$, it lifts to $\mathcal{S}_1$ as in the proof of Lemma~\ref{lem:cutting}, and we use the same symbol $\sigma$ for the resulting element of $\mathcal{A}_1$. Finally, let $\gamma$ be the band sum of parallel copies of $a_{(1,1)}$ and $\sigma(a_{(1,1)})$ on their facing sides, along a band in $|y|<1$ between $\Sigma_0$ and $\Sigma_1$. Then $\sigma^i(a_{(1,1)})$ and $\sigma^i(b_{(1,1)})$ are a meridian and a longitude of $\Sigma_i$, and $\sigma^j(\gamma)$ joins $\Sigma_j$ to $\Sigma_{j+1}$. With this notation in place, we have the following.

\begin{prop}\label{prop:seven}
The group $\mathcal{A}_1$ is topologically generated by the seven elements
\[
\mathcal D=\bigl\{T_{a_{(0,0)}},\ \sigma,\ T_{a_{(1,1)}},\ T_{b_{(1,1)}},\ T_{c_{(0,1)}},\ T_{a'_{(1,1)}},\ T_\gamma\bigr\},
\]
where $\sigma$ is the shift and $\gamma$ is the curve defined above.
\end{prop}

\begin{proof}
We begin by exhausting $Q_1$ by large rectangles containing the handles $\Sigma_{-m},\dots,\Sigma_m$, together with their attached tori, and containing $\mathcal N_0$. We call the resulting stage $K_m$. \rev{Clearly,} $K_m$ is a compact surface of genus $2m+1$ with one boundary component and the two marked points. Let $C_m\subset K_m$ be the unmarked core obtained by leaving out a collar of $\partial K_m$, the disk bounded by $\eta$, and a thin band joining this disk to the collar, chosen above $\Sigma_0$ and away from the connector bands. Then $C_m$ has genus $2m+1$ and one boundary component, and $K_m\setminus\operatorname{int}(C_m)$ is an annulus containing both marked points. The curves $\sigma^i(a_{(1,1)})$, $\sigma^i(b_{(1,1)})$ for $|i|\le m$ and $\sigma^j(\gamma)$ for $-m\le j<m$ lie in $C_m$, and they form a Lickorish configuration, that is, the handles are linearly ordered, the first two curves are a meridian and a longitude of each handle, and the third joins consecutive handles as a band sum of their meridians. Hence, by the one-boundary Dehn--Lickorish theorem \cite[Section~4.4]{pri}, their twists, which are conjugates of $T_{a_{(1,1)}}$, $T_{b_{(1,1)}}$, and $T_\gamma$ by powers of $\sigma$, generate $\mathrm{PMap}(C_m)$.

Next, we apply Lemma~\ref{lem:attaching} to $S=K_m$, with $r=0$, $M=\{q_1,q_2\}$, $w_1=q_1$, $w_2=q_2$, and $V=C_m$. For $w_2$, let $\lambda_2$ be a core curve of the annulus between $c_{(0,1)}$ and $a_{(1,1)}$ that passes through $q_2$ and meets $K_m\setminus\operatorname{int}(C_m)$ in an arc. Up to homotopy, $\lambda_2=\tau_2\ast c_2\ast\tau_2^{-1}$, where $\tau_2$ is an arc from $q_2$ to $\partial C_m$ and $c_2\subset C_m$ is a loop meeting $b_{(1,1)}$ once. Let $\ell_{2,1}$ be an arc from $q_2$ to $q_1$ inside the disk bounded by $\eta$, disjoint from $\tau_2$ except at $q_2$. For $w_1$, we proceed in the same way with a core curve $\lambda_1$ of the annulus between $a'_{(1,1)}$ and $c_{(0,1)}$ through $q_1$. Then $\varepsilon_{2,1}=\eta$, the element $\psi_2$ of Lemma~\ref{lem:attaching} is $\bigl(T_{c_{(0,1)}}T_{a_{(1,1)}}^{-1}\bigr)^{\pm1}$, and $\psi_1$ is $\bigl(T_{a'_{(1,1)}}T_{c_{(0,1)}}^{-1}\bigr)^{\pm1}$. Thus, by Lemma~\ref{lem:attaching} together with~\eqref{eq:T-epsilon}, $\mathrm{PMap}(K_m)$ lies in the group generated by $\sigma$ and the twists about $a_{(1,1)},b_{(1,1)},c_{(0,1)},a'_{(1,1)},\gamma$.

Finally, since $Q_1^\circ$ has only one nonplanar end, $\mathrm{PMap}_c(Q_1^\circ)$ is dense in the group $\mathrm{PMap}(Q_1^\circ)=\mathrm{Map}(Q_1;q_1,q_2)$ \cite{TGen1}, and every compactly supported class lies in the image of some $\mathrm{PMap}(K_m)$. Hence, the images under $\pi$ of the elements of $\mathcal D$ other than $T_{a_{(0,0)}}$ topologically generate $\mathrm{Map}(Q_1;q_1,q_2)$, where we regard the curves $a_{(1,1)},b_{(1,1)},c_{(0,1)},a'_{(1,1)},\gamma$ as curves in $\mathcal{S}_1$ disjoint from $a_{(0,0)}$. Note that $a_{(1,1)},b_{(1,1)},c_{(0,1)},a'_{(1,1)}$ are then the curves of Figure~\ref{fig:gen_ss1}. Therefore, our assertion follows from Lemma~\ref{lem:cutting}.
\end{proof}

By combining Proposition~\ref{prop:seven} with Theorem~\ref{thm:generation}, we obtain the following.

\begin{cor}\label{cor:Loch-Ness}
For $k\ge2$, the group $\mathrm{LMap}_{p_k}(\mathcal{S}_1)$ is topologically generated by $\mathcal D\cup\{\Phi,T_{b_{(0,0)}}^k\}\cup\{\varphi_\ell:\ell\in U_k\}$. In particular,
\[
d_k\ \le\ d_{\mathrm{top}}\bigl(\mathrm{LMap}_{p_k}(\mathcal{S}_1)\bigr)\ \le\ 9+d_k.
\]
\end{cor}

\begin{proof}
This follows directly from Proposition~\ref{prop:seven} and Theorem~\ref{thm:generation}.
\end{proof}

For prime powers, the upper bound in Corollary~\ref{cor:Loch-Ness} is $11$, and it is $10$ for odd prime powers, since their unit groups are cyclic. On the other hand, there is no absolute bound over all degrees. \rev{For example,} for a product $k$ of $m$ distinct odd primes, the Chinese remainder theorem gives an elementary abelian quotient of $(\mathbb{Z}/k\mathbb{Z})^\times$ of rank $m$, and so the dependence on $d_k$ is necessary up to an additive constant of at most nine.

\subsection{Several ends}\label{sec:several-ends}

\rev{The case $n\ge2$ requires an additional idea, since a single shift cannot enlarge a stage at all of its ends simultaneously. To overcome this, we will use $n-1$ commuting shifts, which move the stage boundaries near the first $n-1$ ends outward, together with their inverses, which do the same near the last end.} In this subsection, we will show that $\mathcal{A}_n$ is topologically generated by at most $n+12$ explicit elements for every $n\ge2$. Throughout this subsection, we will assume that $n\ge2$, and we will write $Q=Q_n$ and $Q^\circ=Q_n^\circ$. The argument follows the proof of Proposition~\ref{prop:seven}, with $n-1$ strips of handles in place of one.

\subsubsection*{A symmetric model}

\begin{figure}[htbp]
\centering
\begin{tikzpicture}
    \node[anchor=south west,inner sep=0] (image) at (0,0) {\includegraphics[width=7.28cm]{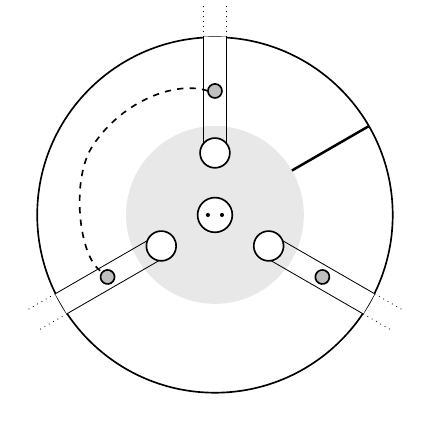}};
    \begin{scope}[x={(image.south east)},y={(image.north west)}]
        \node at (0.957, 0.481) {$\partial_n$};
        \node at (0.500, 0.644) {\scriptsize $z_1$};
        \node at (0.375, 0.428) {\scriptsize $z_2$};
        \node at (0.625, 0.428) {\scriptsize $z_3$};
        \node at (0.553, 0.601) {\scriptsize $\partial_1$};
        \node at (0.567, 0.788) {\scriptsize $\Sigma_{1,0}$};
        \node at (0.284, 0.303) {\scriptsize $\Sigma_{2,0}$};
        \node at (0.716, 0.303) {\scriptsize $\Sigma_{3,0}$};
        \node at (0.553, 0.942) {\scriptsize $\Omega_1$};
        \node at (0.433, 0.500) {\tiny $q_1$};
        \node at (0.567, 0.500) {\tiny $q_2$};
        \node at (0.500, 0.435) {\scriptsize $\Delta$};
        \node at (0.380, 0.553) {\small $W$};
        \node at (0.803, 0.649) {$\vartheta$};
        \node at (0.188, 0.680) {$\chi_1$};
    \end{scope}
\end{tikzpicture}
\caption{The stage $K_0$ of the model of $Q$ for $n=4$.}
\label{fig:several-ends}
\end{figure}

We now build a model of $Q$ (see Figure~\ref{fig:several-ends}). Let $O$ be a $2$-sphere with $n$ open disks removed, where the boundary curves $\partial_1,\dots,\partial_{n-1}$ are centered at equally spaced points of the equator, and $\partial_n$ is centered at the north pole. Let $\Delta\subset O$ be a small disk centered at the south pole that contains $q_1$ and $q_2$. Let $\rho_0$ be the rotation of $O$ by $2\pi/(n-1)$ about the polar axis, so that $\rho_0(\partial_j)=\partial_{j+1}$ for $j<n$, with indices modulo $n-1$. For $1\le j\le n-1$, let $\Omega_j=\mathbb{R}\times[-3,3]$ be a strip with coordinates $(t,y)$. We remove the open disks of radius $1/4$ about the points $(i,0)$, $i\in\mathbb{Z}$, and we attach identical one-holed tori $\Sigma_{j,i}$ along their boundaries. The strips are placed as follows. First, $[-1/2,1/2]\times[-3,3]\subset\Omega_j$ is a band in $O$ from $\partial_j$ to $\partial_n$ along a meridian, with $t$ increasing toward the north and the bands permuted by $\rho_0$. Next, we attach to each $\partial_j$ with $j<n$ a half-cylinder $L_j\cong(-\infty,-1/2]\times S^1$ that contains $(-\infty,-1/2]\times[-3,3]\subset\Omega_j$, and to $\partial_n$ a half-cylinder $L_n\cong[1/2,\infty)\times S^1$ that contains the parts $[1/2,\infty)\times[-3,3]$ of all strips as disjoint sectors. We call the sector of $O\cup L_n$ between $\Omega_j$ and $\Omega_{j+1}$ the $j$-th sector. In Figure~\ref{fig:several-ends}, we show the case $n=4$ in stereographic projection from the north pole, so that $\partial_n$ is the outer circle and $\Delta$ lies at the center. In this figure, each strip $\Omega_j$ crosses $O$ from $\partial_j$ to $\partial_n$, only the tori $\Sigma_{j,0}$ are drawn, the dotted lines indicate that the strips continue into $L_n$, and the label $z_j$ marks the curve $\partial_j$ along which $L_j$ is attached.

The resulting surface has infinite genus, and its ends are the ends $z_j$ of the half-cylinders $L_j$. Since each $z_j$ is accumulated by genus, this surface is homeomorphic to $Q$ by the classification of surfaces \cite{Richards1963}, with the marked points corresponding, and we fix such an identification. By choosing the attachments equivariantly, $\rho_0$ extends to a homeomorphism $\mathcal{R}_0$ of $Q$ of order $n-1$ that permutes the strips, the half-cylinders $L_1,\dots,L_{n-1}$, and the tori, and preserves $L_n$. We modify $\mathcal{R}_0$ inside $\Delta$ so that it fixes $q_1$ and $q_2$, and we denote the resulting homeomorphism by $\mathcal{R}$. Then $\mathcal{R}$ agrees with $\mathcal{R}_0$ outside $\Delta$, and $\mathcal{R}$ induces an $(n-1)$-cycle on the ends that fixes $z_n$. Furthermore, let $\theta\in\mathrm{Map}(Q;q_1,q_2)$ be a mapping class that exchanges $z_{n-1}$ and $z_n$ and fixes the other ends. Since $\mathrm{Sym}(n)$ is generated by the cycle $(1\,2\,\cdots\,n-1)$ and the transposition $(n-1\ n)$, the classes $\mathcal{R}$ and $\theta$ induce a generating set of the group of permutations of the ends.

We choose $\rho$ as in the definition of the shift in Section~\ref{sec:gen-Loch-Ness}, equal to $1$ for $|y|\le1$ and to $0$ for $|y|\ge2$. The map $(t,y)\mapsto(t+\rho(y),y)$ on $\Omega_1$ extends by the identifications of the tori to a homeomorphism $\sigma_1$ of $Q$ that is the identity outside $\Omega_1$. Note that $\sigma_1$ is a handle shift from $z_1$ to $z_n$. We put $\sigma_j=\mathcal{R}^{j-1}\sigma_1\mathcal{R}^{1-j}$, which is the corresponding shift of $\Omega_j$. Since the shifts $\sigma_1,\dots,\sigma_{n-1}$ have disjoint supports, they commute. For $m\ge0$, we put
\[
\Theta_m^{-}=\sigma_1^{-m}\sigma_2^{-m}\cdots\sigma_{n-1}^{-m},\qquad \Theta_m^{+}=\sigma_1^{m}\sigma_2^{m}\cdots\sigma_{n-1}^{m}.
\]
Then $\Theta_m^{\pm}$ is the identity outside the strips and carries $\Sigma_{j,i}$ to $\Sigma_{j,i\pm m}$.

\subsubsection*{Stages}

Let $K_0$ be the compact surface $O\cup\bigcup_{j}\Sigma_{j,0}$, which has genus $n-1$, boundary curves $\partial_1,\dots,\partial_n$, and marked points $q_1,q_2$. For $m\ge0$, let
\[
\delta_j^{(m)}=\Theta_m^{-}(\partial_j)\ \ (1\le j\le n-1),\qquad \delta_n^{(m)}=\Theta_m^{+}(\partial_n),
\]
and let $K_m$ be the compact subsurface of $Q$ bounded by these $n$ curves. Inside $\Omega_j$, the curve $\delta_j^{(m)}$ (resp.\ $\delta_n^{(m)}$) is the image of the segment $t=-1/2$ (resp.\ $t=1/2$) under the shear, and so it lies in $\{t\le-1/2\}$ (resp.\ $\{t\ge1/2\}$). \rev{So} the $n$ curves are pairwise disjoint, $K_m$ contains $K_0$ and the tori $\Sigma_{j,i}$ with $|i|\le m$, and $K_m$ has genus $g_m=(n-1)(2m+1)$. Moreover, $\delta_j^{(m)}$ coincides with the circle $t=-m-1/2$ of $L_j$ on $\{|y|\le1\}$, and elsewhere these two curves cobound a disk containing no torus and no marked point. The same holds for $\delta_n^{(m)}$ and the circle $t=m+1/2$ of $L_n$. Hence, $K_m$ is isotopic, by an isotopy fixing $q_1$ and $q_2$, to the subsurface cut off by these circles. Since the latter subsurfaces exhaust $Q$, it follows that every compactly supported mapping class of $Q$ fixing $q_1$ and $q_2$ lies in the image of $\mathrm{PMap}(K_m)$ for some $m$.

Next, let $W\subset O$ be the part of $O$ south of a latitude chosen slightly above the equator, which is the shaded region in Figure~\ref{fig:several-ends}. It is a planar surface with boundary curves $\partial_1,\dots,\partial_{n-1}$ and $\partial W$, it contains $\Delta$, it is invariant under $\mathcal{R}$, and it meets each $\Omega_j$ in a collar $[-1/2,-1/2+\rev{s}]\times[-3,3]$ of $\partial_j$ with $0<s<1/4$. Let $\vartheta$ be an arc in the $(n-1)$-st sector, outside all strips, from $\partial W$ to $\partial_n$ (see Figure~\ref{fig:several-ends} for $n=4$). Since $\Theta_m^{\pm}$ is the identity outside the strips, $\vartheta$ still joins $\Theta_m^-(\partial W)$ to $\delta_n^{(m)}$. Let
\[
P_m=\Theta_m^{-}(W)\cup U_m,\qquad V_m=\overline{K_m\setminus P_m},
\]
where $\rev{U_m}$ is a regular neighborhood of $\vartheta\cup\delta_n^{(m)}$ in $\overline{K_m\setminus\Theta_m^-(W)}$. Then $P_m$ is a planar surface with boundary curves $\delta_1^{(m)},\dots,\delta_n^{(m)}$ and one further curve, which is $\partial V_m$. Hence, $V_m$ is connected, has one boundary component and genus $g_m$, contains no marked point, and contains the tori $\Sigma_{j,i}$ with $|i|\le m$.

\subsubsection*{Seeds}

\rev{Before verifying the hypotheses of Lemma~\ref{lem:attaching}, we fix the seed elements, which will generate all the remaining elements that we require by translation. To this end, we} \rev{first} fix the curves on $K_0$. Let $\mu_{1,0}$ and $\nu_{1,0}$ be a meridian and a longitude of $\Sigma_{1,0}$, meeting once. Let $\kappa_{1,0}$ be the band sum of parallel copies of $\mu_{1,0}$ and $\sigma_1(\mu_{1,0})$ along an arc in $\{|y|<1/4\}$, as in the definition of $\gamma$ in Section~\ref{sec:gen-Loch-Ness}. Let $\chi_1$ be the band sum of parallel copies of $\mu_{1,0}$ and $\mathcal{R}(\mu_{1,0})$ along an arc that leaves $\Omega_1$ through its edge facing the first sector, crosses this sector north of $W$, and enters $\Omega_2$ through its edge facing the first sector (see the dashed curve in Figure~\ref{fig:several-ends}). Inside the strips, the arc runs in the direction of $y$ within $\{|t|<1/8\}$, starting from the top of the hole of $\Sigma_{1,0}$ and ending at the bottom of the hole of $\Sigma_{2,0}$. For $j<n$ and $i\in\mathbb{Z}$, we put
\[
\mu_{j,i}=\sigma_j^{\,i}\mathcal{R}^{j-1}(\mu_{1,0}),\quad \nu_{j,i}=\sigma_j^{\,i}\mathcal{R}^{j-1}(\nu_{1,0}),\quad \kappa_{j,i}=\sigma_j^{\,i}\mathcal{R}^{j-1}(\kappa_{1,0}),\quad \chi_j=\mathcal{R}^{j-1}(\chi_1).
\]
Then $\mu_{j,i},\nu_{j,i}$ are a meridian and a longitude of $\Sigma_{j,i}$, and $\kappa_{j,i}$ joins $\Sigma_{j,i}$ to $\Sigma_{j,i+1}$.

Next, we choose the arcs and loops in $W$ that we will require for Lemma~\ref{lem:attaching}. Let $\tau_1$ be the arc in $\Omega_1\cap W$ from $\partial_1$ to $\partial W$ along $y=0$, and let $c_{\delta}$ be the loop based at its endpoint that follows $y=0$ to the hole of $\Sigma_{1,0}$, goes once along $\mu_{1,0}$, and returns. Then $c_\delta$ meets $\nu_{1,0}$ exactly once. We choose arcs in $W$ from $\partial_1$ to $q_1$, to $q_2$, and to $\partial_{1+d}$ for $1\le d\le n-2$, such that together with $\tau_1$ they are pairwise disjoint except at $\partial_1$. Let $\zeta_l$ and $\xi_d$ be the curves of Lemma~\ref{lem:attaching} for the arcs to $q_l$ and to $\partial_{1+d}$, respectively, that is, the boundary curves of regular neighborhoods of $\partial_1\cup q_l$ and $\partial_1\cup \partial_{1+d}$ together with these arcs, and let $\psi_\delta$ be the element of Lemma~\ref{lem:attaching} for $\partial_1,\tau_1,c_\delta$. Finally, we place the configuration of Figure~\ref{fig:first-handle} at $\Sigma_{1,0}$. For this, we choose disjoint arcs from $q_1$ and $q_2$ through $W$ and along $\Omega_1$ to the hole of $\Sigma_{1,0}$, and we let $\mu'$ (resp.\ $\mu''$) be the band sum of a parallel copy of $\mu_{1,0}$ with a small loop around $q_2$ (resp.\ around $q_1$ and $q_2$) along these arcs. Then $\mu'',\mu',\mu_{1,0},\nu_{1,0}$ form the configuration of $a'_{(1,1)},c_{(0,1)},a_{(1,1)},b_{(1,1)}$ in Figure~\ref{fig:first-handle}, and we denote by $\eta_0$ the curve corresponding to $\eta$. In particular, \eqref{eq:T-epsilon} expresses $T_{\eta_0}$ in terms of $T_{\mu_{1,0}},T_{\nu_{1,0}},T_{\mu'},T_{\mu''}$. We note that all of these arcs, loops, and curves are disjoint from $\vartheta$ and from the curves $\chi_j$.

We define the seed set $\mathcal F_n$ to consist of the following elements:
\begin{enumerate}[(i)]
\item the shift $\sigma_1$, the rotation $\mathcal{R}$ (for $n\ge3$), and the transposition $\theta$;
\item the twists $T_{\mu_{1,0}}$, $T_{\nu_{1,0}}$, $T_{\kappa_{1,0}}$, and $T_{\chi_1}$ (for $n\ge3$);
\item the twist $T_{\partial_1}$;
\item the twists $T_{\xi_d}$ for $1\le d\le n-2$, the twists $T_{\zeta_1}$, $T_{\zeta_2}$, and the element $\psi_\delta$;
\item the twists $T_{\mu'}$ and $T_{\mu''}$.
\end{enumerate}
\rev{We note that $\mathcal F_n$ has $n+11$ elements for $n\ge3$, and that $\mathcal F_2$ has $11$ elements, since the rotation $\mathcal{R}$ and the connector $\chi_1$ are not required when $n=2$.}

\begin{prop}\label{prop:several-stages}
For every $m\ge0$, the group $\langle\mathcal F_n\rangle$ contains $\mathrm{PMap}(K_m)$.
\end{prop}

\begin{proof}
Let $H=\langle\mathcal F_n\rangle$. Note that $H$ contains $\sigma_j=\mathcal{R}^{j-1}\sigma_1\mathcal{R}^{1-j}$ for every $j$, and hence it also contains $\Theta_m^{\pm}$. We will apply Lemma~\ref{lem:attaching} to $S=K_m$ with $M=\{q_1,q_2\}$, $\delta_j=\delta_j^{(m)}$ for $j<n$, $\delta_*=\delta_n^{(m)}$, and $V=V_m$, using the enumeration
\[
w_1=q_1,\quad w_2=q_2,\quad w_{2+j}=\delta_j^{(m)}\ \ (1\le j\le n-1).
\]

We first show that $\mathrm{PMap}(V_m)\subset H$. We order the tori of $V_m$ linearly as follows. We traverse the tori $\Sigma_{j,i}$, $|i|\le m$, of the $j$-th strip in decreasing order of $i$ if $j$ is odd and in increasing order of $i$ if $j$ is even, and we traverse the strips in the order $1,\dots,n-1$. Consecutive tori in the same strip are joined by the curves $\kappa_{j,i}$, $-m\le i<m$. For $1\le j\le n-2$, the last torus of the $j$-th strip and the first torus of the $(j+1)$-st strip are $\Sigma_{j,-m},\Sigma_{j+1,-m}$ if $j$ is odd and $\Sigma_{j,m},\Sigma_{j+1,m}$ if $j$ is even. They are joined by
\[
\chi_j^{(m)}=\Theta_m^{-}(\chi_j)\ \ (j\text{ odd}),\qquad \chi_j^{(m)}=\Theta_m^{+}(\chi_j)\ \ (j\text{ even}).
\]
We now check that these curves lie in $V_m$ and are disjoint as required. The curves $\mu_{j,i},\nu_{j,i}$ lie in the tori, and the arcs of $\kappa_{j,i}$ lie in the cores $\{|y|<1/4\}$ between consecutive holes, and so they avoid $P_m$, which meets the cores only near $t=-m-1/2$ and $t=m+1/2$. The curve $\Theta_m^{-}(\chi_j)$ is disjoint from $\Theta_m^-(W)$ and from $\vartheta=\Theta_m^-(\vartheta)$, since $\chi_j$ is. The curve $\Theta_m^{+}(\chi_j)$ meets each of the two strips it crosses only in $\{t\ge-1/8\}$, while $\Theta_m^-(W)$ meets the strips only in $\{t\le-1/2+s\}$. Moreover, $\Theta_m^{-}(\chi_j)$ meets the $(j+1)$-st strip in $\{y<0\}$ and $\Theta_m^{+}(\chi_{j+1})$ meets it in $\{y>0\}$, and similarly for the other pairs, since the shears preserve $y$. We also note that the arcs of $\Theta_m^{\pm}(\chi_j)$ leave the cores near the holes of $\Sigma_{j,\mp m}$ in the direction of $y$, away from the arcs of the curves $\kappa_{j,i}$. Now, $V_m$ is the union of the tori and a planar surface $B_m$ with one outer boundary curve, and the bands of the curves $\kappa_{j,i}$ and $\chi^{(m)}_j$ are pairwise disjoint arcs in $B_m$ joining consecutive holes. Hence, the curves $\mu_{j,i},\nu_{j,i}$ $(|i|\le m)$, $\kappa_{j,i}$ $(-m\le i<m)$, and $\chi^{(m)}_j$ form a Lickorish configuration on $V_m$ with respect to the above order, as in the proof of Proposition~\ref{prop:seven}. Thus, by the one-boundary Dehn--Lickorish theorem \cite[Section~4.4]{pri}, their twists generate $\mathrm{PMap}(V_m)$. Since each of these twists is conjugate to a seed by an element of $H$, we have $\mathrm{PMap}(V_m)\subset H$. For instance, $T_{\mu_{j,i}}=(\sigma_j^i\mathcal{R}^{j-1})\,T_{\mu_{1,0}}\,(\sigma_j^i\mathcal{R}^{j-1})^{-1}$ and $T_{\chi^{(m)}_j}=(\Theta_m^{\pm}\mathcal{R}^{j-1})\,T_{\chi_1}\,(\Theta_m^{\pm}\mathcal{R}^{j-1})^{-1}$.

We now verify the hypotheses of Lemma~\ref{lem:attaching}. \rev{The idea is that every arc, loop, and curve that the lemma requires at the stage $K_m$ is the image of one chosen on $K_0$ under a product of the shifts and the rotation, which lies in $H$.} For $w_{2+j}=\delta_j^{(m)}$, we apply $\Theta_m^-\mathcal{R}^{j-1}$ to $\tau_1$, to $c_\delta$, and to the arcs from $\partial_1$ in $W$. Since $\mathcal{R}$ preserves $W$, fixes $q_1,q_2$, and carries $\partial_1$ to $\partial_j$, this gives an arc from $\delta_j^{(m)}$ to $\partial V_m$, a loop $\Theta_m^-\mathcal{R}^{j-1}(c_\delta)$ in $V_m$ meeting $\Theta_m^-\mathcal{R}^{j-1}(\nu_{1,0})$ exactly once, and pairwise disjoint arcs in $P_m$ from $\delta_j^{(m)}$ to $q_1$, $q_2$, and to every $\delta_h^{(m)}$ with $h\neq j$, in particular to those with $h<j$. Similarly, for $w_2=q_2$ and $w_1=q_1$, we apply $\Theta_m^-$ to the configuration of $\mu'',\mu',\mu_{1,0},\nu_{1,0}$, and we proceed as in the proof of Proposition~\ref{prop:seven}. The endpoints of the arcs to $\partial W$ lie on $\Theta_m^-(\partial W)\setminus\vartheta\subset\partial V_m$. Therefore, the hypotheses of Lemma~\ref{lem:attaching} hold, and the curves and elements of the lemma are
\[
\begin{gathered}
\Theta_m^-\mathcal{R}^{j-1}(\xi_d),\quad \Theta_m^-\mathcal{R}^{j-1}(\zeta_l),\quad \Theta_m^-\mathcal{R}^{j-1}\psi_\delta \mathcal{R}^{1-j}\Theta_m^{+},\\
\Theta_m^-(\eta_0),\quad \Theta_m^-\bigl(T_{\mu'}T_{\mu_{1,0}}^{-1}\bigr)\Theta_m^{+},\quad \Theta_m^-\bigl(T_{\mu''}T_{\mu'}^{-1}\bigr)\Theta_m^{+},
\end{gathered}
\]
\rev{up to inverses,} where we used $(\Theta_m^-)^{-1}=\Theta_m^+$. Moreover, $T_{\delta_j^{(m)}}=(\Theta_m^-\mathcal{R}^{j-1})\,T_{\partial_1}\,(\Theta_m^-\mathcal{R}^{j-1})^{-1}$. Since all of these elements lie in $H$, it follows from Lemma~\ref{lem:attaching} that $\mathrm{PMap}(K_m)\subset H$\rev{, and our assertion follows}.
\end{proof}

Recall that $\mathrm{PMap}(Q^\circ)$ is the subgroup of $\mathrm{Map}(Q;q_1,q_2)$ that fixes every end of $Q$. We will also require the following lemma.

\begin{lemma}\label{lem:shifts}
The group $\mathrm{PMap}(Q^\circ)$ is generated by $\overline{\mathrm{PMap}_c(Q^\circ)}$ and $\sigma_1,\dots,\sigma_{n-1}$.
\end{lemma}

\begin{proof}
By a theorem of Aramayona, Patel, and Vlamis \cite[Theorem~3 and Corollary~4]{TGen2}, the quotient $A=\mathrm{PMap}(Q^\circ)/\overline{\mathrm{PMap}_c(Q^\circ)}$ is free abelian of rank $n-1$, since $Q^\circ$ has exactly $n$ ends accumulated by genus. For $1\le j\le n-1$, let $\rev{\mathrm{Fl}_j}\colon\mathrm{PMap}(Q^\circ)\to\mathbb{Z}$ be the flux homomorphism of \cite[Proposition~3.3]{TGen2} associated with the class of the separating curve $\partial_j$, which cuts off the end $z_j$. Since $\mathrm{Fl}_j$ vanishes on $\overline{\mathrm{PMap}_c(Q^\circ)}$, it factors through $A$. Moreover, $\mathrm{Fl}_j(\sigma_i)\neq0$ only if $\partial_j$ separates the two ends of the handle shift $\sigma_i$, that is, only if $i=j$ \cite[Proposition~3.3]{TGen2}. Furthermore, $\mathrm{Fl}_j(\sigma_j)=\pm1$, since $\partial_j$ and $\sigma_j(\partial_j)$ cobound, up to isotopy, a subsurface of genus one. Hence, the homomorphism $(\mathrm{Fl}_1,\dots,\mathrm{Fl}_{n-1})\colon A\to\mathbb{Z}^{n-1}$ maps the images of $\sigma_1,\dots,\sigma_{n-1}$ to $\pm$ the standard basis. Since it is a surjective homomorphism between free abelian groups of the same finite rank, it is an isomorphism, and so the images of the $\sigma_j$ generate $A$. Thus, our assertion follows.
\end{proof}

We are now in a position to prove the main result of this subsection.

\begin{theorem}\label{thm:several-ends}
For $n\ge2$, the group $\mathrm{Map}(Q;q_1,q_2)$ is topologically generated by the set $\mathcal F_n$, which has at most $n+11$ elements. Consequently, $\mathcal{A}_n$ is topologically generated by at most $n+12$ explicit elements, and for $k\ge2$,
\[
d_k\ \le\ d_{\mathrm{top}}\bigl(\mathrm{LMap}_{p_k}(\mathcal{S}_n)\bigr)\ \le\ n+15+d_k.
\]
\end{theorem}

\begin{proof}
Let $\Gamma$ be the closure of $\langle\mathcal F_n\rangle$. By Proposition~\ref{prop:several-stages} and the exhaustion property of the stages $K_m$, the group $\langle\mathcal F_n\rangle$ contains every compactly supported mapping class of $Q$ fixing $q_1$ and $q_2$. Every element of $\mathrm{PMap}_c(Q^\circ)$ is of this form, and every element of $\mathrm{PMap}(K_m)$ has a representative that is the identity near $q_1$ and $q_2$, since a rotation about a marked point is isotopic to the identity relative to that point. Hence, $\Gamma\supseteq\overline{\mathrm{PMap}_c(Q^\circ)}$. Since $\sigma_1,\dots,\sigma_{n-1}\in\Gamma$, it follows from Lemma~\ref{lem:shifts} that $\mathrm{PMap}(Q^\circ)\subseteq\Gamma$. Now, $\mathrm{PMap}(Q^\circ)$ is the kernel of the action of $\mathrm{Map}(Q;q_1,q_2)$ on the $n$ nonplanar ends, and the images of $\mathcal{R}$ and $\theta$ generate the full symmetric group on these ends. Therefore, we have $\Gamma=\mathrm{Map}(Q;q_1,q_2)$. The second assertion now follows from Lemma~\ref{lem:cutting}, and the last assertion follows from Theorem~\ref{thm:generation}.
\end{proof}

Putting together Corollary~\ref{cor:Loch-Ness} and Theorem~\ref{thm:several-ends}, we obtain the following.

\begin{cor}\label{cor:fg-all}
For all $n\ge1$ and $k\ge2$, the group $\mathrm{LMap}_{p_k}(\mathcal{S}_n)$ is topologically finitely generated. More precisely, $d_{\mathrm{top}}\bigl(\mathrm{LMap}_{p_k}(\mathcal{S}_1)\bigr)\le 9+d_k$ and $d_{\mathrm{top}}\bigl(\mathrm{LMap}_{p_k}(\mathcal{S}_n)\bigr)\le n+15+d_k$ for $n\ge2$.
\end{cor}

\begin{proof}
This follows directly from Corollary~\ref{cor:Loch-Ness} and Theorem~\ref{thm:several-ends}.
\end{proof}

\begin{rem}\label{rem:several-ends}
We do not know whether $d_{\mathrm{top}}\bigl(\mathrm{LMap}_{p_k}(\mathcal{S}_n)\bigr)-d_k$ is bounded by a constant smaller than $9$ for $n=1$, or by a constant independent of $n$ in general. Note that among our seeds for $n\ge2$, only the $n-2$ twists $T_{\xi_d}$ depend on $n$. Since $\mathrm{Map}(\mathcal{S}_1)$ is topologically generated by two elements and $\mathrm{Map}(\mathcal{S}_n)$ by at most four elements for $n\ge3$ \cite[Theorems~3.7, 3.8, and~3.13]{ABGPY2026}, it is natural to ask whether $d_{\mathrm{top}}\bigl(\mathrm{LMap}_{p_2}(\mathcal{S}_1)\bigr)\le3$, and whether combining seeds into products, as in that work, reduces our bounds.
\end{rem}

\section{The infinite cyclic cover}\label{sec:inf_cover}
\begin{figure}[htbp]
    \centering
    \begin{tikzpicture}
        \node[anchor=south west,inner sep=0] (image) at (0,0)
        {\includegraphics[width=0.6\linewidth]{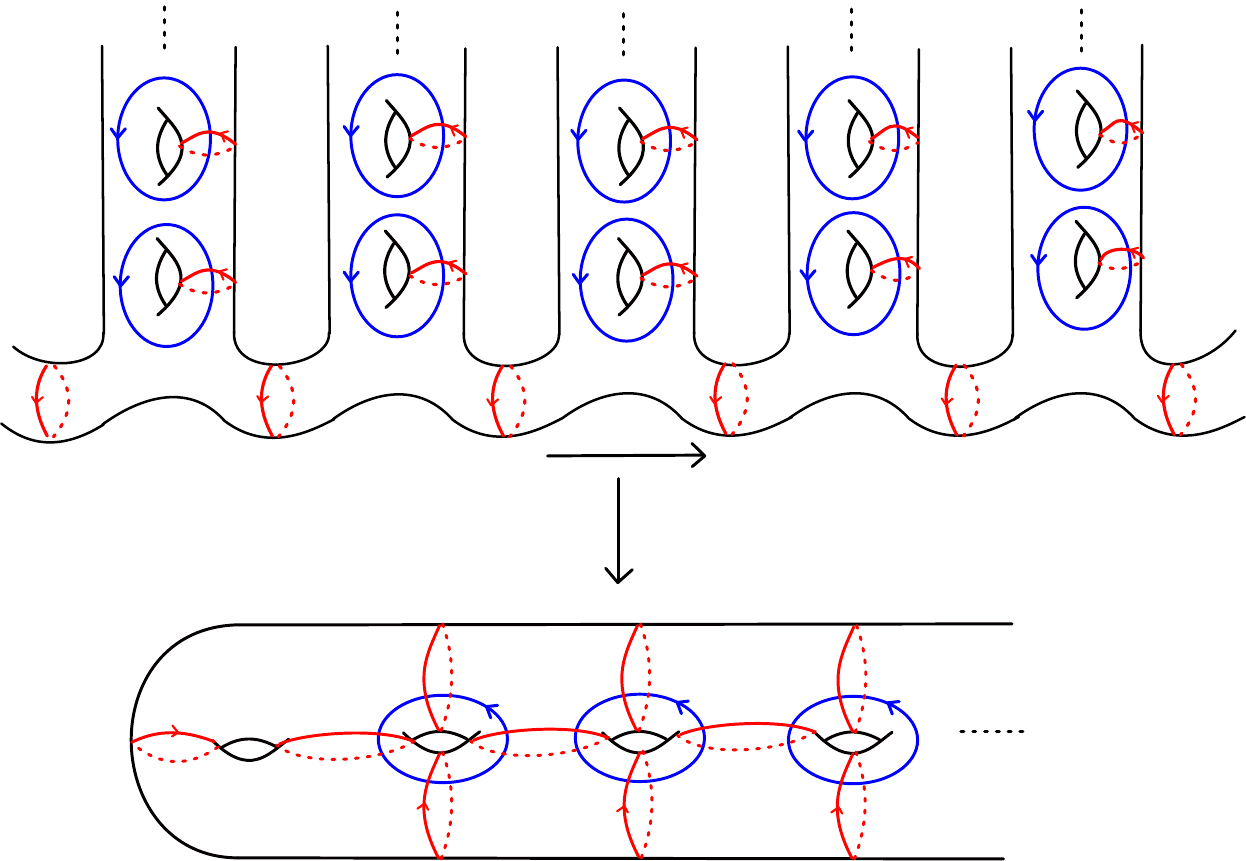}};

        \begin{scope}[
            x={(image.south east)},
            y={(image.north west)},
            every node/.style={scale=0.7}
        ]
            \node at (0.06, 0.15) {$a_{(0,0)}$};
            \node at (0.35, -0.03) {$a_{(1,1)}$};
            \node at (0.4, 0.07) {$b_{(1,1)}$};
            \node at (0.52, -0.03) {$a_{(2,1)}$};
            \node at (0.58, 0.07) {$b_{(2,1)}$};
            \node at (0.7, -0.03) {$a_{(3,1)}$};
            \node at (0.75, 0.07) {$b_{(3,1)}$};

            \node at (0.32, 0.32) {$a'_{(1,1)}$};
            \node at (0.5, 0.302) {$a'_{(2,1)}$};
            \node at (0.7, 0.32) {$a'_{(3,1)}$};

            \node at (0.28, 0.19) {$c_{(0,1)}$};
            \node at (0.43, 0.19) {$c_{(1,1)}$};
            \node at (0.61, 0.19) {$c_{(2,1)}$};

            \node at (0.55, 0.4) {$p_{\infty}$};
            \node at (0.5, 0.5) {$e_{np}$};

            \node at (0.42, 0.46) {$\bar{a}_{(0,0)}$};
            \node at (0.61, 0.46) {$\bar{a}_{(0,1)}$};
            \node at (0.8, 0.46) {$\bar{a}_{(0,2)}$};
            \node at (0.25, 0.46) {$\bar{a}_{(0,-1)}$};

            \node at (0.6, 0.68) {$\bar{a}_{(1,0)}$};
            \node at (0.5, 0.58) {$\bar{b}_{(1,0)}$};
            \node at (0.6, 0.82) {$\bar{a}_{(2,0)}$};
            \node at (0.492, 0.945) {$\bar{b}_{(2,0)}$};

            \node at (0.78, 0.68) {$\bar{a}_{(1,1)}$};
            \node at (0.68, 0.59) {$\bar{b}_{(1,1)}$};
            \node at (0.78, 0.82) {$\bar{a}_{(2,1)}$};
            \node at (0.68, 0.945) {$\bar{b}_{(2,1)}$};

            \node at (0.42, 0.69) {$\bar{a}_{(1,-1)}$};
            \node at (0.33, 0.581) {$\bar{b}_{(1,-1)}$};
            \node at (0.42, 0.82) {$\bar{a}_{(2,-1)}$};
            \node at (0.32, 0.945) {$\bar{b}_{(2,-1)}$};
        \end{scope}
    \end{tikzpicture}
    \caption{The infinite-sheeted regular cover $p_\infty:\mathcal{S}_{\infty}\to\mathcal{S}_{1}$, where $e_{np}$ is the end shift map on $\mathcal{S}_{\infty}$.}
    \label{fig:infi_S_inf}
\end{figure}

In this section, we consider the regular infinite cyclic cover of the Loch Ness monster\rev{, in analogy with the infinite-sheeted cover $q_g\colon\mathcal{L}\to S_g$ of a closed surface by the infinite ladder surface in~\cite[Section~4]{deyGen}}. Let $p_\infty\colon\mathcal{S}_\infty\to\mathcal{S}_1$ be the regular cover with deck transformation group $\mathbb{Z}$ corresponding to the kernel of the surjection
\[
\Upsilon_\infty\colon\pi_1(\mathcal{S}_1)\longrightarrow\mathbb{Z},\qquad\Upsilon_\infty(c)=\hat i(a_{(0,0)},[c]).
\]
By cutting $\mathcal{S}_1$ along $a_{(0,0)}$ and gluing copies of the cut surface in a $\mathbb{Z}$-indexed chain, we realize this cover as in Figure~\ref{fig:infi_S_inf}, where $e_{np}$ is the deck transformation that shifts the copies by one. Thus, $\mathcal{S}_\infty$ has countably many nonplanar ends and no planar ends, and by~\cite{hildentheorybigmapping26}, the cover $p_\infty$ has the Birman--Hilden property. \rev{It is now apparent that} the image of $(p_\infty)_\#\colon H_1(\mathcal{S}_\infty,\mathbb{Z})\to H_1(\mathcal{S}_1,\mathbb{Z})$ is spanned by $e_{(0,0,0)}$ and the classes $e_{(i,1,0)},e_{(i,1,1)}$, $i\in\mathbb{N}$, of the curves disjoint from $a_{(0,0)}$, that is,
\[
V:=\operatorname{Im}(p_\infty)_\#=\ker\bigl(x\mapsto\hat i(a_{(0,0)},x)\bigr).
\]

Let $\mathrm{UMap}(\mathcal{S}_1)=\bigcap_{k\ge2}\mathrm{LMap}_{p_{k}}(\mathcal{S}_{1})$, and let $\mathrm{Stab}_{\mathrm{Map}(\mathcal{S}_{1})}(e_{(0,0,0)})$ be the stabilizer of $e_{(0,0,0)}\in H_1(\mathcal{S}_1;\mathbb{Z})$. Using Theorem~\ref{thm:liftcriteria}, we first show that $\mathrm{LMap}_{p_\infty}(\mathcal{S}_1)$ coincides with $\mathrm{UMap}(\mathcal{S}_1)$.

\begin{prop}\label{prop:UMap}
We have $\mathrm{LMap}_{p_\infty}(\mathcal{S}_1)=\mathrm{UMap}(\mathcal{S}_1)=\{f\in\mathrm{Map}(\mathcal{S}_1):\ f_\#(e_{(0,0,0)})=\pm e_{(0,0,0)}\}$. In particular, $\mathrm{Stab}_{\mathrm{Map}(\mathcal{S}_{1})}(e_{(0,0,0)})$ has index $2$ in $\mathrm{LMap}_{p_\infty}(\mathcal{S}_1)$, with $\iota$ in the nontrivial coset.
\end{prop}

\begin{proof}
By the lifting criterion, $f$ lifts if and only if $f_\#$ preserves $V$, that is, if and only if there exists $\varepsilon\in\{\pm1\}$ with $\hat i\bigl(a_{(0,0)},f_\#^{-1}(x)\bigr)=\varepsilon\,\hat i(a_{(0,0)},x)$ for all $x$. Since $\hat i\bigl(a_{(0,0)},f_\#^{-1}(x)\bigr)=\hat i\bigl(f_\#(e_{(0,0,0)}),x\bigr)$ and $\hat i$ is nondegenerate on $H_1(\mathcal{S}_1,\mathbb{Z})$, this holds if and only if $f_\#(e_{(0,0,0)})=\pm e_{(0,0,0)}$. On the other hand, by Theorem~\ref{thm:liftcriteria}(iv), we have $f\in\mathrm{UMap}(\mathcal{S}_1)$ if and only if, for every $k\ge2$, the class $x=f_\#(e_{(0,0,0)})$ is congruent modulo $k$ to a unit multiple of $e_{(0,0,0)}$. This holds if and only if all coordinates of $x$ other than that of $e_{(0,0,0)}$ vanish and the remaining coordinate is a unit modulo every $k$, that is, $x=\pm e_{(0,0,0)}$. Finally, the last assertion follows from the fact that $\iota_\#=-\mathrm{id}$.
\end{proof}

Since $\mathcal{S}_1$ has no radical, $\mathrm{Stab}_{\mathrm{Map}(\mathcal{S}_{1})}(e_{(0,0,0)})$ is the group $\mathrm{Stab}_{\mathrm{Map}(\mathcal{S}_{1})}\bigl(e_{(0,0,0)}+N\bigr)$ of Section~\ref{sec:generation}. Thus, as an application of Theorem~\ref{thm:stab-hom} and Proposition~\ref{prop:seven}, we obtain the following.

\begin{cor}\label{cor:UMap_gen}
The liftable mapping class group of the infinite cyclic cover satisfies
\[
\mathrm{LMap}_{p_\infty}(\mathcal{S}_1)=\overline{\langle\mathcal D\cup\{\Phi,\iota\}\rangle}.
\]
In particular, it is topologically generated by nine elements.
\end{cor}
\begin{proof}
By Theorem~\ref{thm:stab-hom} with $n=1$, we have $\mathrm{Stab}_{\mathrm{Map}(\mathcal{S}_{1})}(e_{(0,0,0)})=\langle\mathcal{A}_1,\Phi\rangle$, and by Proposition~\ref{prop:seven}, the closure of $\langle\mathcal D\rangle$ is $\mathcal{A}_1$. Hence, the closure of $\langle\mathcal D\cup\{\Phi,\iota\}\rangle$ contains $\mathrm{Stab}_{\mathrm{Map}(\mathcal{S}_{1})}(e_{(0,0,0)})$ and $\iota$, and therefore, it contains $\mathrm{LMap}_{p_\infty}(\mathcal{S}_1)$. Moreover, it is contained in $\mathrm{LMap}_{p_\infty}(\mathcal{S}_1)$, since this group contains the open stabilizer of the unoriented curve $a_{(0,0)}$, and is therefore open and closed.
\end{proof}

Since $\mathcal I(\mathcal{S}_1)$ is normal in $\mathrm{Map}(\mathcal{S}_1)$ and lies in $\mathrm{Stab}_{\mathrm{Map}(\mathcal{S}_{1})}(e_{(0,0,0)})$, the following normal series is an immediate consequence of Proposition~\ref{prop:UMap}. Moreover, by Corollary~\ref{cor:intesection_lmap}, the groups $\mathrm{UMap}(\mathcal{S}_1)$ and $\mathrm{Stab}_{\mathrm{Map}(\mathcal{S}_{1})}(e_{(0,0,0)})$ are the inverse limits of the systems $\{\mathrm{LMap}_{p_{k}}(\mathcal{S}_{1})\}_{k\ge2}$ and $\{\operatorname{Map}_{p_{k}}(\mathcal{S}_{1},e_{(0,0,0)})\}_{k\ge2}$, ordered by divisibility.

\begin{cor}\label{cor:UMap_series}
There exists a normal series of $\mathrm{UMap}(\mathcal{S}_1)$ given by
\[
1\triangleleft\mathcal I(\mathcal{S}_1)\triangleleft\mathrm{Stab}_{\mathrm{Map}(\mathcal{S}_{1})}(e_{(0,0,0)})\triangleleft\mathrm{UMap}(\mathcal{S}_1),
\]
where the two cosets of $\mathrm{Stab}_{\mathrm{Map}(\mathcal{S}_{1})}(e_{(0,0,0)})$ in $\mathrm{UMap}(\mathcal{S}_1)$ are represented by the elements of $\langle\iota\rangle$.
\end{cor}

\appendix
\section{Connectivity of the graph \texorpdfstring{$X_N$}{X\_N}}\label{sec:XN-connected}

In this appendix, we prove Theorem~\ref{thm:XN-connected}. Let $X_N^{\mathrm{sep}}$ be the graph with the same vertices as $X_N$, in which two distinct vertices are adjacent if they have disjoint representatives whose union separates $\mathcal{S}_n$. \rev{Clearly,} every edge of $X_N$ is an edge of $X_N^{\mathrm{sep}}$. Our strategy is as follows. We first show that $X_N^{\mathrm{sep}}$ is connected by reducing to Putman's theorem for closed surfaces. We then show that every edge of $X_N^{\mathrm{sep}}$ can be replaced by a path in $X_N$. We begin with the following lemma.

\begin{lemma}\label{lem:K-injective}
Let $K\subset\mathcal{S}_n$ be a compact connected subsurface such that every component of $\mathcal{S}_n\setminus\operatorname{int}K$ is noncompact and has exactly one boundary component. Then $H_1(K;\mathbb{Z})\to H_1(\mathcal{S}_n;\mathbb{Z})$ is injective, and a class in $H_1(K;\mathbb{Z})$ maps into $N$ if and only if it lies in the span of the boundary classes of $K$. Moreover, every compact subset of $\mathcal{S}_n$ is contained in such a $K$ of genus at least $3$.
\end{lemma}

\begin{proof}
Let $C_1,\dots,C_m$ be the complementary components, with $\partial C_i=\beta_i$. By Lefschetz duality, we have $H_2(C_i,\beta_i;\mathbb{Z})\cong H^0_c(C_i;\mathbb{Z})=0$, since $C_i$ is connected and noncompact, and so $H_1(\beta_i;\mathbb{Z})\to H_1(C_i;\mathbb{Z})$ is injective. Now, in the Mayer--Vietoris sequence
\[
\bigoplus_i H_1(\beta_i;\mathbb{Z})\longrightarrow H_1(K;\mathbb{Z})\oplus\bigoplus_i H_1(C_i;\mathbb{Z})\longrightarrow H_1(\mathcal{S}_n;\mathbb{Z}),
\]
an element $(x,0)$ in the kernel of the second map is the image of some $\sum_i m_i\beta_i$ whose image in $\bigoplus_i H_1(C_i;\mathbb{Z})$ vanishes. \rev{So} each $m_i=0$, and hence $x=0$. Furthermore, since intersection numbers of classes in $K$ are the same in $K$ and in $\mathcal{S}_n$, a class in $H_1(K;\mathbb{Z})$ mapping into $N$ lies in the radical of the intersection form on $H_1(K;\mathbb{Z})$, which is spanned by the boundary classes. Conversely, since each $\beta_i$ separates $\mathcal{S}_n$, its class lies in $N$.

Finally, for the last assertion, we take a compact connected subsurface $K_0$ of genus at least $3$ containing the given set, and we add to it every compact complementary component. If a noncompact complementary component $C$ has at least two boundary curves, then we add to $K_0$ a regular neighborhood of a proper arc in $C$ joining two of them. Since cutting a connected surface along an arc joining distinct boundary components leaves it connected, this reduces the number of boundary curves of $C$ by one. Thus, after finitely many steps, every complementary component has exactly one boundary curve.
\end{proof}

Using Lemma~\ref{lem:K-injective}, we now reduce the connectivity of $X_N^{\mathrm{sep}}$ to Putman's theorem.

\begin{prop}\label{prop:Xsep-connected}
For $n\ge1$, the graph $X_N^{\mathrm{sep}}$ is connected.
\end{prop}

\begin{proof}
Let $c$ be a vertex. First, we choose $K\supset a_{(0,0)}\cup c$ as in Lemma~\ref{lem:K-injective}, of genus $g\ge3$ with boundary curves $\beta_1,\dots,\beta_m$. Let $\Sigma$ be the closed surface obtained by gluing disks $D_i$ to the $\beta_i$, choose $p_i\in\operatorname{int}D_i$, and put $\Sigma^\circ=\Sigma\setminus\{p_1,\dots,p_m\}$. Note that pushing radially off the punctured disks identifies isotopy classes of curves, and of disjoint families of curves, in $\Sigma^\circ$ with those in $K$. Since $H_1(\Sigma;\mathbb{Z})=H_1(K;\mathbb{Z})/\langle\beta_1,\dots,\beta_m\rangle$, it follows from Lemma~\ref{lem:K-injective} that two curves in $K$ are homologous in $\Sigma$ if and only if their classes agree modulo $N$.

Let $Y$ be the graph whose vertices are isotopy classes of oriented nonseparating curves in $\Sigma^\circ$ that are homologous in $\Sigma$ to $a_{(0,0)}$, where distinct vertices are adjacent if they have disjoint representatives whose union separates $\Sigma^\circ$. Let $Y_0$ be the analogous graph for $\Sigma$. We first observe that a path in $Y$ yields a path in $X_N^{\mathrm{sep}}$. \rev{To see this, observe that} a curve $d\subset K$ that is nonseparating in $\Sigma^\circ$ is nonseparating in $K$, and hence in $\mathcal{S}_n$, as each $C_i$ is attached along a single curve. Similarly, if $d\cup d'$ separates $\Sigma^\circ$, then it separates $\mathcal{S}_n$. Moreover, consecutive vertices that become isotopic in $\mathcal{S}_n$ may be deleted. Furthermore, $a_{(0,0)}$ and $c$ are vertices of $Y$, since they are homologous in $\Sigma$, and they are nonseparating in $K$, as each $C_i$ is attached along a single curve. Therefore, it suffices to show that $Y$ is connected.

Note that a curve homologous in $\Sigma$ to the nonzero class $[a_{(0,0)}]$ is nonseparating, and it has a unique orientation making it homologous to $a_{(0,0)}$. By a theorem of Putman \cite[Theorem~1.9]{PutmanConnectivity2008}, which applies since $g\ge3$, any two such curves are joined by a sequence of curves in which consecutive curves are disjoint and cobound an embedded subsurface. \rev{So} $Y_0$ is connected. Since a curve that is nonseparating in $\Sigma^\circ$ is nonseparating in $\Sigma$, forgetting the punctures defines a map $F$ from the vertices of $Y$ to those of $Y_0$. We will now show that edges lift along $F$, and that the fibers of $F$ are connected.

First, we show that edges lift. Let $u$ be a vertex of $Y$ with representative $\tilde u\subset\Sigma^\circ$, and let $w_0$ be adjacent to $F(u)$ in $Y_0$. We choose disjoint representatives $u',w'$ of $F(u)$ and $w_0$ in $\Sigma$ whose union separates $\Sigma$. Then an ambient isotopy of $\Sigma$ carrying $u'$ to $\tilde u$ carries $w'$ to a curve $w''$ disjoint from $\tilde u$ such that $\tilde u\cup w''$ separates $\Sigma$, and a small isotopy supported near the $p_i$ and away from $\tilde u$ moves $w''$ off the punctures. Thus, the class of $w''$ in $\Sigma^\circ$ is a vertex of $Y$ adjacent to $u$ that maps to $w_0$ under $F$.

Next, we show that the fibers of $F$ are connected. Let $u,u'$ be vertices of $Y$ with $F(u)=F(u')$, and choose a smooth ambient isotopy $\Theta_t$ of $\Sigma$ with $\Theta_0=\mathrm{id}$ and $\Theta_1(\tilde u)=\tilde u'$. Put $u_t=\Theta_t(\tilde u)$ and $q_i(t)=\Theta_t^{-1}(p_i)$, so that $p_i\in u_t$ if and only if $q_i(t)\in\tilde u$. Note that the paths $q_i$ start and end off $\tilde u$, since $\tilde u,\tilde u'\subset\Sigma^\circ$. By composing $\Theta_t$ with a small isotopy that moves the points $q_i(t)$, we may assume that the $q_i$ are smooth, meet $\tilde u$ transversely, and do so at finitely many times $0<t_1<\cdots<t_r<1$, with exactly one $q_i$ on $\tilde u$ at each $t_j$. On each interval $[t_{j-1}+\varepsilon,t_j-\varepsilon]$, the family $u_t$ avoids all punctures, and so it is an isotopy in $\Sigma^\circ$.

It remains to compare $x=u_{t_j-\varepsilon}$ and $y=u_{t_j+\varepsilon}$ for small $\varepsilon>0$. Let $p_i$ be the puncture with $q_i(t_j)\in\tilde u$. For small $\varepsilon$, the curves $u_t$ with $|t-t_j|\le\varepsilon$ stay away from the other punctures and cross $p_i$ exactly once, transversely. After an isotopy of $\Sigma^\circ$, the curves $x$ and $y$ coincide outside a small disk $D$ around $p_i$, and $x\cap D$ and $y\cap D$ are arcs with $p_i$ on opposite sides. Let $x'$ be a parallel copy of $x$ on the side of the puncture, close enough to $x$ that the puncture lies between $x'$ and the arc of $y$. Then $x'$ is isotopic to $x$ in $\Sigma^\circ$. By replacing the arc of $x'$ in $D$ by an arc passing around the far side of the puncture, we obtain a curve $y'$ isotopic to $y$ in $\Sigma^\circ$ and disjoint from $x$, such that $x$ and $y'$ cobound an annulus containing exactly this puncture. Hence, $x$ and $y$ are equal or adjacent in $Y$. Note that they are vertices of $Y$, since every $u_t$ is isotopic to $\tilde u$ in $\Sigma$, and is therefore nonseparating in $\Sigma^\circ$ and homologous to $a_{(0,0)}$ in $\Sigma$, with the orientation transported along the isotopy. Thus, we obtain a path from $u$ to $u'$.

Finally, given vertices $u,u'$ of $Y$, we choose a path from $F(u)$ to $F(u')$ in $Y_0$, lift it edge by edge starting at $u$, and conclude inside the fiber over $F(u')$. Thus, $Y$ is connected.
\end{proof}

Next, we show that every edge of $X_N^{\mathrm{sep}}$ can be replaced by a path in $X_N$.

\begin{lemma}\label{lem:refine}
If two vertices are adjacent in $X_N^{\mathrm{sep}}$, then they are joined by a path in $X_N$.
\end{lemma}

\begin{proof}
Let the vertices be $x$ and $y$, and put $Y=Y(x,y)$ and $Z=Y(y,x)$. We break our argument into the following cases. First, suppose that $Y$ is compact, of genus $g\ge1$. Then we decompose $Y$ along disjoint curves $d_1,\dots,d_{g-1}$ into $g$ genus-one pieces with two boundary components each, arranged in a row from $x$ to $y$. \rev{Observe that} each $d_i$ is nonseparating in $\mathcal{S}_n$, since $Z$ meets both of its sides, and that $[d_i]=[x]$. With compatible orientations, and with $d_0=x$ and $d_g=y$, the pairs $(d_i,d_{i+1})$ are elementary of type (i). Next, if $Z$ is compact, then the same construction in $Z$ gives a path whose consecutive pairs are of type (ii). Finally, suppose that both $Y$ and $Z$ are noncompact, and that $Y$ contains $j$ ends, so that $1\le j\le n-1$. By the classification of surfaces with compact boundary \cite{BrownMesser1979,Richards1963}, $Y$ is a row of $j$ surfaces with two boundary components and one nonplanar end each. The gluing curves $d_1,\dots,d_{j-1}$ are nonseparating in $\mathcal{S}_n$ and satisfy $[d_i]\equiv[x]\pmod N$, and with $d_0=x$ and $d_j=y$, each pair $(d_i,d_{i+1})$ is elementary of type (iii), since its left component is one of the pieces and its complement contains $Z$.
\end{proof}

We now prove Theorem~\ref{thm:XN-connected}.

\begin{proof}[Proof of Theorem~\ref{thm:XN-connected}]
This follows directly from Proposition~\ref{prop:Xsep-connected} and Lemma~\ref{lem:refine}.
\end{proof}

\section*{Acknowledgements} 
The first author is supported by the Prime Minister’s Research Fellowship (PMRF Id: 0403022), Ministry of Education, Government of India. The third author is supported by an ANRF, Department of Science and Technology, India (File No. MTR/2023/000610).

\section*{Tool use} In preparing this work, the authors used Claude to improve the exposition and verify some arguments in Section~\ref{sec:generation}. The authors take full responsibility for the content of the manuscript.

\bibliographystyle{plain} 
\bibliography{Liftable_infinite}
\end{document}